\documentclass[11pt,letterpaper]{amsart}
\usepackage[utf8]{inputenc}
\usepackage[T1]{fontenc}
\usepackage{amsfonts}
\usepackage{amssymb}
\usepackage{amsmath}
\usepackage[english]{babel}
\usepackage{amsthm}
\theoremstyle{plain}
\newtheorem{theorem}{Theorem}[section]
\newtheorem{maintheorem}{Theorem}

\newtheorem{maincorollary}[maintheorem]{Corollary}
\newtheorem{lemma}[theorem]{Lemma}
\newtheorem{proposition}[theorem]{Proposition}
\theoremstyle{definition}
\newtheorem{definition}[theorem]{Definition}
\newtheorem{remark}[theorem]{Remark}
\newtheorem{problem}[theorem]{Problem}
\usepackage{xcolor}

\numberwithin{equation}{section}

\usepackage{lmodern,mathtools,needspace}
\usepackage[expansion=false]{microtype}
\usepackage{esint} 

\usepackage[colorlinks, citecolor=blue,pagebackref,hypertexnames=false]{hyperref}

\hypersetup{bookmarksdepth=1,
  pdftitle={Riesz transform on complete Riemannian manifolds via harmonic annihilation},
  pdfauthor={Dangyang He}}

\begin{document}
\title[Riesz transform on complete Riemannian manifolds]{Riesz transform on complete Riemannian manifolds via harmonic annihilation}
\author{Dangyang HE}
\date{}
\address{Dangyang He, Department of Mathematics, Sun Yat-sen (Zhongshan) University, Guangzhou, 510275, P.R. China}
\email{hedy28@mail.sysu.edu.cn}
\subjclass[2020]{Primary 42B20; Secondary 58J35, 53C21}

\keywords{Riesz transform, reverse Riesz inequality, Hodge projection, harmonic annihilation, Ricci curvature}

\begin{abstract}
Let $\Delta=d^*d$ be the Laplacian on a complete Riemannian manifold $M$. From the negative part $\operatorname{Ric}_{-}$ of the Ricci curvature we construct a Lipschitz scale $\rho$ such that, for $1<p<\infty$,
\[
 \|\Delta^{1/2}f\|_p+\|f/\rho\|_p
 \simeq_p \|df\|_p+\|f/\rho\|_p,\qquad f\in C_c^\infty(M).
\]
Under a Sobolev inequality and an integrability condition on $\operatorname{Ric}_{-}$, the Riesz transform is bounded on $L^p$ for $2<p<\infty$ after subtraction of the finite-energy harmonic gradients associated with the ends. This correction vanishes when $M$ has one end, proving Devyver's conjecture. On connected sums with product ends, we extend the modified Hodge projection estimate to every $1<p<\infty$.
\end{abstract}

\maketitle
\tableofcontents\enlargethispage{2pt}

\section{Introduction}

Let $(M,g)$ be a smooth, complete, connected Riemannian manifold without boundary, and let $\mu$ be its Riemannian measure. Write $d$ for the differential on functions, $d^*$ for its $L^2$ adjoint, and $\Delta=d^*d$ for the nonnegative Laplace--Beltrami operator. The energy identity
\begin{equation*}
\|\Delta^{1/2}f\|_2=\|df\|_2,\qquad f\in C_c^\infty(M),
\end{equation*}
motivates a question raised by Strichartz~\cite{Strichartz1983}: for which manifolds and exponents $1<p<\infty$ are $\|\Delta^{1/2}f\|_p$ and $\|df\|_p$ comparable?

Here $\|\cdot\|_p$ denotes the $L^p$ norm of a function or a one-form. The Riesz transform $\mathcal R=d\Delta^{-1/2}$ is the partial isometry in the polar decomposition $d=\mathcal R\Delta^{1/2}$ and vanishes on $\ker\Delta$. For $1<p<\infty$, its $L^p$ estimate is
\begin{equation}\tag{$\mathrm R_p$}\label{eq:Rp}
 \|\mathcal R f\|_p\leq C_p\|f\|_p,\qquad f\in L^2(M)\cap L^p(M).
\end{equation}
Applying \eqref{eq:Rp} to $\Delta^{1/2}f$ yields the forward inequality $\|df\|_p\leq C_p\|\Delta^{1/2}f\|_p$. The reverse inequality is
\begin{equation}\tag{$\mathrm{RR}_p$}\label{eq:RRp}
 \|\Delta^{1/2}f\|_p\leq C_p\|df\|_p,\qquad f\in C_c^\infty(M).
\end{equation}
Let $p'=p/(p-1)$. Since $\mathcal R^*df=\Delta^{1/2}f$, duality gives $ \eqref{eq:Rp} \Rightarrow(\mathrm{RR}_{p'})$ \cite[Section~2.1]{CD2}. The converse fails in general. For example, when $n\geq3$, the reverse inequality on $\mathbb R^n\#\mathbb R^n$ holds for every $1<p'<\infty$, whereas \eqref{eq:Rp} fails for $p\geq n$ \cite{CCH2006,HeEnds}.

The third estimate concerns the exact part of a one-form. Set
\begin{equation*}
 \mathcal E=\overline{\{d\varphi:\varphi\in C_c^\infty(M)\}}^{\,L^2(T^*M)},
 \qquad \mathcal P=\mathcal R\mathcal R^*.
\end{equation*}
Then $\mathcal P$ is the $L^2$ orthogonal projection onto $\mathcal E$. Its $L^p$ estimate is
\begin{equation}\tag{$\Pi_p$}\label{eq:Pip}
 \|\mathcal P\omega\|_p\leq C_p\|\omega\|_p,
 \qquad \omega\in L^2(T^*M)\cap L^p(T^*M).
\end{equation}
Throughout, $A\lesssim B$ means that $A\leq CB$ with a constant independent of the quantities being estimated, and $A\simeq B$ means that both $A\lesssim B$ and $B\lesssim A$ hold. We write $L^{p,q}$ for the Lorentz spaces, with $L^{p,p}=L^p$ and $L^{p,\infty}$ denoting weak $L^p$.

Under volume doubling and an on-diagonal heat kernel upper bound, Coulhon and Duong~\cite[Theorem~1.1]{CD1999} proved a weak type $(1,1)$ estimate and \eqref{eq:Rp} for $1<p<2$. Chen, Coulhon, Feneuil and Russ~\cite{CCFR2017} showed that the same conclusion holds under sub-Gaussian heat kernel bounds. Coulhon and Duong had conjectured that \eqref{eq:Rp} in this range holds on every complete manifold
\cite[Conjecture~1.1]{CD2}. A fractional obstacle problem led Ouyang, Spector and Stockdale~\cite{OSS2026} to a dimension-free weak type $(1,1)$ bound in Euclidean space. Chen, Jiang, Li and Li~\cite{CJLL2026} obtained the weak type bound on every complete noncompact Riemannian manifold by an obstacle decomposition for sub-Markovian semigroups.
Interpolation settles the conjecture for $1<p<2$, and duality gives \eqref{eq:RRp} for $2<p<\infty$.

For $p>2$, the geometry of $M$ determines how far \eqref{eq:Rp} extends. Alexopoulos~\cite{Alexopoulos1992} obtained the full range for left-invariant H\"ormander sub-Laplacians on Lie groups of polynomial growth. On doubling manifolds with a scale-invariant $L^2$-Poincar\'e inequality, Auscher, Coulhon, Duong and Hofmann~\cite{ACDH2004} related the forward estimate to gradient bounds for the heat semigroup $P_t=e^{-t\Delta}$. In this setting, Coulhon, Jiang, Koskela and Sikora~\cite[Theorem~1.9]{CJKS2020} showed that, for each $2<p<\infty$, \eqref{eq:Rp} is equivalent both to $\|dP_t\|_{p\to p}\lesssim t^{-1/2}$ and to a reverse H\"older inequality for gradients of harmonic functions. For related connections between semigroup gradient estimates and Poincar\'e inequalities, see Bernicot, Coulhon and Frey~\cite{BernicotCoulhonFrey2016}. Under doubling, reverse volume growth and a Gaussian upper bound, Jiang~\cite[Theorem~1.5]{Jiang2021} obtained the equivalence below the lower volume growth exponent assuming the Poincar\'e inequality only outside a compact set.

The role of gradient regularity can be seen on manifolds with quadratically decaying Ricci curvature. Under volume comparison and connectivity assumptions, Carron used local gradient estimates to prove \eqref{eq:Rp} for $1<p<\nu$, where $\nu>2$ is a lower volume growth exponent. On a one-ended manifold, a scale-invariant H\"older estimate for harmonic functions extends this range \cite[Theorems~A and~D]{Carron2017}. When $\nu=n$, the range $1<p<n$ is sharp on $\mathbb R^n\#\mathbb R^n$ for $n\geq3$, whereas on
$\mathbb R^n$ the Riesz transform is bounded for every $1<p<\infty$. Carron, Coulhon and Hassell~\cite{CCH2006} identified the obstruction on manifolds with several Euclidean ends. The leading term of the low-energy Riesz kernel contains gradients of bounded harmonic functions with different limits on the ends. Subsequently, Carron~\cite{Carron2007} proved stability results for the Riesz transform under connected sums. For manifolds with several product ends $\mathbb R^{n_i}\times Y_i$, where each $Y_i$ is closed and $n_i\geq3$, Hassell and Sikora~\cite{HassellSikora2019} proved that \eqref{eq:Rp} holds precisely for $1<p<\min_i n_i$. For the Lorentz estimate at this upper endpoint, see \cite{HeEndpoint2025}. The case of an end of Euclidean dimension two was treated by Hassell, Nix and Sikora~\cite{HassellNixSikora2024}.

For the reverse inequality, duality leaves only the range $1<p<2$ to consider. Here the same geometry can give a different answer. On the manifolds with product ends described above, \eqref{eq:RRp} holds for every $1<p<\infty$ \cite{HeEnds}. The distinction between the forward and reverse estimates can be seen in the dual pairing
\begin{equation*}
\langle\Delta^{1/2}\varphi,g\rangle_{L^2}
 =\langle d\varphi,\mathcal Rg\rangle_{L^2},
 \qquad \varphi,g\in C_c^\infty(M).
\end{equation*}
If $h$ is harmonic on an open set $U\subset M$, then integration by parts gives
\begin{equation}\label{eq:intro-harmonic-annihilation}
 \int_U\langle d\varphi,dh\rangle\,d\mu=0,
 \qquad \varphi\in C_c^\infty(U).
\end{equation}
Here the pointwise Hermitian pairing is linear in its first argument. For real covectors we also write it as a dot. Thus the leading harmonic gradients in the low-energy Riesz kernel contribute zero when paired with a compactly supported test gradient. We call this use of \eqref{eq:intro-harmonic-annihilation} \emph{harmonic annihilation} \cite[Section~3]{HeEnds}. It explains why the forward obstruction at an end can disappear from the reverse estimate. Likewise, in the setting of quadratic Ricci decay, the full reverse range holds under bounded geometry, volume comparison, relative connectivity to an end, and a lower volume growth exponent $\nu\geq2$ \cite[Theorem~1.3]{HeQD}. For related distinctions between forward and reverse estimates in boundary value problems, see Auscher and Tchamitchian~\cite{AuscherTchamitchian2001}, Killip, Visan and Zhang~\cite{KillipVisanZhang2016}, and Jiang and Lin~\cite{JiangLin2024}.

Harmonic functions also enter the Hodge estimate. Shen~\cite{Shen} used local reverse H\"older estimates for gradients of solutions to study elliptic Riesz transforms. Auscher and Coulhon \cite[Section~2]{AC2005} related these estimates to boundedness of the Hodge projection on manifolds. On product ends, He and Sikora~\cite[Theorem~1.2]{HeSikora2025} obtained a Hodge estimate below the ordinary range by removing the $L^2$ harmonic component of the input one-form. This identifies a second place where it is advantageous to isolate the harmonic contribution before estimating a norm.

These observations suggest approaching \eqref{eq:Rp} through $(\mathrm{RR}_{p'})$ and $(\Pi_{p'})$, following Auscher and Coulhon \cite[Lemma~0.1 and Section~2.3]{AC2005}. For $\omega\in L^2(T^*M)$, its \emph{energy potential} is the function $u_\omega\in W^{1,2}_{\mathrm{loc}}(M)$, unique up to an additive
constant, whose differential is $\mathcal P\omega$. Since
$\omega-\mathcal P\omega\perp\mathcal E$, we have
\begin{equation}\label{eq:energy-potential}
 du_\omega=\mathcal P\omega,\qquad
 \langle du_\omega,d\varphi\rangle_{L^2}
 =\langle\omega,d\varphi\rangle_{L^2},\qquad
 \varphi\in C_c^\infty(M),
\end{equation}
where $\langle\cdot,\cdot\rangle_{L^2}$ denotes the integral of the pointwise pairing. By duality, \eqref{eq:Rp} follows from an $L^{p'}$ bound for $\mathcal R^*$. Since $\mathcal R^*\mathcal P=\mathcal R^*$ on $L^2$, it suffices to establish
\begin{equation}
 \|\mathcal R^*\omega\|_{p'}
 =\|\mathcal R^*du_\omega\|_{p'}
 \leq C_{p'}\|du_\omega\|_{p'}
 \leq C_{p'}'\|\omega\|_{p'}
\end{equation}
for $\omega\in L^2(T^*M)\cap L^{p'}(T^*M)$. The last inequality is $(\Pi_{p'})$. To obtain the first from $(\mathrm{RR}_{p'})$, one must justify applying the reverse estimate to $u_\omega$, which can have noncompact support even when $\omega$ is compactly supported \cite[Section~7.2]{HeSikora2025}.

We apply the reverse estimate to compactly supported localisations of $u_\omega$. For a cutoff $\chi$ on a ball of radius $r$ with $|d\chi|\lesssim r^{-1}$, the product rule reads
\begin{equation*}
d(\chi u_\omega)=\chi\,du_\omega+u_\omega\,d\chi.
\end{equation*}
The second term is bounded by $Cr^{-1}|u_\omega|$. We therefore need to choose the localisation radius according to the scale on which the local estimates hold uniformly.

Bakry's theorem suggests how to choose the localisation radius. If $\operatorname{Ric}\geq-a^2g$ for some constant $a\geq0$, then for every $1<p<\infty$ and $f\in C_c^\infty(M)$,
\begin{equation}\label{eq:bakry-fixed-scale}
 \begin{aligned}
 \|df\|_p+a\|f\|_p
 &\simeq_p \|(\Delta+a^2)^{1/2}f\|_p\\
 &\simeq_p \|\Delta^{1/2}f\|_p+a\|f\|_p .
 \end{aligned}
\end{equation}
See \cite[Theorem~4.1, Lemma~4.2 and Corollary~4.3]{Bakry1987} and \cite[Section~1.1]{ACDH2004}. For $a>0$, the curvature bound sets a fixed length scale $a^{-1}$. We replace this length by a variable radius $\rho(x)$ chosen so that the rescaled Ricci curvature is uniformly bounded below. 

Fix a base point $o\in M$ and a reference length $\ell>0$. Write $n=\dim M$ and $r(x)=d(o,x)$. For a geodesic ball $B=B(x,t)$, set $V(x,t)=\mu(B)$ and $aB=B(x,at)$ for $a>0$. For $v\in L^1(B)$, write $v_B=\fint_B v\,d\mu$ for its mean over $B$. Let $\lambda_{\min}(\operatorname{Ric}_x)$ be the least eigenvalue of the Ricci tensor relative to $g_x$, and set
\begin{equation}
 \operatorname{Ric}_{-}(x)=\max\{0,-\lambda_{\min}(\operatorname{Ric}_x)\}.
\end{equation}
For $n\geq2$, the pointwise curvature length is $\tau(x)=\sqrt{(n-1)/\operatorname{Ric}_{-}(x)}$, with
$\tau(x)=+\infty$ when $\operatorname{Ric}_{-}(x)=0$. We take
\begin{equation}\label{eq:radius-envelope}
 \rho(x)=
 \begin{cases}
 \displaystyle\min\!\left\{\ell+r(x),\, \inf_{y\in M}\bigl(d(x,y)+\tau(y)\bigr)\right\}, & n\geq2,\\[3pt]
 \ell, & n=1.
 \end{cases}
\end{equation}
For $n\geq2$, $\rho$ is the largest $1$-Lipschitz function bounded above by both $\tau$ and $\ell+r$. The latter bound keeps $\rho$ finite even when $\tau\equiv+\infty$. Proposition~\ref{lem:rho-admissible} shows that $\rho$ is positive and satisfies
\begin{equation}
 |\rho(x)-\rho(y)|\leq d(x,y),\qquad
 \operatorname{Ric}_x\geq-(n-1)\rho(x)^{-2}g_x .
\end{equation}
In particular, $\rho(y)\geq\rho(x)/2$ on $B(x,\rho(x)/2)$, so $\operatorname{Ric}_y\geq-4(n-1)\rho(x)^{-2}g_y$ there. Thus the metric $\rho(x)^{-2}g$ has a uniform Ricci lower bound on this ball.

Our first theorem uses the same scale $\rho$ in the reverse Riesz inequality, the Hodge estimate and the forward Riesz inequality. Together, the forward and reverse estimates compare $df$ and $\Delta^{1/2}f$ in $L^p$ for every $1<p<\infty$ after adding the common term $\|f/\rho\|_p$.

\begin{maintheorem}\label{main:A}
Let $M$ be a smooth, complete, connected Riemannian manifold without boundary, and let $\rho$ be the scale in \eqref{eq:radius-envelope}.
For every $1<p<\infty$ the following estimates hold.
\begin{enumerate}\renewcommand{\labelenumi}{\textup{(\roman{enumi})}}
\item Reverse Riesz inequality. For $f\in C_c^\infty(M)$,
\begin{equation}\label{eq:corrected-RRp}
 \|\Delta^{1/2}f\|_p
 \lesssim_p \|df\|_p+\|f/\rho\|_p.
\end{equation}
\item Hodge projection. Let $\omega\in L^2(T^*M)\cap L^p(T^*M)$ and let $u_\omega$ be its energy potential, so that $du_\omega=\mathcal P\omega$. If $(u_\omega-c)/\rho\in L^p(M)$ for some $c\in\mathbb C$, then
\begin{equation}\label{eq:corrected-Hodge}
 \|\mathcal P\omega\|_p
 \lesssim_p \|\omega\|_p+
      \inf_{c\in\mathbb C}\left\|\frac{u_\omega-c}{\rho}\right\|_p.
\end{equation}
\item Riesz transform. For $f\in C_c^\infty(M)$,
\begin{equation}\label{eq:corrected-Rp}
 \|df\|_p\lesssim_p \|\Delta^{1/2}f\|_p+
      \inf_{c\in\mathbb C}\left\|\frac{f-c}{\rho}\right\|_p.
\end{equation}
\end{enumerate}
In particular, 
\begin{equation}\label{eq:square-root-equivalence}
 \|\Delta^{1/2}f\|_p+\|f/\rho\|_p
 \simeq_p \|df\|_p+\|f/\rho\|_p,\qquad f\in C_c^\infty(M).
\end{equation}
\end{maintheorem}

Several remarks are in order.

\begin{remark}
The estimates of Theorem~\ref{main:A} hold with $\rho$ replaced by any positive, finite Lipschitz function $\sigma$ satisfying $\operatorname{Ric}\geq-C_R\sigma^{-2}g$ (see Definition~\ref{def:admissible-scales} below). If $\operatorname{Ric}\geq-a^2g$ for some $a>0$, the choice $\sigma=a^{-1}$ gives $\|f/\sigma\|_p=a\|f\|_p$, as in \eqref{eq:bakry-fixed-scale}. If $M$ is noncompact and $\operatorname{Ric}\geq0$, every constant scale $\sigma=L>0$ is admissible with the same constants. Letting $L\to\infty$ in \eqref{eq:square-root-equivalence} therefore yields $\|\Delta^{1/2}f\|_p\simeq_p\|df\|_p$ for every $1<p<\infty$. 
\end{remark}

\begin{remark}[The corrected reverse inequality]\label{rem:intro-rr-benchmarks}
For $1<p<2$, the first-order Hardy inequality $\|f/\rho\|_p\lesssim\|df\|_p$ absorbs the scale term in
\eqref{eq:corrected-RRp} and yields \eqref{eq:RRp}. 

\begin{enumerate}\renewcommand{\labelenumi}{\textup{(\roman{enumi})}}
\item \emph{Compact manifolds.}
Apply \eqref{eq:corrected-RRp} to $f-f_M$, where $f_M$ is the mean of $f$ on $M$. Since $\min_M\rho>0$, Poincar\'e's inequality gives
\[
 \left\|\frac{f-f_M}{\rho}\right\|_p
 \leq (\min_M\rho)^{-1}\|f-f_M\|_p
 \lesssim \|df\|_p.
\]
As $\Delta^{1/2}(f-f_M)=\Delta^{1/2}f$, this proves \eqref{eq:RRp}.

\item \emph{Quadratic Ricci decay.}
If $n\geq2$ and $\operatorname{Ric}_{-}\lesssim(\ell+r)^{-2}$, then $\rho\simeq\ell+r$. Under the assumptions of \cite[Theorems~1.2--1.3]{HeQD}, the radial Hardy inequality absorbs the scale term for $1<p<\nu$. Together with duality, this gives the full reverse range when $\nu\geq2$. On a smooth asymptotically conic manifold of dimension $n\geq3$, the radial Hardy inequality holds on each end for $1<p<n$. Applying Poincar\'e's inequality on a compact core enlarged to include a fixed annulus in one end controls the core contribution as well. Thus \eqref{eq:RRp} holds for every $1<p<\infty$.

\item \emph{Ends of different volume growth.}
Consider a finite connected sum of products $\mathbb R^{n_i}\times Y_i$ of the same total dimension, with product metrics outside a compact core, where $n_i\geq3$ and each $Y_i$ is closed and connected. Global doubling fails when the $n_i$ differ. If $\operatorname{Ric}_{Y_i}\geq0$ for every $i$, then $\operatorname{Ric}_{-}$ is supported in the compact core, so $\rho\simeq\ell+r$. On the $i$th end, the radial Hardy
inequality controls the scale term for $1<p<n_i$. Since $\min_i n_i>2$, this covers every $1<p<2$, with the core contribution controlled by Poincar\'e's inequality as above. For arbitrary metrics on $Y_i$, quadratic decay of $\operatorname{Ric}_{-}$ can fail. A negative Ricci direction at one point of $Y_i$ persists along the entire Euclidean factor, and the finite diameter of $Y_i$ then bounds $\rho$ from above on that end by \eqref{eq:radius-envelope}. In this case harmonic annihilation on
each end still yields \eqref{eq:RRp} for every $1<p<\infty$; see \cite[Theorem~1.2]{HeEnds}.

\item \emph{Vicsek manifolds.}
Chen, Coulhon, Feneuil and Russ~\cite{CCFR2017} proved that
\eqref{eq:RRp} fails for every $1<p<2$ on these manifolds. By \eqref{eq:corrected-RRp}, the first-order Hardy inequality for $\rho$ must therefore fail for each of these exponents.
\end{enumerate}
\end{remark}

\begin{remark}[The corrected Hodge projection]
The correction in \eqref{eq:corrected-Hodge} involves the energy potential $u_\omega$ of $\omega$. Since $u_\omega$ is determined up to an additive constant, the quantity $\inf_{c\in\mathbb C}\|(u_\omega-c)/\rho\|_p$ is independent of the chosen representative.
\begin{enumerate}\renewcommand{\labelenumi}{\textup{(\roman{enumi})}}
\item \emph{Compact manifolds.}
On a closed manifold, normalise $u_\omega$ to have zero mean. The elliptic estimate for $\Delta u_\omega=d^*\omega$ then yields
\[
 \|u_\omega/\rho\|_p
 \leq (\min_M\rho)^{-1}\|u_\omega\|_p
 \lesssim \|\omega\|_p.
\]
Thus \eqref{eq:corrected-Hodge} implies \eqref{eq:Pip}. 

\item \emph{Product ends.}
Let $\mathcal H$ be the $L^2$ orthogonal projection onto the space of $L^2$ harmonic one-forms. Since these forms are coclosed, $\mathcal P\mathcal H=0$. On the connected sums with product ends in
Remark~\ref{rem:intro-rr-benchmarks}, put $n_*=\min_i n_i$.
For smooth compactly supported one-forms, He and Sikora
\cite[Theorem~1.2]{HeSikora2025} proved
\begin{equation}\label{eq:intro-hodge-hs}
 \|\mathcal P\omega\|_p\lesssim_p \|(I-\mathcal H)\omega\|_p,
 \qquad 1<p<n_*,
\end{equation}
together with an endpoint estimate from $L^{n_*,1}$ to $L^{n_*}$. Since $\mathcal P(I-\mathcal H)\omega=\mathcal P\omega$, the inputs $(I-\mathcal H)\omega$ and $\omega$ have the same energy potential modulo constants. To deduce \eqref{eq:intro-hodge-hs} directly from \eqref{eq:corrected-Hodge}, one would still need to control
$\inf_{c\in\mathbb C}\|(u_\omega-c)/\rho\|_p$ by
$\|(I-\mathcal H)\omega\|_p$. Theorem~\ref{main:hodge-ends} uses the harmonic functions separating the ends to extend \eqref{eq:intro-hodge-hs} to every $1<p<\infty$.
\end{enumerate}
\end{remark}

\begin{remark}[The corrected Riesz transform]\label{remark:R}
The scale term in the forward estimate \eqref{eq:corrected-Rp} can be absorbed whenever the fractional Hardy inequality
\begin{equation}\tag{$\mathrm{FH}_{p,\rho}$}\label{eq:fractional-Hardy}
 \inf_{c\in\mathbb C}\left\|\frac{f-c}{\rho}\right\|_p
 \lesssim_p \|\Delta^{1/2}f\|_p,\qquad f\in C_c^\infty(M),
\end{equation}
holds. If $\rho^{-1}\notin L^p(M)$, the compact support of $f$ forces
$c=0$ for the norm on the left to be finite.

\begin{enumerate}\renewcommand{\labelenumi}{\textup{(\roman{enumi})}}
\item \emph{Compact manifolds and spectral gaps.}
On a closed manifold take $c=f_M$. More generally, suppose that the Ricci curvature is bounded below and that the positive spectrum of $\Delta$ lies in $[a,\infty)$ for some $a>0$. The curvature lower bound implies $\inf_M\rho>0$. Put $\mathcal Qf=f-f_M$ if $M$ has finite volume and $\mathcal Qf=f$ otherwise. Interpolating $\|P_t\mathcal Q\|_{2\to2}\leq e^{-at}$ with the uniform $L^1$ and
$L^\infty$ bounds yields $\|P_t\mathcal Q\|_{p\to p}\leq C_pe^{-a_pt}$ for some $a_p>0$. By the spectral theorem,
\[
 \mathcal Qf=\frac{1}{\sqrt\pi}\int_0^\infty
 P_t\mathcal Q\Delta^{1/2}f\,\frac{dt}{\sqrt t}.
\]
Hence $\|\mathcal Qf\|_p\lesssim\|\Delta^{1/2}f\|_p$. Since
$\rho^{-1}$ is bounded, this proves \eqref{eq:fractional-Hardy}. Real hyperbolic space is one such example
\cite[Theorem~1.9]{ACDH2004}. See also \cite{JiKunstmannWeber2010}.

\item \emph{Quadratic Ricci decay and Sobolev dimension.}
Suppose that $\rho\simeq1+r$, that $V(o,R)\lesssim R^n$ for $R\geq1$, and that the global Sobolev inequality
\[
 \|v\|_{2n/(n-2)}\lesssim\|dv\|_2,\qquad v\in C_c^\infty(M),
\]
holds for $n>2$. Varopoulos's fractional integration estimate yields $\Delta^{-1/2}\colon L^p\to L^{np/(n-p),p}$ for $1<p<n$. The volume bound implies $(1+r)^{-1}\in L^{n,\infty}$, so Lorentz H\"older gives
\[
 \|\rho^{-1}\Delta^{-1/2}g\|_p
 \lesssim \|(1+r)^{-1}\Delta^{-1/2}g\|_p
 \lesssim \|g\|_p,\qquad 1<p<n.
\]
Taking $g=\Delta^{1/2}f$ proves \eqref{eq:fractional-Hardy} with $c=0$ in this range. See \cite{Varopoulos1985}, \cite[(7.7)]{CCH2006} and Remark~\ref{rem:dev-dual-exponent}.

\item \emph{Smooth asymptotically conic manifolds.}
In dimension $n\geq3$, the preceding argument applies and yields the forward inequality for $1<p<n$ \cite[Proposition~2.1]{GuillarmouHassell2014}. When there are several ends, this is the sharp range of \eqref{eq:Rp}. When there is only one end, the range extends beyond $n$, and its upper endpoint is determined by the first positive eigenvalue of the cross-section \cite[Theorems~1.2--1.3]{GuillarmouHassell2008}. We return to the corresponding correction in Problem~\ref{prob:conic-ends}.
\end{enumerate}
\end{remark}

The examples above separate two geometric questions. Quadratic curvature decay determines the size of the weight on each end. Joining two Euclidean ends through a compact region preserves that size, yet changes the sharp Riesz range from all $1<p<\infty$ on a one-ended Euclidean perturbation to $1<p<n$ on the connected sum. A harmonic function with distinct limits on the two ends has a nonzero differential of finite energy. This differential occurs in the leading term of the low-energy Riesz kernel \cite[Lemma~5.1]{CCH2006}. We now ask whether removing precisely these harmonic gradients restores the estimate above $p=2$ without an explicit expansion of the kernel.

Suppose $M$ is noncompact. We consider the following hypotheses for some $\nu>2$ and $0<\varepsilon<\nu/2$:
\begin{equation}\label{eq:dev-hyp}
 \begin{gathered}
 \|f\|_{2\nu/(\nu-2)}\leq C_S\|df\|_2,
 \qquad f\in C_c^\infty(M),\\
 cR^\nu\leq V(x,R)\leq CR^\nu,
 \qquad x\in M,\quad R\geq1,\\
 \operatorname{Ric}_{-}\in L^{\nu/2-\varepsilon}(M)\cap L^\infty(M).
 \end{gathered}
\end{equation}
The volume bounds are uniform in $x$ and $R$. We include them as stated in Devyver's conjecture \cite{DevyverPerturbation2015}, although Proposition~\ref{prop:dev-geometry} shows that they follow from the Sobolev inequality and the curvature assumption.

Let $e$ denote the number of ends of $M$, defined as the supremum of the number of unbounded components of $M\setminus K$ as $K$ ranges over compact connected domains with smooth boundary. We write
\[
 \mathcal N
 =\{dh:h\in C^\infty(M;\mathbb R),\ \Delta h=0,\ \|dh\|_2<\infty\}
\]
for the real vector space of gradients of harmonic functions of finite Dirichlet energy.

\begin{maintheorem}\label{main:ends}
Suppose that $M$ satisfies \eqref{eq:dev-hyp}. Then $e$ is finite and $\dim\mathcal N=e-1$. For any real basis $\eta_1,\ldots,\eta_{e-1}$ of $\mathcal N$ there are real forms $\psi_1,\ldots,\psi_{e-1}\in C_c^\infty(T^*M)$ such that
\begin{equation}\label{eq:dev-dual}
 \langle\eta_i,\psi_j\rangle_{L^2}=\delta_{ij},
 \qquad 1\leq i,j\leq e-1 .
\end{equation}
For any such choice and every $2<p<\infty$,
\begin{equation}\label{eq:dev-corrected-operator}
 \left\|\mathcal Rg-\sum_{j=1}^{e-1}
       \langle\mathcal Rg,\psi_j\rangle_{L^2}\eta_j\right\|_p
 \lesssim_p \|g\|_p,\qquad g\in L^2(M)\cap L^p(M).
\end{equation}
In particular,
\begin{equation}\label{eq:dev-on-gradients}
 \left\|df-\sum_{j=1}^{e-1}\langle df,\psi_j\rangle_{L^2}\eta_j\right\|_p
 \lesssim_p  \|\Delta^{1/2}f\|_p,\qquad f\in C_c^\infty(M).
\end{equation}
The sums are empty when $e=1$. The constants may depend on the basis and the chosen dual forms.
\end{maintheorem}

Related corrections appear in Devyver's Riesz estimate for a Schr\"odinger operator \cite[Theorem~1.8]{DevyverSchrodinger2019}, in Jiang and Yang's Dirichlet estimate
modulo harmonic functions on exterior domains \cite[Theorem~1.4]{JiangYang2025}, and in the Hodge estimate of He and Sikora \cite[Theorem~1.2]{HeSikora2025}.

When $M$ has one end, the correction in \eqref{eq:dev-corrected-operator} vanishes. Devyver had obtained the full Riesz range when the whole space of $L^2$ harmonic one-forms vanishes \cite{DevyverGaussian2014}. A one-ended manifold can still carry $L^2$ harmonic one-forms with nonzero periods. The correction in Theorem~\ref{main:ends} uses only exact harmonic one-forms, and one end forces those forms to vanish under \eqref{eq:dev-hyp}. Together with the lower-range Riesz estimate, this proves the conjecture that Devyver attributes to \cite{DevyverGaussian2014} and formulates in
\cite[Conjecture~1.6]{DevyverPerturbation2015}.

\begin{maincorollary}[Devyver's one-ended conjecture]\label{main:one-end}
If $M$ satisfies \eqref{eq:dev-hyp} and has one end, then for $1<p<\infty$,
\begin{equation}
 \|\mathcal Rg\|_{L^p(T^*M)}\leq C_p\|g\|_p,
 \qquad g\in L^2(M)\cap L^p(M).
\end{equation}
\end{maincorollary}

In dimensions $n\geq4$, Carron obtained \eqref{eq:Rp} for $1<p<n$ under the Sobolev inequality and the curvature smallness condition at infinity verified in Proposition~\ref{prop:dev-geometry} \cite[Theorem~1.15]{CarronKato2019}. The full range also holds under the spectral assumption of \cite[Corollary~4.3]{DevyverSchrodinger2019} and on one-ended asymptotically locally Euclidean manifolds of dimension at least three \cite[Corollary~6.1]{DevyverKronckeALE}. For Gaussian bounds on the heat kernel on one-forms, see
\cite{CoulhonDevyverSikora2020}.

When the ends have different volume growth rates, the global Sobolev inequality in \eqref{eq:dev-hyp} can fail for every $\nu>2$, as it does on $(\mathbb R^3\times\mathbb S^1)\#\mathbb R^4$. On such
nondoubling connected sums, the low-energy resolvent expansion of Hassell and Sikora~\cite{HassellSikora2019} and the remainder estimates in \cite[Section~3]{HeEnds} identify the same obstruction from harmonic functions separating the ends. Subtracting their gradients yields the
analogue of \eqref{eq:dev-on-gradients} stated below.

The assumption that each Euclidean factor has dimension $n_i\geq3$ is essential. On $(\mathbb R^2\times\mathbb S^2)\#\mathbb R^4$, the space of $L^2$ harmonic one-forms is zero \cite[Theorem~1.4]{HeSikora2025}. Thus the correction by finite-energy harmonic gradients vanishes, although the Riesz transform is unbounded for every $p>2$ \cite[Theorem~1.2]{HassellNixSikora2024}.

\begin{maincorollary}\label{main:product-ends}
Let $M$ be a smooth connected sum of $e\geq2$ products
$\mathbb R^{n_i}\times Y_i$ of the same total dimension, with product metrics outside a compact set. Suppose that the $Y_i$ are closed and connected and $n_i\geq3$. Then $\dim\mathcal N=e-1$. For any real basis $\eta_1,\ldots,\eta_{e-1}$ of $\mathcal N$ and real
$\psi_1,\ldots,\psi_{e-1}\in C_c^\infty(T^*M)$ satisfying
\eqref{eq:dev-dual}, one has, for every $2<p<\infty$,
\begin{equation}\label{eq:product-corrected-gradient}
 \left\|df-\sum_{j=1}^{e-1}
          \langle df,\psi_j\rangle_{L^2}\eta_j\right\|_p
 \leq C_p\|\Delta^{1/2}f\|_p,\qquad f\in C_c^\infty(M).
\end{equation}
The constant may depend on the chosen basis and dual forms.
\end{maincorollary}

Theorem~\ref{main:ends} and Corollary~\ref{main:product-ends} isolate the finite-energy harmonic gradients in the Riesz transform. To see how this affects one-forms, consider the factorisation $\mathcal P=\mathcal R\mathcal R^*$. By orthogonality, $\mathcal P\omega=\mathcal P(I-\mathcal H)\omega$. The form $(I-\mathcal H)\omega$ is orthogonal, in particular, to every finite-energy harmonic gradient in $\mathcal N$. For $p<2$ this orthogonality removes the finite sum in the adjoint of the corrected Riesz transform. For $p>2$ we choose the compact dual
forms in \eqref{eq:dev-dual} so that their pairings with
$\mathcal P\omega$ can be computed from $(I-\mathcal H)\omega$. In the two settings above this yields the following estimate.

\begin{maintheorem}\label{main:hodge-ends}
Suppose that $M$ satisfies the hypotheses of Theorem~\ref{main:ends} or of Corollary~\ref{main:product-ends}. For every $1<p<\infty$ and every $\omega\in L^2(T^*M)$ such that $(I-\mathcal H)\omega\in L^p(T^*M)$,
\begin{equation}\label{eq:product-hodge-all-p}
 \|\mathcal P\omega\|_p\leq C_p\|(I-\mathcal H)\omega\|_p .
\end{equation}
\end{maintheorem}

On product ends, Theorem~\ref{main:hodge-ends} extends the estimate of \cite[Theorem~1.2]{HeSikora2025} to the full range $1<p<\infty$.

\smallskip\noindent
\emph{Organisation of the paper.}
Section~\ref{sec:preliminaries} constructs the curvature scale and a partition of unity adapted to it. Section~\ref{sec:local-criterion} establishes the local singular integral theorem. Sections~\ref{sec:RR-preparations}, \ref{sec:Hodge-estimates} and~\ref{sec:Riesz} prove the reverse Riesz, Hodge projection and forward Riesz estimates of Theorem~\ref{main:A}, respectively. Section~\ref{sec:devyver} treats manifolds with ends. There we prove Theorem~\ref{main:ends} on the corrected Riesz transform, its Corollaries~\ref{main:one-end} and~\ref{main:product-ends}, and Theorem~\ref{main:hodge-ends} on the modified Hodge projection. Section~\ref{sec:further} gives conditions for removing the scale terms and concludes with open problems.

\section{Scale function and local geometry}\label{sec:preliminaries}


We generally use $f,g,u,v$ for scalar functions, $F,G,H$ for fields, and $\omega,\zeta,\eta$ for one-forms. Operators such as $\mathcal R$, $\mathcal P$ and $\mathcal M_R$ carry calligraphic letters. We write $V(x,r)=\mu(B(x,r))$ when the centre and radius are explicit.

\subsection{Admissible scale and local geometry}

\begin{definition}\label{def:admissible-scales}
A scale is a finite, strictly positive, Lipschitz function
$\sigma:M\to(0,\infty)$.
\begin{itemize}
\item
The scale is \emph{Ricci-admissible} if, for a constant $C_R\geq0$,
\begin{equation}
 \operatorname{Ric}_x\geq-C_R\sigma(x)^{-2}g_x,
 \qquad x\in M.
\end{equation}
\item
For a prescribed $s\in(2,\infty]$, the scale is
\emph{analytic-admissible at exponent $s$} if there are constants $c_0>0$ and $C_D,C_P,C_H<\infty$ such that, for every $B=B(x,r)$ with $0<r\leq c_0\sigma(x)$,
\begin{equation}\tag{$\mathrm D_\sigma$}\label{eq:Dscale}
 \mu(2B)\leq C_D\mu(B),
\end{equation}
\begin{equation}\tag{$\mathrm P_{\sigma}^2$}\label{eq:Pscale}
 \fint_B|v-v_B|^2\,d\mu
 \leq C_Pr^2\fint_{2B}|dv|^2\,d\mu,
 \qquad v\in W^{1,2}(2B),
\end{equation}
and
\begin{equation}\tag{$\mathrm{RH}_{\sigma}^s$}\label{loc:RH}
 \left(\fint_B|dh|^s\,d\mu\right)^{1/s}
 \leq C_H
 \left(\fint_{2B}|dh|^2\,d\mu\right)^{1/2}
\end{equation}
whenever $h$ is weakly harmonic on $4B$. Here weak harmonicity means $h\in W^{1,2}_{\mathrm{loc}}(4B)$ and
$\int_{4B}\langle dh,d\varphi\rangle\,d\mu=0$ for $\varphi\in C_c^\infty(4B)$. For $s=\infty$, the left-hand side of \eqref{loc:RH} means $\sup_{B}|dh|$.
\end{itemize}
The constants are uniform over these balls. For any fixed dilation factor, one may decrease $c_0$ so that the balls required for comparison are also admissible.
\end{definition}

\begin{remark}
H\"older's inequality for the probability measure
$d\mu/\mu(B)$ on $B$ shows that \eqref{loc:RH} implies
$(\mathrm{RH}_{\sigma}^{t})$ for $2<t<s$, with the same constant. When $s<\infty$, there is also a gain above $s$. Indeed, \eqref{loc:RH} is a weak reverse H\"older inequality of exponent $s/2>1$ for $|dh|^2$. The local Gehring lemma \cite[Theorem~3.3]{ZatorskaGoldstein2005} gives some $\varepsilon>0$ for which $(\mathrm{RH}_{\sigma}^{s+\varepsilon})$ holds, after decreasing $c_0$; see also \cite[Proposition~3.3]{JiangLin2024}. 
\end{remark}

Recall the scale $\rho$ from \eqref{eq:radius-envelope}.
For $n\geq2$, put $\tau(y)=\sqrt{(n-1)/\operatorname{Ric}_{-}(y)}$, with the convention $\tau(y)=+\infty$ if $\operatorname{Ric}_{-}(y)=0$. Then
\begin{equation}\label{eq:rho-recalled}
 \rho(x)=\min\left\{\ell+d(o,x),\,
       \inf_{y\in M}\bigl(d(x,y)+\tau(y)\bigr)\right\}.
\end{equation}
When $\operatorname{Ric}_{-}\equiv0$, the infimum is $+\infty$. In dimension one we use $\rho\equiv\ell$.

\begin{proposition}\label{lem:rho-admissible}
The scale $\rho$ is finite, strictly positive, $1$-Lipschitz, and Ricci-admissible with $C_R=n-1$. For $n\geq2$, it is the largest $1$-Lipschitz function dominated by both $\tau$ and $\ell+d(o,\cdot)$.

Every Ricci-admissible scale $\sigma$ is analytic-admissible at $s=\infty$, and hence at every finite $s>2$. On the same balls $B=B(x,r)$ and for every $1\leq q<\infty$, one has
\begin{equation}\tag{$\mathrm P_{\sigma}^{q}$}\label{eq:Pscale-all}
 \left(\fint_B |v-v_B|^q\,d\mu\right)^{1/q}
 \leq C_q r
 \left(\fint_{2B}|dv|^q\,d\mu\right)^{1/q},
 \qquad v\in W^{1,q}(2B).
\end{equation}
The constants depend only on $n,C_R$ and $\operatorname{Lip}\sigma$, and, in \eqref{eq:Pscale-all}, on $q$.
\end{proposition}

\begin{proof}
In dimension one the line and the circle have zero Ricci curvature, so $\rho\equiv\ell$ is Ricci-admissible with $C_R=0$. In arclength coordinates, $\mu(2B)\leq2\mu(B)$, and the interval or circle Poincar\'e inequality gives \eqref{eq:Pscale-all}. A harmonic function on $4B$ has constant derivative in arclength, so \eqref{loc:RH} holds. These estimates hold at every radius and hence for every scale in dimension one.

Suppose $n\geq2$. The upper bound $\rho(x)\leq\ell+d(o,x)$ ensures finiteness. By Hopf--Rinow \cite{Petersen2016}, the closed ball $\overline{B(x,1)}$ is compact, so the curvature is bounded there. Hence $\tau$ has a positive lower bound there, while $d(x,y)\geq1$ outside the ball. Both terms in the minimum in \eqref{eq:rho-recalled} are therefore positive at $x$. The triangle inequality implies
$\rho(x)\leq d(x,z)+\rho(z)$, since both terms in the minimum satisfy this inequality with their respective values at $z$. Interchanging $x$ and $z$ shows that $\rho$ is $1$-Lipschitz. Taking $y=x$ in the infimum yields $\rho(x)\leq\tau(x)$ and therefore $\operatorname{Ric}_{-}(x)\leq(n-1)\rho(x)^{-2}$. Finally, if $v$ is $1$-Lipschitz and lies below $\tau$ and $\ell+d(o,\cdot)$, then $v(x)\leq v(y)+d(x,y)\leq\tau(y)+d(x,y)$ for every $y$. Taking the infimum, we conclude that $v\leq\rho$.

We now prove the analytic-admissibility assertion for a general Ricci-admissible scale $\sigma$, with Lipschitz constant $L_0$. Fix a sufficiently large dilation factor $A_0\geq64$, and choose $c_0\leq1$ so that $A_0c_0L_0\leq1/4$. If $B=B(x,r)$ and $r\leq c_0\sigma(x)$, then, for $y\in A_0B$,
\begin{equation}\label{eq:local-scale-comparison}
 \tfrac34\sigma(x)\leq\sigma(y)\leq\tfrac54\sigma(x),
 \qquad
 \operatorname{Ric}_y
 \geq-4C_R\sigma(x)^{-2}g_y
 \geq-4C_Rc_0^2r^{-2}g_y.
\end{equation}
For $\widetilde g=r^{-2}g$, the Ricci tensor as a bilinear
form is unchanged. Hence, on $A_0B$,
\begin{equation*}
 \operatorname{Ric}_{\widetilde g}
 \geq-4C_Rc_0^2\widetilde g.
\end{equation*}
Bishop--Gromov comparison gives \eqref{eq:Dscale}
\cite[Theorem~1.4.9]{DaiWei}.

For every auxiliary ball $D=B(y,s)$ with $y\in8B$ and
$s\leq8r$, we have $2D\subset24B\subset A_0B$. By Bishop--Gromov comparison, uniform doubling holds on these balls. With $K_B=4C_R\sigma(x)^{-2}$, the radius restriction ensures that $\sqrt{K_B}s\leq16c_0\sqrt{C_R}$. Buser's local inequality \cite[Lemma~5.1]{Buser1982} (see also \cite[proof of Theorem~2.6]{Jiang2021}) implies
\begin{equation*}
 \fint_D|v-v_D|\,d\mu
 \leq C_n s e^{c_n\sqrt{K_B}s}
       \fint_D|dv|\,d\mu
 \leq Cs\fint_D|dv|\,d\mu.
\end{equation*}
For $v\in W^{1,1}(D)$ one first applies the inequality on smaller concentric balls, where smooth approximation is available in a neighbourhood of the closure, and then lets their radii increase to $s$. Applying Lemma~\ref{lem:local-telescoping} with this inequality and doubling yields \eqref{eq:Pscale-all}, including \eqref{eq:Pscale} at $q=2$.

We next prove the gradient estimate. Let $h$ be real-valued and weakly harmonic on $4B$. Interior elliptic regularity makes $h$ smooth there. If $4B=M$, then $M$ is compact and $h$ is constant, so the required estimate is immediate. Suppose therefore that $4B\ne M$.

Choose a relatively compact smooth domain $U$ such that
\begin{equation*}
 \overline{\tfrac72B}\subset U\subsetneqq4B.
\end{equation*}
For every $z\in B$, we have $d(z,\partial U)>5r/2$. Thus the local estimates of Li--Schoen apply on $D_z=B(z,r/2)$. With
\begin{equation*}
 k_B=\frac{4C_R}{(n-1)\sigma(x)^2},
\end{equation*}
the curvature bound reads $\operatorname{Ric}\geq-(n-1)k_Bg$ on $U$, and
$k_Br^2\leq4C_Rc_0^2/(n-1)$. Fix $z\in B$, and put $u_z=h-h_{D_z}$. Li--Schoen's local mean-value inequality
\cite[Theorem~1.2]{LiSchoen1984} supplies
\begin{equation*}
 M_z:=\sup_{\frac34D_z}|u_z|
 \leq C
 \left(\fint_{D_z}|u_z|^2\,d\mu\right)^{1/2}.
\end{equation*}
Apply the mean-value inequality first to $(u_z^2+\delta^2)^{1/2}$, which satisfies $\Delta(u_z^2+\delta^2)^{1/2}\leq0$, and then let $\delta\downarrow0$. Now, for every $a>0$, the function
$v_z=u_z+M_z+a$ is positive and harmonic on $3D_z/4$. The local Cheng--Yau gradient estimate
\cite{ChengYau1975} then gives
\begin{equation*}
 |dh(z)|=|dv_z(z)|
 \leq C\bigl(r^{-1}+\sqrt{k_B}\bigr)v_z(z)
 \leq\frac{C}{r}(2M_z+a).
\end{equation*}
Letting $a\downarrow0$, we obtain
\begin{equation*}
 |dh(z)|
 \leq\frac{C}{r}
 \left(\fint_{D_z}|h-h_{D_z}|^2\,d\mu\right)^{1/2}.
\end{equation*}
By the scale comparison \eqref{eq:local-scale-comparison},
$r/2\leq c_0\sigma(z)$, so \eqref{eq:Pscale} applies to $D_z$. Since $2D_z\subset 2B\subset B(z,3r)$, the local doubling estimates already established on the reserved balls imply $\mu(2B)\leq C\mu(2D_z)$. Thus
\[
 |dh(z)|\leq C\left(\fint_{2D_z}|dh|^2\,d\mu\right)^{1/2}
          \leq C\left(\fint_{2B}|dh|^2\,d\mu\right)^{1/2}.
\]
Taking the supremum over $z\in B$ proves $(\mathrm{RH}_\sigma^{\infty})$. For complex $h$, apply the real estimate to its real and imaginary parts.
\end{proof}

\begin{remark}
Negative Ricci curvature at a single point forces every Ricci-admissible scale to grow at most linearly with the distance to that point. Indeed, if $\operatorname{Ric}_{-}(x_0)>0$, admissibility at $x_0$ and the Lipschitz inequality give
\[
 \sigma(x)\leq\sigma(x_0)+(\operatorname{Lip}\sigma)d(x,x_0)
 \leq \sqrt{\frac{C_R}{\operatorname{Ric}_{-}(x_0)}}
       +(\operatorname{Lip}\sigma)d(x,x_0).
\]
In particular, this bound persists when the negative curvature is confined to a compact set.
\end{remark}

\begin{remark}\label{rem:nonnegative-core}
The length $\ell>0$ in \eqref{eq:rho-recalled} fixes the radial upper bound at the base point and keeps the scale finite even when $\operatorname{Ric}_{-}\equiv0$. 

\begin{enumerate}
\item
Suppose $n\geq2$ and $\operatorname{Ric}\geq0$ globally.
Then $\operatorname{Ric}_{-}\equiv0$ and $\tau\equiv+\infty$, so
\[
 \rho(x)=\ell+d(o,x).
\]
Every positive constant scale $\sigma(x)\equiv L$ is also
Ricci-admissible, with $C_R=0$ and Lipschitz constant zero.
Proposition~\ref{lem:rho-admissible} therefore supplies
analytic constants independent of $L$. In dimension one, the Ricci tensor vanishes identically, and we take the positive constant scale $\rho\equiv\ell$.

\item
Suppose $n\geq2$ and the negative part of the Ricci curvature satisfies the quadratic bound
\[
 \operatorname{Ric}_{-}(x)\leq a^2(\ell+d(o,x))^{-2},
 \qquad a>0.
\]
Set $b=\min\{1,\sqrt{n-1}/a\}$. The curvature bound gives
$\tau\geq b(\ell+r)$, so $b(\ell+r)$ is a $1$-Lipschitz minorant of both terms defining the scale. Proposition~\ref{lem:rho-admissible} therefore guarantees
\[
 b(\ell+d(o,x))
 \leq\rho(x)\leq\ell+d(o,x).
\]
In particular,
\[
 \left\|\frac{f}{\rho}\right\|_p
 \simeq
 \left\|\frac{f}{\ell+d(o,\cdot)}\right\|_p.
\]
If $\operatorname{Ric}_{-}\not\equiv0$ is supported in
$B(o,R)$, the quadratic bound holds with
$a=(\ell+R)\|\operatorname{Ric}_{-}\|_\infty^{1/2}$.

\item
Suppose that $M$ is compact and $n\geq2$. Put $D=\operatorname{diam}(M)$ and let $A=\sqrt{(n-1)/\|\operatorname{Ric}_{-}\|_\infty}$, interpreted as
$+\infty$ when $\operatorname{Ric}_{-}\equiv0$. Since $\tau\geq A$,
\[
 0<\min\{\ell,A\}\leq\rho(x)\leq\ell+D<\infty.
\]
Thus the canonical scale is bounded above and below by positive constants. It serves as a fixed localisation
length, and $\|f/\rho\|_p\simeq\|f\|_p$, with constants depending on $M$ and $\ell$.

On a compact connected manifold, the kernel of $\Delta$ consists of constants. We therefore define $\Delta^{-\alpha}$, $\alpha>0$, as the spectral inverse on the orthogonal complement of constants and extend it by zero on constants. In particular,
\[
 \Delta^{-\alpha}1=0,
 \qquad
 \Delta^{-\alpha}f
 =\Delta^{-\alpha}(f-f_M),
 \qquad
 f_M=\fint_M f\,d\mu.
\]
For example, $\Delta\Delta^{-1}f=f-f_M$.
We use this convention throughout the paper.
\end{enumerate}
\end{remark}

\subsection{Adapted covering and partition of unity}

We combine the standard variable-radius covering with a smooth partition of unity adapted to the scale. The covering is obtained by maximal packing as in \cite[Lemma~2.4]{SC1992}. For the partition we use the local Cheeger--Colding cutoff construction \cite[Theorem~6.33]{CheegerColding1996}, following
\cite[Section~5.3]{Carron2017} and \cite[Lemma~2.3]{DevyverRuss2022}.

\begin{proposition}\label{lem:cover}
Let $\sigma$ be a Ricci-admissible scale with constant $C_R$, and suppose that \eqref{eq:Dscale} holds with constants $c_0,C_D$. Fix $A\geq6$, put $L_0=\operatorname{Lip}\sigma$, and choose $\varepsilon>0$ so that
\begin{equation*}
\varepsilon\leq1,\qquad
 A\varepsilon L_0\leq\tfrac14,\qquad
 16A\varepsilon\leq c_0.
\end{equation*}
There are a countable index set $I$ and points $x_i\in M$,
$i\in I$, such that, with $r_i=\varepsilon\sigma(x_i)$ and $B_i=B(x_i,r_i)$,
\begin{equation*}
 M=\bigcup_{i\in I}B_i.
\end{equation*}
The balls $D_i=B(x_i,r_i/5)$ are pairwise disjoint. The enlarged family $\{AB_i:i\in I\}$ is locally finite, and
\begin{equation}\label{eq:cover-overlap}
 \sum_{i\in I}\mathbf1_{AB_i}(x)\leq N
 \qquad\text{for every }x\in M.
\end{equation}
Moreover,
\begin{equation*}
AB_i\cap AB_j\neq\emptyset
 \quad\implies\quad
 \tfrac12r_i\leq r_j\leq2r_i.
\end{equation*}
There is a smooth partition of unity $\{\chi_i:i\in I\}$
on $M$ satisfying
\begin{align*}
0\leq\chi_i\leq1,\qquad
 \sum_{i\in I}\chi_i=1,\qquad
 \operatorname{supp}\chi_i\subset2B_i,\\
 |d\chi_i|\leq Cr_i^{-1},\qquad
 |\Delta\chi_i|\leq Cr_i^{-2}.
\end{align*}
Here $N$ depends only on $A,C_D$, and $C$ depends only on
$n,C_R,A,C_D$.
\end{proposition}

\begin{proof}
For $x\in M$, put $r_x=\varepsilon\sigma(x)$. Choose a maximal pairwise disjoint family $D_i=B(x_i,r_i/5)$ from $\{B(x,r_x/5):x\in M\}$. Second countability makes the index set finite or countable. For every $x$, maximality gives an $i$ such that
\begin{equation*}
d(x,x_i)<\frac{r_x+r_i}{5},\qquad
 |r_x-r_i|\leq\frac{\varepsilon L_0}{5}(r_x+r_i)\le \frac{r_x+r_i}{4}.
\end{equation*}
Thus $r_x\leq 5r_i/3\le  2r_i$ and $d(x,x_i)<3r_i/5<r_i$,
proving $M=\bigcup_iB_i$. Likewise, if $AB_i\cap AB_j\neq \emptyset$, then
\begin{equation*}
|r_i-r_j|\leq A\varepsilon L_0(r_i+r_j)\le \frac{r_i+r_j}{4},
\end{equation*}
so $r_i/2 \leq r_j\leq2r_i$.

To prove bounded overlap, fix $z\in M$ and put $I_z=\{i:z\in AB_i\}$. For $i\in I_z$, the Lipschitz bound supplies $|r_z-r_i|\leq A\varepsilon L_0r_i$, and hence
$2r_z/3\leq r_i\leq2r_z$. For $Q=B(z,3Ar_z)$, the triangle inequality and \eqref{eq:Dscale} yield
\begin{equation*}
D_i\subset Q\subset B(x_i,8Ar_i),\qquad
 \mu(Q)\leq C_D^m\mu(D_i),
 \quad m=\lceil\log_2(40A)\rceil.
\end{equation*}
For each finite $J\subset I_z$, disjointness therefore implies
\begin{equation*}
\#J\,C_D^{-m}\mu(Q)
 \leq\sum_{i\in J}\mu(D_i)\leq\mu(Q).
\end{equation*}
Thus \eqref{eq:cover-overlap} holds with $N=C_D^m$.

For local finiteness, fix a nonempty compact set $K\subset M$ and put $m_K=\min_K\sigma>0$ and $M_K=\max_K\sigma$. Whenever $AB_i$ meets $K$, choose $y\in AB_i \cap K$. Then $|\sigma(y)-\sigma(x_i)|\le A \varepsilon L_0 \sigma(x_i)\le \sigma(x_i)/4$.
Consequently, $2\sigma(y)/3\le \sigma(x_i) \le 2\sigma(y)$.
Since $y\in K$, we have $2m_K/3\leq \sigma(x_i)\leq 2M_K$ and $d(x_i,K)\leq d(x_i,y)\leq A\varepsilon\sigma(x_i)\leq 2A\varepsilon M_K$. The corresponding centres lie in a compact neighbourhood of $K$. Their disjoint balls $D_i$ have radii uniformly bounded below, so these centres are uniformly separated. There can therefore be only finitely many of them.

We now construct the smooth partition. On $6B_i$, the
Lipschitz bound gives $\sigma\geq\sigma(x_i)/2$. Thus, for
$\widetilde g_i=r_i^{-2}g$,
\begin{equation*}
\operatorname{Ric}_{\widetilde g_i}
 \geq-4C_R\varepsilon^2\widetilde g_i
 \geq-4C_R\widetilde g_i.
\end{equation*}
After rescaling, the Cheeger--Colding construction cited above therefore supplies functions $\psi_i\in C_c^\infty(2B_i)$ with
\begin{equation}
 \begin{gathered}
 0\leq\psi_i\leq1,\qquad \psi_i=1\text{ on }B_i,\\
 |d\psi_i|\leq Cr_i^{-1},\qquad
 |\Delta\psi_i|\leq Cr_i^{-2}.
 \end{gathered}
\end{equation}
In dimension one, ordinary cutoffs satisfy the same bounds. If $2B_i=M$, take $\psi_i\equiv1$. Set $w=\sum_j\psi_j$ and $\chi_i=\psi_i/w$. The covering and \eqref{eq:cover-overlap} imply $1\leq w\leq N$. At each $x\in2B_i$ at most $N$ of the balls $2B_j$ contain $x$, and each such $j$ satisfies $r_i/2\leq r_j\leq2r_i$. Hence
\[
 |dw|\leq C r_i^{-1},\qquad |\Delta w|\leq C r_i^{-2}
 \quad\text{on }2B_i .
\]
By the product and chain rules applied to $\psi_i/w$, we have $|d\chi_i|\leq Cr_i^{-1}$ and $|\Delta\chi_i|\leq Cr_i^{-2}$. By construction, $\sum_i\chi_i=1$ and $\operatorname{supp}\chi_i \subset 2B_i$ as desired.

\end{proof}

\section{A local singular integral theorem}\label{sec:local-criterion}

Fix $B_0=B(x_0,R)$. We extend scalar functions and fields on $4B_0$ by zero to $M$. For $g\in L^1(4B_0)$ define the uncentred maximal operator
\begin{equation}\label{eq:rr-regional-maximal}
 \mathcal M_Rg(x)
 =\sup_{\substack{x\in B(y,r)\\0<r\leq16R}}
       \frac1{V(y,r)}\int_{B(y,r)}|g|\,d\mu.
\end{equation}
Under the doubling hypothesis
\eqref{eq:rr-regional-doubling} of Proposition~\ref{lem:rr-regional-good-lambda}, every scalar $g$ supported in $4B_0$ satisfies
\begin{equation}\label{eq:rr-regional-maximal-bounds}
 \mu\{\mathcal M_Rg>\lambda\}
 \leq\frac C\lambda\|g\|_1,
 \qquad
 \|\mathcal M_Rg\|_p\leq C_p\|g\|_p,
 \quad \lambda>0,\quad1<p<\infty.
\end{equation}
We give the covering argument to specify where doubling is used. For a local maximal theorem see \cite[Proposition~2.2]{LinStempakWang2013}. Fix $\lambda>0$ and a compact set $K\subset\{\mathcal M_Rg>\lambda\}$. Every ball $B$ with $r(B)\le 16R$ and $\int_B |g|\,d\mu > \lambda \mu(B)$ meets $4B_0$, hence has centre in $20B_0$. Take a finite cover of $K$ by these balls and select balls successively in decreasing order of radius, discarding those intersecting a selected ball. The selected balls $Q_j$ are disjoint and satisfy $K\subset\bigcup_j3Q_j$. Therefore,
\[
 \mu(K)
 \leq\sum_j\mu(3Q_j)
 \leq C_D^2\sum_j\mu(Q_j)
 \leq\frac{C_D^2}{\lambda}
          \sum_j\int_{Q_j}|g|\,d\mu
 \leq\frac{C_D^2}{\lambda}\|g\|_1.
\]
The two doubling comparisons have centres in $20B_0$
and base radii at most $32R$, so the stated local
hypothesis suffices. Inner regularity gives the weak
bound, and interpolation with the $L^\infty$ bound
gives the strong bounds. Finally, every ball with a positive average of $|g|$ and radius at most $16R$ lies in $36B_0$, so $\mathcal M_Rg=0$ outside $36B_0$.

\begin{proposition}
\label{lem:rr-regional-good-lambda}
Let $B_0=B(x_0,R)$ and assume that
\begin{equation}\label{eq:rr-regional-doubling}
 V(y,2r)\leq C_D V(y,r),
 \qquad y\in64B_0,\quad 0<r\leq128R.
\end{equation}
Fix $2<s<\infty$ and $0<\tilde c\leq1/100$.
Let $F\in L^2(T^*(4B_0))$ and let $f\in L^2(4B_0)$ be
nonnegative. Extend both by zero outside $4B_0$.

Suppose that, for every ball $E=B(z,r)$ with $z\in2B_0$ and
$0<r\leq\tilde cR$, there are one-forms $G_E,H_E$ such that
$F=G_E+H_E$ almost everywhere on $E$ and
\begin{align}
 \left(\fint_E |G_E|^2\,d\mu\right)^{1/2}
 &\leq C_*
   \left(\inf_{x\in E}\mathcal M_R(|f|^2)(x)\right)^{1/2},
 \label{eq:rr-regional-good}\\
 \left(\fint_E |H_E|^s\,d\mu\right)^{1/s}
 &\leq C_*\left[
   \left(\fint_{4E}|F|^2\,d\mu\right)^{1/2}
   +\left(\inf_{x\in E}\mathcal M_R(|f|^2)(x)\right)^{1/2}
   \right].
 \label{eq:rr-regional-harmonic}
\end{align}
The constant $C_*$ is independent of $E$.

Write
\begin{equation*}
\Omega_\lambda=\{x\in M:\mathcal M_R(|F|^2)(x)>\lambda\},
 \qquad d_0=\max\{1,\log_2 C_D\}.
\end{equation*}
There exist $C_{\mathrm{th}},C,K_0>1$, depending only on
$s,\tilde c,C_D,C_*$, with the following property.
For $1\leq a<b\leq3/2$, set
\begin{equation}\label{eq:rr-regional-threshold}
 \lambda_0=
 \frac{C_{\mathrm{th}}}{(b-a)^{d_0}}
 \frac{\|F\|_{L^2(4B_0)}^2}{\mu(B_0)}.
\end{equation}
Then, for every $\lambda\geq\lambda_0$, $K\geq K_0$ and
$0<\gamma<1$,
\begin{equation}\label{eq:rr-regional-good-lambda}
 \begin{aligned}
 \mu(\Omega_{K\lambda}\cap aB_0)
 &\leq C\bigl(\gamma K^{-1}+K^{-s/2}\bigr)
               \mu(\Omega_\lambda\cap bB_0)\\
 &\quad+\mu\{x\in M:\mathcal M_R(|f|^2)(x)>\gamma\lambda\}.
 \end{aligned}
\end{equation}
\end{proposition}

\begin{proof}
We localise the good-$\lambda$ argument of
\cite[Lemma~3.1 and Proposition~3.2]{AC2005}.
We may assume $\|F\|_{L^2(4B_0)}>0$. Fix the parameters in
the statement and put
\[
 A=\Omega_{K\lambda}\cap aB_0
     \cap\{x\in M:\mathcal M_R(|f|^2)(x)\leq\gamma\lambda\}.
\]
It suffices to estimate $\mu(A)$. We may therefore assume $A\ne \emptyset$.

\smallskip\noindent
\emph{Step 1. A Whitney covering.}
We seek balls $Q_j$ covering $A$ such that the decomposition of $F$ applies on $D_j=32Q_j$. On each $D_j$ we need two estimates: a bound for the average of $|F|^2$ on $4D_j$ and a bound for the infimum of $\mathcal M_R(|f|^2)$ on $D_j$.

We first show how the threshold $\lambda_0$ controls the sizes
of these balls. Put $\delta=b-a$ and
$h=\tilde c\,\delta R/8$, so that
\[
 2h\leq\tilde cR,\qquad 8h\leq\delta R.
\]
Since $B_0\subset B(x,3R)$ for $x\in2B_0$, iteration of
\eqref{eq:rr-regional-doubling} at $x$ gives
\begin{equation}\label{eq:rr-regional-volume-lower}
 V(x,r)\geq c_D(r/R)^{d_0}\mu(B_0),
 \qquad x\in2B_0,\quad 0<r\leq R,
\end{equation}
where $c_D>0$ depends only on $C_D$. The weak $(1,1)$ bound
in \eqref{eq:rr-regional-maximal-bounds} and the choice of threshold in
\eqref{eq:rr-regional-threshold} yield
\[
 \mu(\Omega_\lambda)
 \leq \frac{C}{\lambda}\|F\|_{L^2(4B_0)}^2
 \leq \frac{C}{C_{\mathrm{th}}}\delta^{d_0}\mu(B_0).
\]
Choose $C_{\mathrm{th}}$ large enough that the last expression
is smaller than
\begin{equation*}
c_D(h/R)^{d_0}\mu(B_0) = c_D 8^{-d_0} (\tilde c\,\delta)^{d_0} \mu(B_0).
\end{equation*}
By \eqref{eq:rr-regional-volume-lower}, every ball $B(x,h)$
with $x\in aB_0$ then meets $\Omega_\lambda^c$. In particular,
\begin{equation}\label{eq:rr-regional-whitney-small}
 0<d(x,\Omega_\lambda^c)<h,\qquad x\in A.
\end{equation}
Here we used that $\Omega_\lambda$ is open and that
$A\subset\Omega_{K\lambda}\subset\Omega_\lambda$.

For $x\in A$, put $r_x=d(x,\Omega_\lambda^c)/16$.
Apply the $5r$-covering lemma to the balls $B(x,r_x/5)$,
$x\in A$. We obtain a countable family
$Q_j=B(x_j,r_j)$, with $x_j\in A$ and $r_j=r_{x_j}$, such that
\begin{equation}\label{eq:rr-regional-whitney-cover}
 A\subset\bigcup_j Q_j,\qquad
 Q_j/5\ \text{are pairwise disjoint},\qquad
 Q_j\subset\Omega_\lambda.
\end{equation}
The last inclusion follows from
$d(x_j,\Omega_\lambda^c)=16r_j$.

Set $D_j=32Q_j$. By \eqref{eq:rr-regional-whitney-small},
\[
 r(D_j)=32r_j<2h\leq\tilde cR,\qquad
 r(4D_j)=128r_j<8h\leq(b-a)R.
\]
Since $x_j\in aB_0 \subset 2B_0$, the decomposition applies on $D_j$ and $4D_j\subset bB_0$. Choose $z_j\in\Omega_\lambda^c$ with $d(x_j,z_j)<17r_j$. Thus $z_j\in D_j$. The ball $4D_j$
contains $z_j$ and has radius less than $16R$, so its average
is bounded by $\mathcal M_R(|F|^2)(z_j)$. Since $x_j$ belongs to $A$, the two estimates read
\begin{equation}\label{eq:rr-regional-neighbor-average}
 \begin{aligned}
 \fint_{4D_j}|F|^2\,d\mu
 &\leq \mathcal M_R(|F|^2)(z_j)\leq\lambda,\\
 \inf_{x\in D_j}\mathcal M_R(|f|^2)(x)
 &\leq \mathcal M_R(|f|^2)(x_j)\leq\gamma\lambda.
 \end{aligned}
\end{equation}

We also record the volume estimate needed when summing over $j$.
The balls $Q_j/5$ are disjoint subsets of
$\Omega_\lambda\cap bB_0$, and each $D_j$ is the concentric
dilation of $Q_j/5$ by a factor of $160$. By local doubling,
\begin{equation}\label{eq:rr-regional-whitney-sum}
 \sum_j\mu(D_j)
 \leq C_D^8\sum_j\mu(Q_j/5)
 \leq C_D^8\,\mu(\Omega_\lambda\cap bB_0).
\end{equation}
All these volume comparisons are centred at $x_j\in aB_0$
and use radii smaller than $r(4D_j)$.

\smallskip\noindent
\emph{Step 2. Localisation.}
The decomposition $F=G_{D_j}+H_{D_j}$ is available on $D_j$,
whereas $\mathcal M_R(|F|^2)(x)$ uses balls that can extend
outside $D_j$. We prove that, for $x\in Q_j$, every ball
whose average exceeds $K\lambda$ is contained in $D_j$.
Consequently,
\begin{equation}\label{eq:rr-regional-localization}
 \Omega_{K\lambda}\cap Q_j
 \subset
 \{x\in Q_j:\mathcal M_R(\mathbf1_{D_j}|F|^2)(x)>K\lambda\}.
\end{equation}

Fix $x\in Q_j$ and let $B(y,r)$ contain $x$, with
$0<r\leq16R$. For $r\geq8r_j$, we claim that the average is at most
$C_D^2\lambda$.

If $8r_j\leq r\leq R$, use the point $z_j\in\Omega_\lambda^c$
chosen in Step~1. Indeed,
\begin{equation*}
d(y,z_j)<r+r_j+17r_j<4r.
\end{equation*}
Thus $B(y,4r)$ contains $z_j$ and has radius at most
$4R$. By doubling and the definition of $\Omega_\lambda$,
\begin{equation}\label{eq:goodlambda-2}
 \fint_{B(y,r)}|F|^2\,d\mu
 \leq C_D^2\fint_{B(y,4r)}|F|^2\,d\mu
 \leq C_D^2\mathcal M_R(|F|^2)(z_j)
 \leq C_D^2\lambda.
\end{equation}

If $R<r\leq16R$, use the total $L^2$ norm of $F$.
Since $x\in Q_j\subset bB_0$, every $w\in B_0$ satisfies
\begin{equation*}
d(w,y)<R+bR+r<4r.
\end{equation*}
Hence $\mu(B_0)\leq V(y,4r)\leq C_D^2V(y,r)$, and
\eqref{eq:rr-regional-threshold} gives
\begin{equation}\label{eq:goodlambda-1}
 \fint_{B(y,r)}|F|^2\,d\mu
 \leq C_D^2\frac{\|F\|_{L^2(4B_0)}^2}{\mu(B_0)}
 \leq C_D^2\lambda.
\end{equation}
In both comparisons $y\in18B_0$ and the larger doubling
step starts at radius $2r\leq32R$, within the range of
\eqref{eq:rr-regional-doubling}.

Take $K_0=\max\{2,C_D^2\}$. By \eqref{eq:goodlambda-2}
and \eqref{eq:goodlambda-1}, an average greater than
$K\lambda$ requires $r<8r_j$. For every $w\in B(y,r)$ we then have
\[
 d(w,x_j)<2r+r_j<17r_j,
\]
so $B(y,r)\subset17Q_j\subset D_j$. Thus every average exceeding $K\lambda$ at $x$ is an average
of $\mathbf1_{D_j}|F|^2$ on the same ball. This proves
\eqref{eq:rr-regional-localization}.

\smallskip\noindent
\emph{Step 3. Estimates of $\mu(\Omega_{K\lambda}\cap Q_j)$.}
We show that $G_{D_j}$ contributes the factor $\gamma/K$
and $H_{D_j}$ contributes the factor $K^{-s/2}$.
We can then sum over the balls using \eqref{eq:rr-regional-whitney-sum}.

Fix $j$. Write $G_j=G_{D_j}$ and $H_j=H_{D_j}$, extending
both by zero outside $D_j$. Applying
\eqref{eq:rr-regional-good} and \eqref{eq:rr-regional-harmonic}
with the bounds in \eqref{eq:rr-regional-neighbor-average}, we obtain
\begin{equation}\label{eq:rr-regional-decomposition-masses}
 \begin{aligned}
 \int_{D_j}|G_j|^2\,d\mu
 &\leq C_*^2\gamma\lambda\,\mu(D_j),\\
 \int_{D_j}|H_j|^s\,d\mu
 &\leq C_*^s(\sqrt{\lambda}+\sqrt{\gamma\lambda})^s\mu(D_j)
 \leq (2C_*)^s\lambda^{s/2}\mu(D_j).
 \end{aligned}
\end{equation}

On $M$ we have
$\mathbf1_{D_j}|F|^2\leq2|G_j|^2+2|H_j|^2$.
If the average of the left-hand side on a ball exceeds
$K\lambda$, then the average of $|G_j|^2$ or that of
$|H_j|^2$ exceeds $K\lambda/4$.
Thus \eqref{eq:rr-regional-localization} yields
\begin{equation}
 \Omega_{K\lambda}\cap Q_j
 \subset
 \{\mathcal M_R(|G_j|^2)>K\lambda/4\}
 \,\cup\,
 \{\mathcal M_R(|H_j|^2)> K\lambda/4\}.
\end{equation}

The functions $|G_j|^2$ and $|H_j|^2$ are supported in
$D_j\subset4B_0$. Apply the weak $(1,1)$ maximal estimate to
$|G_j|^2$ and the strong $(s/2,s/2)$ estimate to $|H_j|^2$.
By \eqref{eq:rr-regional-decomposition-masses},
\begin{equation}\label{eq:rr-regional-one-ball}
 \begin{aligned}
 \mu(\Omega_{K\lambda}\cap Q_j)
 &\leq
 \frac{C}{K\lambda}\int_{D_j}|G_j|^2\,d\mu
 +\frac{C}{(K\lambda)^{s/2}}\int_{D_j}|H_j|^s\,d\mu\\
 &\leq C\bigl(\gamma K^{-1}+K^{-s/2}\bigr)\mu(D_j).
 \end{aligned}
\end{equation}
Finally, $A\subset\Omega_{K\lambda}\cap\bigcup_j Q_j$ by
\eqref{eq:rr-regional-whitney-cover}. Summing
\eqref{eq:rr-regional-one-ball} and applying
\eqref{eq:rr-regional-whitney-sum}, we conclude that
\[
 \mu(A)
 \leq \sum_j\mu(\Omega_{K\lambda}\cap Q_j)
 \leq C\bigl(\gamma K^{-1}+K^{-s/2}\bigr)
          \mu(\Omega_\lambda\cap bB_0).
\]
Adding the measure of
$\{\mathcal M_R(|f|^2)>\gamma\lambda\}$ proves
\eqref{eq:rr-regional-good-lambda}.

\end{proof}

\begin{theorem}
\label{thm:RR-real-variable}
Let $B_0=B(x_0,R)$ satisfy the doubling estimate
\eqref{eq:rr-regional-doubling}. Let $2<p<s<\infty$,
let $F\in L^2(T^*(4B_0))$, and let $f\in L^p(4B_0)$ be
nonnegative. Suppose that on every ball $E=B(z,r)$ with
$z\in2B_0$ and $0<r\leq\tilde cR$, where
$0<\tilde c\leq1/100$, the one-form $F$ admits a decomposition
satisfying \eqref{eq:rr-regional-good} and
\eqref{eq:rr-regional-harmonic} as in
Proposition~\ref{lem:rr-regional-good-lambda}.
Then $F\in L^p(T^*B_0)$ and
\begin{equation}\label{eq:rr-regional-conclusion}
 \|F\|_{L^p(B_0)}
 \leq C_p\left(
       \|f\|_{L^p(4B_0)}
       +\mu(B_0)^{1/p-1/2}\|F\|_{L^2(4B_0)}
       \right).
\end{equation}
The constant $C_p$ depends only on $p,s,\tilde c,C_D,C_*$.
\end{theorem}

\begin{proof}
We adapt the argument of \cite[Corollary~3.3]{AC2005}. As in
Proposition~\ref{lem:rr-regional-good-lambda}, extend $F$
and $f$ by zero outside $4B_0$ and write
\begin{equation*}
\Omega_\lambda=\{x\in M:\mathcal M_R(|F|^2)(x)>\lambda\}.
\end{equation*}

For $1\leq a\leq3/2$ and $T>0$, define
\begin{equation}\label{eq:rr-regional-truncated-moment}
\begin{aligned}
 \mathcal J_a(T) &:=\frac p2\int_0^T \lambda^{p/2-1}\mu(\Omega_\lambda\cap aB_0)\,d\lambda\\
 &= \int_{aB_0}\min\{\mathcal M_R(|F|^2),T\}^{p/2}\,d\mu.
\end{aligned}
\end{equation}
In particular, for each fixed $T$,
\begin{equation}\label{eq:rr-regional-finite-height}
 \sup_{1\leq a\leq3/2}\mathcal J_a(T)
 \leq T^{p/2}\mu(2B_0)<\infty.
\end{equation}
The Lebesgue differentiation theorem gives $|F|^2\leq\mathcal M_R(|F|^2)$ almost everywhere on $B_0$. By \eqref{eq:rr-regional-truncated-moment} and monotone convergence,
\begin{equation}\label{eq:rr-regional-moment-target}
 \int_{B_0}|F|^p\,d\mu
 \leq \lim_{T\to\infty}\mathcal J_1(T).
\end{equation}
It therefore suffices to bound $\mathcal J_1(T)$ independently of $T$.

To do so, fix $1\leq a<b\leq3/2$. We integrate
\eqref{eq:rr-regional-good-lambda} above the threshold
$\lambda_0$ from \eqref{eq:rr-regional-threshold}. Let $K\geq K_0$, $0<\gamma<1$, and write
$\eta=C(\gamma K^{-1}+K^{-s/2})$, with $C$ the constant
in \eqref{eq:rr-regional-good-lambda}. For every $\lambda>0$,
\begin{align*}
 \mu(\Omega_{K\lambda}\cap aB_0)
 &\leq \mathbf1_{\{\lambda<\lambda_0\}}\mu(aB_0)
       +\eta\,\mu(\Omega_\lambda\cap bB_0)\\
 &\quad+\mu\{\mathcal M_R(|f|^2)>\gamma\lambda\}.
\end{align*}
Integrating against
$\tfrac p2 K^{p/2}\lambda^{p/2-1}\,d\lambda$ from $0$ to $T/K$
gives
\begin{equation}\label{eq:rr-regional-integrated-levels}
\begin{aligned}
 \mathcal J_a(T)&\leq \mu(aB_0)(K\lambda_0)^{p/2}
       +K^{p/2}\eta\,\mathcal J_b(T/K)\\
 &\quad+\left(\frac K\gamma\right)^{p/2}
       \|\mathcal M_R(|f|^2)\|_{L^{p/2}(M)}^{p/2}.
\end{aligned}
\end{equation}
We estimate the first and last terms separately. For the first, use $\mu(aB_0)\leq C_D\mu(B_0)$ and substitute \eqref{eq:rr-regional-threshold} to obtain
\begin{equation}
 \mu(aB_0)(K\lambda_0)^{p/2}
 \leq \frac{C K^{p/2}}{(b-a)^{d_0 p/2}}
          \mu(B_0)^{1-p/2}\|F\|_2^p.
\end{equation}
For the last term, $p/2>1$, so the strong maximal
estimate in \eqref{eq:rr-regional-maximal-bounds} yields
\begin{equation}\label{eq:rr-regional-data-moment}
 \|\mathcal M_R(|f|^2)\|_{L^{p/2}(M)}^{p/2}
 \leq C_p\|f\|_p^p.
\end{equation}
Set
\begin{equation*}
N(p) = \|f\|_p^p+\mu(B_0)^{1-p/2}\|F\|_2^p.
\end{equation*}
Combining \eqref{eq:rr-regional-integrated-levels}--%
\eqref{eq:rr-regional-data-moment} and using $T/K\leq T$
and $b-a\leq1$, we obtain
\begin{equation}\label{eq:rr-regional-nested-iteration}
\begin{aligned}
 \mathcal J_a(T)&\leq\theta\,\mathcal J_b(T)
       +\frac{C_{K,\gamma}}{(b-a)^{d_0 p/2}}N(p),\\
 \theta&=K^{p/2}\eta=C\bigl(\gamma K^{p/2-1}+K^{(p-s)/2}\bigr).
 \end{aligned}
\end{equation}

Choose $K$ and $\gamma$ to ensure
\begin{equation}\label{eq:rr-regional-contraction}
 2^{d_0 p/2} \theta \leq \tfrac12.
\end{equation}
Since $p<s$, we may first increase $K\geq K_0$ and then decrease
$\gamma\in(0,1)$ to achieve, respectively,
\[
 2^{d_0p/2} C K^{(p-s)/2}\leq\tfrac14,
 \qquad
 2^{d_0p/2} C\gamma K^{p/2-1}\leq\tfrac14.
\]
Both choices depend only on the parameters in the statement.

Take
\begin{equation*}
a_j=\frac32-2^{-j-1},\qquad j\geq0.
\end{equation*}
Then $a_0=1$ and $a_{j+1}-a_j=2^{-j-2}$. Iterating
\eqref{eq:rr-regional-nested-iteration} with
$(a,b)=(a_j,a_{j+1})$ gives
\begin{equation*}
\mathcal J_1(T)
 \leq \theta^m\mathcal J_{a_m}(T)
      +C_p\,2^{d_0 p} N(p)
           \sum_{j=0}^{m-1}(2^{d_0 p/2}\theta)^j.
\end{equation*}
At fixed $T$, the first term tends to zero as $m\to\infty$
by \eqref{eq:rr-regional-finite-height}. The geometric sum is at
most $2$ by \eqref{eq:rr-regional-contraction}. Hence
\begin{equation*}
 \mathcal J_1(T)
 \leq C_p\left(
       \|f\|_p^p+\mu(B_0)^{1-p/2}\|F\|_2^p
       \right),
 \qquad T>0.
\end{equation*}
Now let $T\to\infty$ in \eqref{eq:rr-regional-moment-target}
and take the $p$th root. This proves
\eqref{eq:rr-regional-conclusion}.
\end{proof}


\section{The reverse Riesz inequality}\label{sec:RR-preparations}

Throughout Sections~\ref{sec:RR-preparations}--\ref{sec:Riesz},
$M$ is a smooth, complete, connected Riemannian manifold without
boundary, and $\sigma=\rho$ is the scale in \eqref{eq:radius-envelope}.

\begin{theorem}\label{thm:section-reverse}
For every $1<p<\infty$ there is $C_p<\infty$ such that
\[
 \|\Delta^{1/2}f\|_p
 \leq C_p\bigl(\|df\|_p+\|f/\rho\|_p\bigr),
 \qquad f\in C_c^\infty(M).
\]
\end{theorem}

We prove Theorem~\ref{main:A}\,\textup{(i)} by localising the pairing
with $\Delta^{1/2}f$ on balls of radius comparable to $\rho$. The same covering is used in Sections~\ref{sec:RR-preparations}--\ref{sec:Riesz}.
The proofs below use only Ricci-admissibility and the Lipschitz bound
for $\sigma$. They therefore apply with any such scale in place of $\rho$.

Fix $A\geq4096$, put $L_0=\operatorname{Lip}\sigma$,
and let $c_0,C_D,C_P$ be admissibility constants supplied
by Proposition~\ref{lem:rho-admissible}. Let $c_*$ be the
constant in Lemma~\ref{lem:scale-parabolic-mean-value}.
Choose $\varepsilon>0$ such that
\[
 \varepsilon\leq\min\{1,c_*\},\qquad
 A\varepsilon L_0\leq\tfrac14,\qquad
 16A\varepsilon\leq c_0.
\]
If $M$ is compact, impose also
\begin{equation}\label{eq:RR-compact-cap}
 \varepsilon<
 \frac{\operatorname{diam}M}{100A\max_M\sigma}.
\end{equation}
With these parameters, Proposition~\ref{lem:cover} provides points $x_i$,
balls $B_i$ and a partition of unity $\{\chi_i\}_{i\in I}$ satisfying
\[
 r_i=\varepsilon\sigma(x_i),\qquad
 B_i=B(x_i,r_i),\qquad i\in I,
\]
\[
 M=\bigcup_{i\in I}B_i,\qquad
 \sum_{i\in I}\chi_i=1,\qquad
 \operatorname{supp}\chi_i\subset2B_i.
\]
The family $\{AB_i\}_{i\in I}$ is locally finite with
uniformly bounded overlap, and $|d\chi_i|\leq Cr_i^{-1}$.
All covering indices below refer to this fixed family.

We record the admissibility observation that will be used
throughout the proofs. For $y\in AB_i$,
\[
 \tfrac34\sigma(x_i)\leq\sigma(y)
                       \leq\tfrac54\sigma(x_i).
\]
Consequently, every ball $B(y,s)$ with
\begin{equation}\label{eq:RR-admissible-balls}
 y\in AB_i,\qquad 0<s\leq Ar_i
\end{equation}
is admissible for the scale-local estimates, since
\[
 s\leq A\varepsilon\sigma(x_i)
   \leq c_0\sigma(x_i)/16<c_0\sigma(y).
\]
This observation covers all the volume and Poincar\'e
comparisons below. In particular, the heat-kernel estimate uses centres in $32B_i$ and comparison radii at most
$256r_i$. In the later real-variable application with
$B_0=8B_i$, the comparison balls are contained in
$2560B_i\subset AB_i$.
Scale comparability also gives
\begin{equation}\label{eq:RR-local-Ricci}
 \operatorname{Ric}\geq-Cr_i^{-2}g
 \qquad\text{on }AB_i.
\end{equation}
In dimension one the corresponding local estimates
follow directly in arclength coordinates.

\subsection{Dirichlet energy and local heat kernel estimates}
For $s>0$, define
\begin{equation}\label{eq:RR-truncated-root}
 \mathcal F_s(\Delta)g=\frac1{\sqrt\pi}
            \int_0^{s^2}P_tg\,\frac{dt}{\sqrt t},
 \qquad \mathcal T_sg=d\mathcal F_s(\Delta)g.
\end{equation}
The integral converges strongly on $L^2$. The spectral
theorem and the energy identity give
\begin{equation}\label{eq:RR-truncated-L2}
 \|\mathcal F_s(\Delta)\|_{2\to2}\leq\frac{2s}{\sqrt\pi},
 \qquad \|\mathcal T_s\|_{2\to2}\leq1.
\end{equation}
Indeed, the multiplier of $\Delta^{1/2}\mathcal F_s(\Delta)$ is
$\pi^{-1/2}\int_0^{s^2\lambda}e^{-a}a^{-1/2}\,da\leq1$.

\begin{lemma}\label{lem:RR-Friedrichs}
Fix $i\in I$. Let $B=B(x,r)$, where $x\in16B_i$ and
$0<r\leq r_i$. Then
\begin{equation}
 \|v\|_{L^2(B)}\leq Cr\|dv\|_{L^2(B)},
 \qquad v\in W_0^{1,2}(B),
\end{equation}
where
$W_0^{1,2}(B)=\overline{C_c^\infty(B)}^{\,W^{1,2}(B)}$.
The constant depends only on $C_D,C_P$ and is independent
of $i,x,r$.
\end{lemma}

\begin{proof}
Let $v\in C_c^\infty(B)$ and extend it by zero to $M$.
Choose a point $z\in M$ with $d(x,z)=3r/2$ as in
Remark~\ref{rem:RR-Friedrichs-geometry}.
Put $E=B(z,r/4)$. Then
\[
 E\subset2B\setminus\overline B,\qquad
 2B\subset B(z,4r)=16E.
\]
The reserved doubling estimates give
$\mu(2B)\leq C_D^4\mu(E)$.
Since $v=0$ on $E$,
\[
 \mu(2B)|v_{2B}|^2
 \leq C_D^4\int_E|v-v_{2B}|^2\,d\mu
 \leq C_D^4\int_{2B}|v-v_{2B}|^2\,d\mu.
\]
Applying the Poincar\'e inequality on $2B$ to the zero extension yields
\begin{equation}
 \mu(2B)|v_{2B}|^2
 \leq4C_D^4C_Pr^2\int_B|dv|^2\,d\mu.
\end{equation}
Using the variance identity on $2B$ and applying Poincar\'e's inequality
once more, we obtain
\[
 \begin{aligned}
 \|v\|_{L^2(B)}^2
 &=\int_{2B}|v-v_{2B}|^2\,d\mu
                      +\mu(2B)|v_{2B}|^2\\
 &\leq4C_P(1+C_D^4)r^2\int_B|dv|^2\,d\mu.
 \end{aligned}
\]
Taking square roots and passing to the closure proves
the assertion.
\end{proof}

\begin{remark}\label{rem:RR-Friedrichs-geometry}
We explain the existence of the point $z$ used above.
On a complete noncompact manifold, a minimising ray from
$x$ supplies a point at distance $3r/2$ \cite{Petersen2016}.
If $M$ is compact, put $D=\operatorname{diam}M$ and
choose diameter-realising points $z_1,z_2$. Since
$D\leq d(z_1,x)+d(x,z_2)$, some point $y$ satisfies
$d(x,y)\geq D/2$. The restriction
\eqref{eq:RR-compact-cap} gives
\begin{equation*}
r\leq r_i\leq\varepsilon\max_M\sigma <D/(100A)<D/3.
\end{equation*}
A minimising geodesic from $x$ to $y$ therefore contains
the required point $z$.

The family in Lemma~\ref{lem:RR-Friedrichs} includes the
Dirichlet balls $4E$ used later in harmonic replacement.
Indeed, there $B_0=8B_i$ and $E=B(z,s)$ has
$z\in2B_0=16B_i$ and $s\leq r(B_0)/100$.
Thus $r(4E)=4s\leq8r_i/25<r_i$.
\end{remark}

\begin{lemma}\label{lem:rr-local-heat-kernel}
Let $p_t(x,y)$ be the heat kernel of $P_t$.
For every $i\in I$, $x,y\in32B_i$, and $0<t\leq r_i^2$,
\begin{equation}\label{eq:rr-local-differentiated-heat}
 |\Delta_xp_t(x,y)|
 \leq\frac{C}{t\sqrt{V(x,\sqrt t)V(y,\sqrt t)}}
       \exp\!\left(-\frac{d(x,y)^2}{Ct}\right).
\end{equation}
The kernel of $\Delta\mathcal F_{r_i}(\Delta)$ away from the diagonal,
\[
 K_i(x,y)=\frac1{\sqrt\pi}\int_0^{r_i^2}
                   \Delta_xp_t(x,y)\,\frac{dt}{\sqrt t},
 \qquad x,y\in32B_i,\quad x\ne y,
\]
satisfies
\begin{equation}\label{eq:RR-offdiag-root}
 |K_i(x,y)|\leq\frac{C}{d(x,y)V(x,d(x,y))}.
\end{equation}
The constants are independent of $i,x,y,t$.
\end{lemma}

\begin{proof}
For $w\in M$ and $r>0$, put
\[
 W(w,r)=V\bigl(w,\min\{r,\varepsilon\sigma(w)\}\bigr).
\]
This function is continuous in $w$ and nondecreasing in $r$.
Since it is constant for $r\geq\varepsilon\sigma(w)$, the bound
$W(w,2r)\leq C_DW(w,r)$ holds for every $r>0$ by local doubling.
Fix $s>0$ and take $a=\tfrac12\min\{\sqrt{s},\varepsilon\sigma(w)\}$.
For $g\in L^2(M)$, positivity and Lemma~\ref{lem:scale-parabolic-mean-value}
on $B(w,a)\times(s/2-a^2,s/2)$ give
\[
 |P_{s/2}g(w)|^2
 \leq \frac{C}{a^2V(w,a)}
       \int_{s/2-a^2}^{s/2}\!\int_{B(w,a)}(P_\tau|g|)^2\,d\mu\,d\tau
 \leq \frac{C\|g\|_2^2}{V(w,a)} .
\]
Here the last inequality uses $L^2$ contractivity, and the estimate extends
to the upper time endpoint by continuity. By the semigroup identity and local doubling,
\[
 p_s(w,w)=\|p_{s/2}(w,\cdot)\|_2^2
 =\sup_{\|g\|_2=1}|P_{s/2}g(w)|^2
 \leq \frac{C}{W(w,\sqrt s)} ,
\]
since $W(w,\sqrt s)=V(w,2a)$.

Fix $x,y\in32B_i$ and $0<t\leq r_i^2$, and set $D=d(x,y)$. For
$\operatorname{Re}z>0$, write $\vartheta=\arg z$,
$r_z=(|z|/\cos\vartheta)^{1/2}$ and $h=(D^2/4)\operatorname{Re}(1/z)$.
The Davies--Gaffney estimate for $\Delta$ holds on $M$
by \cite[Theorem~3.3]{CS2008}. See also \cite[Section~4]{Sikora}.
Coulhon--Sikora's complex-time estimate \cite[Corollary~4.5]{CS2008}
therefore applies with volume function $W/C$, giving
\[
 |p_z(x,y)|\leq
 \frac{C(1+h)^\nu e^{-h}}
      {(\cos\vartheta)^\nu\sqrt{W(x,r_z)W(y,r_z)}} ,
\]
where $\nu$ is a volume-growth exponent obtained by iterating doubling.
On $|z-t|=t/2$ we have $|z|\simeq t$, $|\vartheta|\leq\pi/4$,
$\operatorname{Re}(1/z)\simeq t^{-1}$ and $r_z\geq\sqrt{t/2}$.
For $w=x,y$, $\varepsilon\sigma(w)\geq3r_i/4$ by scale comparability,
so $W(w,r_z)\geq V(w,\sqrt t/2)\geq C_D^{-1}V(w,\sqrt t)$.
We absorb the polynomial factor using $(1+h)^\nu e^{-h}\leq C_\nu e^{-h/2}$ to obtain
\begin{equation}
 \sup_{|z-t|=t/2}|p_z(x,y)|
 \leq \frac{C}{\sqrt{V(x,\sqrt t)V(y,\sqrt t)}}
       \exp\!\left(-\frac{D^2}{Ct}\right).
\end{equation}
By Cauchy's formula for the holomorphic heat kernel,
\begin{equation*}
|\Delta_xp_t(x,y)|=|\partial_t p_t(x,y)|
 \leq \frac{2}{t}\sup_{|z-t|=t/2}|p_z(x,y)|,
\end{equation*}
which proves \eqref{eq:rr-local-differentiated-heat}.

Finally, suppose $D>0$. The inclusion $B(x,D)\subset B(y,2D)$ and local
doubling yield a uniform exponent $\nu'>0$ such that
\begin{equation*}
\frac{V(x,D)}{\sqrt{V(x,\sqrt t)V(y,\sqrt t)}}
 \leq C\left(1+\frac{D}{\sqrt t}\right)^{\nu'}.
\end{equation*}
All these comparisons are admissible by
\eqref{eq:RR-admissible-balls}, since $D\leq64r_i$.
Integrating \eqref{eq:rr-local-differentiated-heat} against $dt/\sqrt{\pi t}$ and substituting $u=D/\sqrt t$, we obtain
\begin{equation*}
|K_i(x,y)|
 \leq \frac{C}{D\,V(x,D)}
       \int_{D/r_i}^{\infty}(1+u)^{\nu'} e^{-u^2/C}\,du
 \leq \frac{C}{D\,V(x,D)}.
\end{equation*}
This proves \eqref{eq:RR-offdiag-root}.

\end{proof}

\subsection{The short-time estimate}

We estimate $\mathcal T_{r_i}g=d\mathcal F_{r_i}(\Delta)g$
on $2B_i$, where $\{B_i\}_{i\in I}$ is the covering fixed at
the beginning of Section~\ref{sec:RR-preparations}.

For a nonnegative scalar function $h$, write
$P_*h=\sup_{t>0}P_th$. Since $(P_t)_{t>0}$ is a symmetric
contraction semigroup, Stein's maximal theorem gives
\begin{equation}\label{eq:RR-semigroup-maximal}
 \|P_*h\|_{L^p(M)}\leq C_p\|h\|_{L^p(M)},
 \qquad 1<p<\infty.
\end{equation}
This is the real-time case of \cite[Theorem~1.3]{Taggart2009}, with sector angle zero.

\begin{lemma}\label{lem:RR-far-input}
Fix $i\in I$. Let $\eta_i\in C_c^\infty(32B_i)$ satisfy
$0\leq\eta_i\leq1$ and $\eta_i=1$ on $16B_i$. Then, for
every scalar function $g\in L^2(M)$,
\begin{equation}\label{eq:rr-far-heat-gradient}
 \sup_{0<t\leq r_i^2}\sup_{x\in2B_i}
 |dP_t((1-\eta_i)g)(x)|
 \leq \frac{C}{r_i}
       \left(\fint_{16B_i}(P_*|g|)^2\,d\mu\right)^{1/2}.
\end{equation}
The constant is independent of $i$, $g$, and $\eta_i$.
\end{lemma}

\begin{proof}
Put $h=(1-\eta_i)g$ and $v(s)=P_sh$ for $s>0$.
Extend $v$ by zero for $s\leq0$ on $16B_i$. Since the $L^2$ initial trace is $h=0$ there, the time-boundary term
in the weak heat equation vanishes on this ball. The extension
is therefore caloric across $s=0$ and smooth by interior regularity
\cite[Section~7.1.3]{Evans2010}. It suffices to consider real-valued $g$, since the estimate then applies to its real and imaginary parts.

Fix $x\in2B_i$ and $0<t\leq r_i^2$. Put $r=r_i/4$ and write
\[
 Q_a=(t-a^2,t]\times B(x,a),\qquad M_r=\sup_{Q_r}|v|.
\]
We first bound $M_r$. The radius $2r=r_i/2$ is admissible
for Lemma~\ref{lem:scale-parabolic-mean-value}, since
$r_i=\varepsilon\sigma(x_i)$, $\varepsilon\leq c_*$, and
$\sigma(x)\geq3\sigma(x_i)/4$. Applying that lemma to
the nonnegative subsolution $|v|$ on $Q_{2r}$ gives
\[
 \begin{aligned}
 M_r^2
 &\leq \frac{C}{(2r)^2V(x,2r)}
        \int_{t-(2r)^2}^{t}\int_{B(x,2r)}
                      |v(s,y)|^2\,d\mu(y)\,ds\\
 &\leq C\fint_{B(x,2r)}(P_*|g|)^2\,d\mu
 \leq C\fint_{16B_i}(P_*|g|)^2\,d\mu.
 \end{aligned}
\]
Indeed, $v=0$ for $s\leq0$ and $|v(s)|\leq P_s|g|$ for
$s>0$. The last inequality follows from local doubling,
since $B(x,2r)\subset16B_i\subset B(x,18r_i)$.

We now estimate the gradient at $(t,x)$. For $\delta>0$,
choose a sign such that
\[
 u=M_r+\delta\pm v
 \qquad\text{satisfies}\qquad \partial_su(t,x)\leq0.
\]
Then $0<u\leq2M_r+\delta$ throughout $Q_r$. Apply the local
Li--Yau estimate \cite[Theorem~1.2]{LiYau1986} with zero potential,
parameter $2$ and elapsed time $r^2$. Use $B(x,r/2)$ as the inner ball in their estimate. The cutoff in
the proof is then supported in $B(x,r)$, where positivity and the heat
equation hold throughout the time interval of $Q_r$.
By \eqref{eq:RR-local-Ricci} we have
$\operatorname{Ric}\geq-Cr_i^{-2}g$ on $B(x,r)$. Hence
\[
 \frac{|dv(t,x)|^2}{u(t,x)^2}
 \leq
 \left(\frac{|du|^2}{u^2}
       -2\frac{\partial_su}{u}\right)(t,x)
 \leq \frac{C}{r_i^2}.
\]
Letting $\delta\downarrow0$ yields
$|dv(t,x)|\leq Cr_i^{-1}M_r$. The preceding bound for $M_r$
now proves \eqref{eq:rr-far-heat-gradient}.
\end{proof}

\begin{theorem}\label{prop:RR-shorttime}
For every $2<p<\infty$ and every scalar function
$g\in L^2(M)\cap L^p(M)$,
\begin{equation}\label{eq:RR-shorttime}
 \left\|\left(\sum_{i\in I}\mathbf1_{2B_i}
                  |\mathcal T_{r_i}g|^2\right)^{1/2}
 \right\|_{L^p(M)}
 \leq C_p\|g\|_{L^p(M)}.
\end{equation}
The constant depends only on $p$ and the fixed geometric
and covering constants.
\end{theorem}

\begin{proof}
Choose $\eta_i$ as in Lemma~\ref{lem:RR-far-input} and put
$g_i=\eta_i g$. We first estimate $\mathcal T_{r_i}g_i$ for
each $i$. Fix $i$ and take $\tilde c=1/100$ and $s=2p$ in
Theorem~\ref{thm:RR-real-variable}. Put
\begin{equation*}
B_0=8B_i,\qquad R=8r_i,\qquad
 F=(\mathcal T_{r_i}g_i)|_{4B_0},\qquad f=|g_i|.
\end{equation*}
The doubling hypothesis \eqref{eq:rr-regional-doubling} follows from
\eqref{eq:RR-admissible-balls}. Also $F\in L^2(T^*(4B_0))$ by
\eqref{eq:RR-truncated-L2}, and $g_i$ is supported in $4B_0=32B_i$.

Let $E = B(z,r)$ with $z\in 2B_0 = 16B_i$ and $r\le R/100$.
Split $g_i$ into two parts and define $u$ by
\begin{equation*}
g_{i,1}=\mathbf1_{8E}g_i,\qquad
 g_{i,2}=g_i-g_{i,1},\qquad
 u=\mathcal F_{r_i}(\Delta)g_{i,2}.
\end{equation*}
Thus $F=\mathcal T_{r_i}g_{i,1}+du$ on $4B_0$. Write
$m_E=(\inf_E\mathcal M_R(|g_i|^2))^{1/2}$. We claim that
\begin{equation}\label{eq:RR-local-forcing}
 \|\Delta u\|_{L^\infty(4E)}\leq C r^{-1}m_E.
\end{equation}
Indeed, if $x\in4E$ and $g_{i,2}(y)\ne0$, then
$x,y\in32B_i$ and $d(x,y)>4r$. Fix $x\in4E$ and set
\begin{equation*}
A_k(x)=\{y:2^kr\leq d(x,y)<2^{k+1}r\},\qquad k\geq2.
\end{equation*}
For each $k$ such that $A_k(x)$ meets the support of $g_{i,2}$,
the averaging ball $B(x,2^{k+1}r)$ contains $E$ and has radius below
the cap $16R$. Indeed, $x\in17B_i$ and $2^kr<49r_i$, so
$2^{k+1}r<98r_i<16R$. Lemma~\ref{lem:rr-local-heat-kernel},
doubling and Cauchy--Schwarz now give
\begin{align*}
 \int_{A_k(x)\cap32B_i}|K_i(x,y)g_{i,2}(y)|\,d\mu(y)
 &\leq \frac{C}{2^kr\,V(x,2^kr)}
       \int_{B(x,2^{k+1}r)}|g_i|\,d\mu\\
 &\leq \frac{C}{2^kr}
       \left(\fint_{B(x,2^{k+1}r)}|g_i|^2\,d\mu\right)^{1/2}
 \leq \frac{C m_E}{2^kr}.
\end{align*}
The input is supported in $32B_i$. Summing over the contributing annuli proves
\eqref{eq:RR-local-forcing}. Since the support of $g_{i,2}$ is at distance at least $4r$ from
$4E$, the off-diagonal kernel represents the distribution $\Delta u$
on $4E$.

Consider the Dirichlet problem
\begin{equation}\label{eq:Dirichletproblem}
\Delta v=\Delta u\quad\text{on }4E,\qquad
 v\in W_0^{1,2}(4E).
\end{equation}
The centre of $4E$ lies in $16B_i$ and its radius satisfies
$4r\leq 8r_i/25<r_i$. By Lemma~\ref{lem:RR-Friedrichs}, $\|\varphi\|_{L^2(4E)}\leq Cr\|d\varphi\|_{L^2(4E)}$
on $W_0^{1,2}(4E)$. In the equivalent energy norm
$\varphi\mapsto\|d\varphi\|_{L^2(4E)}$, the Dirichlet form is the
Hilbert space inner product, and \eqref{eq:RR-local-forcing} gives
\[
 \left|\int_{4E}(\Delta u)\overline\varphi\,d\mu\right|
 \leq Cr\mu(4E)^{1/2}\|\Delta u\|_{L^\infty(4E)}
                      \|d\varphi\|_{L^2(4E)} .
\]
The Lax--Milgram theorem \cite[Section~5.8]{GilbargTrudinger2001} yields a unique
weak solution. Testing \eqref{eq:Dirichletproblem} with $v$, we find
\begin{equation}\label{eq:RR-replacement-energy}
 \left(\fint_{4E}|dv|^2\,d\mu\right)^{1/2}
 \leq Cr\|\Delta u\|_{L^\infty(4E)}\leq C m_E.
\end{equation}

The $L^2$ bound \eqref{eq:RR-truncated-L2} and local doubling also show that
\begin{equation}\label{eq:RR-inner-input-energy}
\begin{aligned}
\left(\fint_{4E}|\mathcal T_{r_i}g_{i,1}|^2\,d\mu\right)^{1/2}
 &\leq \frac{\|g_i\|_{L^2(8E)}}{\mu(4E)^{1/2}}\\
 &\leq C\left(\fint_{8E}|g_i|^2\,d\mu\right)^{1/2}\leq C m_E,
\end{aligned}
\end{equation}
where the last inequality holds because $8E$ has radius at most $8R/100$.

Since $u-v$ is weakly harmonic on $4E$, its differential annihilates
every gradient of a test function supported there. Set
\begin{equation*}
G_E=\mathcal T_{r_i}g_{i,1}+dv,\qquad H_E=d(u-v).
\end{equation*}
Then $F=G_E+H_E$ a.e. on $4E$. Equations \eqref{eq:RR-replacement-energy}
and \eqref{eq:RR-inner-input-energy} give
\begin{equation}\label{eq:RR-good-on-four-E}
 \left(\fint_{4E}|G_E|^2\,d\mu\right)^{1/2}\leq C m_E.
\end{equation}
By local doubling, this implies \eqref{eq:rr-regional-good} on $E$. For $H_E$, apply the reverse H\"older inequality \eqref{loc:RH}
from Proposition~\ref{lem:rho-admissible} to $u-v$. Using
$H_E=F-G_E$ on $2E$, local doubling, and \eqref{eq:RR-good-on-four-E}, we obtain
\begin{align*}
\left(\fint_E|H_E|^s\,d\mu\right)^{1/s}
 &\leq C_s\left(\fint_{2E}|F-G_E|^2\,d\mu\right)^{1/2}\\
 &\leq C_s\left[
       \left(\fint_{4E}|F|^2\,d\mu\right)^{1/2}+m_E
       \right].
\end{align*}
This is \eqref{eq:rr-regional-harmonic}.

By Theorem~\ref{thm:RR-real-variable}, after restriction to $2B_i$,
\begin{equation}\label{eq:RR-near-input}
\begin{aligned}
 \|\mathcal T_{r_i}g_i\|_{L^p(2B_i)}
 &\leq C_p\left[\|g_i\|_p+
     \mu(8B_i)^{1/p-1/2}\|\mathcal T_{r_i}g_i\|_2\right]\\
 &\leq C_p\|g_i\|_p .
\end{aligned}
\end{equation}
The last line follows from \eqref{eq:RR-truncated-L2},
H\"older on $32B_i$, and $\mu(32B_i)\leq C\mu(8B_i)$.

For the remaining input $h_i=(1-\eta_i)g$, integrate
\eqref{eq:rr-far-heat-gradient} against $dt/\sqrt{\pi t}$ from $0$
to $r_i^2$. Integrals with lower endpoint $a>0$ converge in $L^2$
to $\mathcal T_{r_i}h_i$ as $a\downarrow0$ by spectral calculus.
By the pointwise bound of Lemma~\ref{lem:RR-far-input},
\begin{equation}
 |\mathcal T_{r_i}h_i(x)|
 \leq C\left(\fint_{16B_i}(P_*|g|)^2\,d\mu\right)^{1/2}
 \qquad\text{for almost every }x\in2B_i.
\end{equation}
Since $p/2>1$, Jensen's inequality supplies
\begin{align*}
\|\mathcal T_{r_i}h_i\|_{L^p(2B_i)}^p
 &\leq C_p\mu(2B_i)
       \left(\fint_{16B_i}(P_*|g|)^2\,d\mu\right)^{p/2}\\
 &\leq C_p\frac{\mu(2B_i)}{\mu(16B_i)}
             \int_{16B_i}(P_*|g|)^p\,d\mu
 \leq C_p\int_{16B_i}(P_*|g|)^p\,d\mu.
\end{align*}
By bounded overlap and \eqref{eq:RR-semigroup-maximal},
\begin{equation}\label{eq:RR-far-summed}
 \sum_{i\in I}\|\mathcal T_{r_i}h_i\|_{L^p(2B_i)}^p
 \leq C_p\|P_*|g|\|_p^p
 \leq C_p\|g\|_p^p.
\end{equation}
Since $|g_i|\leq\mathbf1_{32B_i}|g|$ and the balls $32B_i$ have bounded overlap, \eqref{eq:RR-near-input} gives
\begin{equation*}
\sum_{i\in I}\|\mathcal T_{r_i}g_i\|_{L^p(2B_i)}^p
 \leq C_p\sum_{i\in I}\|g_i\|_p^p
 \leq C_p\|g\|_p^p.
\end{equation*}

Together, this estimate and \eqref{eq:RR-far-summed} imply
\begin{equation}\label{eq:RR-shorttime-local-sum}
 \sum_{i\in I}\|\mathcal T_{r_i}g\|_{L^p(2B_i)}^p
 \leq C_p\|g\|_p^p.
\end{equation}
Let $N$ be the overlap bound for $\{2B_i\}_{i\in I}$.
By H\"older's inequality,
\begin{equation*}
\left(\sum_{i\in I}\mathbf1_{2B_i}|\mathcal T_{r_i}g|^2
 \right)^{p/2}
 \leq N^{p/2-1}
       \sum_{i\in I}\mathbf1_{2B_i}|\mathcal T_{r_i}g|^p.
\end{equation*}
Integrating and using \eqref{eq:RR-shorttime-local-sum}
proves \eqref{eq:RR-shorttime}.
\end{proof}

\subsection{Proof of Theorem~\ref{thm:section-reverse}}

\begin{proof}
For $f\in C_c^\infty(M)$, use the fixed partition of unity to write
\begin{equation*}
f_i=\chi_i f,\qquad f=\sum_{i\in I}f_i.
\end{equation*}

For $p\geq2$, the ordinary reverse inequality follows by duality
from the lower-range Riesz bounds
\cite[Section~2.1]{CD2}, \cite[Corollary~1.2]{CJLL2026}
(on a closed manifold the Riesz transform is bounded for all
$1<p<\infty$). Thus assume $1<p<2$ and put $q=p'>2$.
For $f,g\in C_c^\infty(M)$, spectral calculus gives
\begin{equation}\label{eq:RR-root-pairing}
 \langle\Delta^{1/2}f,g\rangle_{L^2}
 =\frac1{\sqrt\pi}\int_0^\infty
          \langle f,\Delta P_tg\rangle_{L^2}\,\frac{dt}{\sqrt t}.
\end{equation}
Insert $f=\sum_i f_i$ and split the $i$th time integral at $r_i^2$.

For $0<t\leq r_i^2$, use \eqref{eq:RR-truncated-root} and integration by parts to obtain
\begin{equation*}
 \frac1{\sqrt\pi}\int_0^{r_i^2}
       \langle f_i,\Delta P_tg\rangle_{L^2}\,\frac{dt}{\sqrt t}
 =\langle df_i, \mathcal T_{r_i}g\rangle_{L^2}.
\end{equation*}
The product rule and the partition estimates imply
\begin{equation}
 \left(\sum_i|df_i|^2\right)^{1/2}
 \leq C\left(|df|+\frac{|f|}{\sigma}\right).
\end{equation}
Indeed, $df_i=\chi_i\,df+f\,d\chi_i$,
$\sum_i\chi_i^2\leq1$, and bounded overlap together with
$r_i\simeq\varepsilon\sigma(x)$ on $2B_i$ yield
$\sum_i|d\chi_i(x)|^2\leq C\sigma(x)^{-2}$. By Cauchy--Schwarz in $i$, H\"older's inequality on $M$, and Theorem~\ref{prop:RR-shorttime},
\begin{equation}\label{eq:RR-short-pairing}
 \left|\sum_i\langle df_i, \mathcal T_{r_i}g\rangle_{L^2}\right|
 \leq C_p\bigl(\|df\|_p+\|f/\sigma\|_p\bigr)\|g\|_q.
\end{equation}

For $t>r_i^2$, we integrate by parts in time to find
\begin{equation}
 \int_{r_i^2}^\infty t^{-1/2}\Delta P_tg\,dt
 =r_i^{-1}P_{r_i^2}g
      -\frac12\int_{r_i^2}^\infty t^{-3/2}P_tg\,dt.
\end{equation}
It follows that
\begin{equation*}
\left|\int_{r_i^2}^\infty t^{-1/2}\Delta P_tg\,dt\right|
 \leq2r_i^{-1}P_*|g|.
\end{equation*}
Using $\sum_i\chi_i=1$ and scale comparability on the support of each $\chi_i$, we obtain
\begin{equation}\label{eq:RR-long-pairing}
\begin{aligned}
 \sum_i\left|\left\langle f_i, \int_{r_i^2}^\infty t^{-1/2}\Delta P_tg\,dt \right\rangle_{L^2}\right|
 &\leq C\int_M\frac{|f|}{\sigma} \, P_*|g|\,d\mu\\
 &\leq C_p\|f/\sigma\|_p\|g\|_q,
\end{aligned}
\end{equation}
by \eqref{eq:RR-semigroup-maximal}.

Combine \eqref{eq:RR-short-pairing} and \eqref{eq:RR-long-pairing} in \eqref{eq:RR-root-pairing}. Taking the supremum over
$\|g\|_q\leq 1$ proves \eqref{eq:corrected-RRp} for the remaining
range $1<p<2$.
\end{proof}

\begin{remark}
Suppose $u\in W^{1,2}_{\rm loc}(M)$ and both $|du|$ and $u/\sigma$
belong to $L^2\cap L^p$. Then there are $u_j\in C_c^\infty(M)$ with
\begin{equation}\label{eq:joint-core-convergence}
 \|d(u_j-u)\|_t+\|(u_j-u)/\sigma\|_t\longrightarrow0,
 \qquad t\in\{2,p\}.
\end{equation}
Indeed, take a Lipschitz cutoff $\theta_j$ equal to one on $B(o,j)$,
supported in $B(o,2j)$, with $|d\theta_j|\leq C/j$. On its transition
annulus $\sigma(x)\leq\sigma(o)+2j\operatorname{Lip}\sigma$, so
\[
 |u\,d\theta_j|
 \leq C\bigl(j^{-1}\sigma(o)+2\operatorname{Lip}\sigma\bigr)
        \mathbf1_{\{r\geq j\}}|u|/\sigma .
\]
The product rule and integrability of these tails give
\eqref{eq:joint-core-convergence} for $\theta_j u$. Smooth each
$\theta_j u$ at exponent $\max\{2,p\}$ on a compact enlargement of
its support, where $\sigma^{-1}$ is bounded
\cite{MeyersSerrin1964}. H\"older's inequality allows the smoothing
errors in both norms and both exponents to be chosen below $1/j$.

The energy identity and Theorem~\ref{thm:section-reverse} now give a
common, approximation-independent $L^2$ and $L^p$ limit of
$\Delta^{1/2}u_j$. This defines $\Delta^{1/2}u$ on the weighted class
with the bound $\|\Delta^{1/2}u\|_p\leq C_p(\|du\|_p+\|u/\sigma\|_p)$.
When $u$ belongs to the $L^2$ form domain, the energy identity identifies
this limit with its spectral square root.
\end{remark}
\section{The Hodge projection}\label{sec:Hodge-estimates}

\begin{theorem}\label{thm:section-hodge}
Let $1<p<\infty$ and $\omega\in L^2(T^*M)\cap L^p(T^*M)$.
Let $u_\omega\in W^{1,2}_{\mathrm{loc}}(M)$ be determined modulo
constants by $du_\omega=\mathcal P\omega$. If
$(u_\omega-c)/\rho\in L^p(M)$ for some $c\in\mathbb C$, then
\[
 \|\mathcal P\omega\|_p
 \leq C_p\left(\|\omega\|_p+
        \inf_{c\in\mathbb C}\left\|\frac{u_\omega-c}{\rho}\right\|_p\right).
\]
\end{theorem}

We prove Theorem~\ref{main:A}\,\textup{(ii)} using the fixed scale
$\sigma=\rho$ and partition from Section~\ref{sec:RR-preparations}.
For each test one-form $\zeta$ and each covering index $i$, we construct
a potential $v_i$ such that $\zeta-dv_i$ is coclosed on $8B_i$.
The form $\zeta-dv_i$ then pairs to zero with $d(\chi_i(u_\omega-c))$, just as a
harmonic gradient pairs to zero with each compactly supported test
gradient. Integration by parts places the remaining derivatives on
$\chi_i$ and $v_i$. This gives the factor $\rho^{-1}$ multiplying
the undifferentiated potential in the theorem.

\subsection{Local estimates for the energy potentials}

Recall that $\mathcal P$ is the $L^2$ orthogonal projection onto
$\mathcal E$. Given $\omega\in L^2(T^*M)$, choose
$\varphi_j\in C_c^\infty(M)$ with $d\varphi_j\to\mathcal P\omega$ in
$L^2$. Completeness of the homogeneous Sobolev space modulo constants
\cite[Proposition~5.4]{Badr2009} gives $u_\omega\in W^{1,2}_{\rm loc}(M)$
with $du_\omega=\mathcal P\omega$, unique modulo constants by
connectedness. Orthogonality of $\omega-\mathcal P\omega$ to $\mathcal E$
gives its weak equation
\begin{equation}\label{eq:Hodge-energy-identity}
 \int_M\langle du_\omega,d\varphi\rangle\,d\mu
 =\int_M\langle\omega,d\varphi\rangle\,d\mu,
 \qquad \varphi\in C_c^\infty(M).
\end{equation}

\begin{lemma}\label{lem:Hodge-local-potential}
Let $B_i=B(x_i,r_i)$ be a ball of the fixed cover, let $1<p<\infty$, and let $\zeta\in L^2(T^*M)\cap L^p(T^*M)$. Denote by $v_i$ the unique function in $W^{1,2}_{\mathrm{loc}}(M)$ satisfying
\begin{equation*}
dv_i=\mathcal P(\mathbf 1_{8B_i}\zeta)\quad\text{on }M, \qquad (v_i)_{2B_i} = 0.
\end{equation*}
Equivalently, $v_i$ is the solution with $dv_i\in\mathcal E$ and $(v_i)_{2B_i}=0$ of
\begin{equation*}
\int_M \langle dv_i,d\varphi\rangle\,d\mu
 =\int_{8B_i}\langle\zeta,d\varphi\rangle\,d\mu,
 \qquad \varphi\in C_c^\infty(M).
\end{equation*}
Then
\begin{equation}
 \|dv_i\|_{L^p(8B_i)} + r_i^{-1}\|v_i\|_{L^p(2B_i)}
 \leq C_p\|\zeta\|_{L^p(8B_i)},
\end{equation}
where $C_p$ is independent of $i$ and $\zeta$.
\end{lemma}

\begin{proof}
We use Shen's local decomposition \cite[Theorem~3.1]{Shen}. Put $B_0=8B_i$, $R=8r_i$, and $\omega = \mathbf1_{B_0}\zeta$, so that $dv_i=\mathcal P\omega$. We first assume $p>2$. Apply Theorem~\ref{thm:RR-real-variable} to
\begin{equation*}
F=(\mathcal P\omega)|_{4B_0},\qquad f=|\omega|,\qquad s=2p.
\end{equation*}
The local doubling hypothesis holds by \eqref{eq:RR-admissible-balls}.

Let $E=B(z,r)$ with $z\in2B_0$ and $0<r\leq R/100$.
Split $\omega = \mathbf1_{4E}\omega + \mathbf1_{M\setminus4E}\omega$. Since
$4E\subset4B_0$, we have on $4E$
\begin{equation*}
F=G_E+H_E,\qquad
 G_E=\mathcal P(\mathbf1_{4E}\omega),\qquad
 H_E=\mathcal P(\mathbf1_{M\setminus4E}\omega).
\end{equation*}
For $G_E$, we use $(\Pi_2)$ to estimate
\begin{equation}\label{eq:Hodge-near}
 \left(\fint_{4E}|G_E|^2\,d\mu\right)^{1/2}
 \leq \left(\fint_{4E}|\omega|^2\,d\mu\right)^{1/2}
 \leq \left(\inf_E\mathcal M_R(|\omega|^2)\right)^{1/2}.
\end{equation}
The last inequality holds because $4E$ is an allowed averaging ball containing every point of $E$. By local doubling, \eqref{eq:Hodge-near} also controls the average of $|G_E|^2$ on $E$, yielding \eqref{eq:rr-regional-good}.

Let $h$ be the energy potential of $\mathbf1_{M\setminus4E}\omega$,
so that $dh=H_E$. For $\varphi\in C_c^\infty(4E)$,
\eqref{eq:Hodge-energy-identity} gives
\[
 \int_{4E}\langle dh,d\varphi\rangle\,d\mu
 =\int_M\langle\mathbf1_{M\setminus4E}\omega,d\varphi\rangle\,d\mu=0 .
\]
Thus $h$ is weakly harmonic on $4E$. Apply \eqref{loc:RH} on $E$.
Since $H_E=F-G_E$ on $2E$, doubling and \eqref{eq:Hodge-near} imply
\begin{align*}
 \left(\fint_E|H_E|^s\,d\mu\right)^{1/s}
 &\leq C_s\left(\fint_{2E}|H_E|^2\,d\mu\right)^{1/2}\\
 &\leq C_s\left[
     \left(\fint_{4E}|F|^2\,d\mu\right)^{1/2}
     +\left(\inf_E\mathcal M_R(|\omega|^2)\right)^{1/2}\right].
\end{align*}
This proves \eqref{eq:rr-regional-harmonic}.

Theorem~\ref{thm:RR-real-variable} now yields
\begin{equation*}
\|\mathcal P\omega\|_{L^p(B_0)}
 \leq C_p\left(
       \|\omega\|_p+
       \mu(B_0)^{1/p-1/2}\|\mathcal P\omega\|_{L^2(4B_0)}
       \right)
 \leq C_p\|\omega\|_p,
\end{equation*}
where we used $\|\mathcal P\omega\|_2\leq\|\omega\|_2$ and H\"older's
inequality on $B_0$. At $p=2$, the gradient bound follows from $L^2$ contractivity.
For $1<p<2$, use the self-adjointness of the localised
operator $\mathbf1_{B_0}\mathcal P\mathbf1_{B_0}$. Applying the bound just
proved at $q=p'>2$ to a smooth compactly supported one-form $Z$, we obtain
\[
 |\langle\mathbf1_{B_0}dv_i,Z\rangle_{L^2}|
 =|\langle\mathbf1_{B_0}\zeta,\mathcal P(\mathbf1_{B_0}Z)\rangle_{L^2}|
 \leq C_q\|\zeta\|_{L^p(B_0)}\|Z\|_{L^q(B_0)} .
\]
The asserted gradient bound for $1<p<2$ follows by duality.

Finally, $(v_i)_{2B_i}=0$ and the local Poincar\'e inequality
\eqref{eq:Pscale-all} give
\[
 \|v_i\|_{L^p(2B_i)}\leq C_p r_i\|dv_i\|_{L^p(4B_i)}
 \leq C_p r_i\|\zeta\|_{L^p(8B_i)} .
\]
For $p>2$, first apply Poincar\'e's inequality to bounded truncations of
the real and imaginary parts of $v_i$. Their gradients are dominated by $|dv_i|$,
and their means converge by dominated convergence. We can now pass to the limit by Fatou's lemma.
\end{proof}

\subsection{Proof of Theorem~\ref{thm:section-hodge}}

\begin{proof}
We give the argument for real data. For complex data, apply it to the
real and imaginary parts using the corresponding parts of the same constant.
Fix $\omega\in L^2(T^*M)\cap L^p(T^*M)$ and take $c\in\mathbb R$
so that $u=u_\omega-c$ satisfies $u/\rho\in L^p(M)$. Put $q=p'$.

Fix $\zeta\in C_c^\infty(T^*M)$. For each $i\in I$, let $v_i\in W^{1,2}_{\mathrm{loc}}(M)$ be the potential determined by
\begin{equation*}
dv_i=\mathcal P(\mathbf 1_{8B_i}\zeta),
 \qquad (v_i)_{2B_i}=0,
\end{equation*}
as in Lemma~\ref{lem:Hodge-local-potential}.
By \eqref{eq:Hodge-energy-identity}, for every
$\varphi\in C_c^\infty(8B_i)$,
\begin{equation*}
\int_{8B_i} dv_i \cdot d\varphi \,d\mu
 =\int_M \mathbf 1_{8B_i}\zeta \cdot d\varphi \,d\mu
 =\int_{8B_i} \zeta \cdot d\varphi \,d\mu.
\end{equation*}
By density, this identity holds for every
$\varphi\in W^{1,2}_0(8B_i)$. Since $u=u_\omega-c\in W^{1,2}_{\mathrm{loc}}(M)$ and $\chi_i\in C_c^\infty(2B_i)$, we may take $\varphi=\chi_i u$.
As $d(\chi_i u)$ is supported in $2B_i$, we obtain
\begin{equation}\label{eq:Hodge-annihilation}
 \int_M  d(\chi_i u) \cdot \zeta \,d\mu
 =\int_M  d(\chi_i u) \cdot dv_i \,d\mu.
\end{equation}

By approximation with compactly supported smooth functions in $W^{1,2}$,
we may test \eqref{eq:energy-potential} with $\chi_i v_i$. Expanding
both differentials gives
\begin{equation}
\begin{aligned}
 \int_M  d(\chi_i u) \cdot dv_i \,d\mu
 &=\int_M \omega \cdot d(\chi_i v_i) \,d\mu\\
 &\quad+\int_M\left[ u d\chi_i \cdot dv_i - v_i du \cdot d\chi_i \right] \,d\mu .
\end{aligned}
\end{equation}
Since $uv_i\in W^{1,1}_{\rm loc}(M)$, we may integrate
$d(uv_i)\cdot d\chi_i$ by parts to obtain
\begin{equation}\label{IBP}
\int_M v_i  du \cdot d\chi_i \,d\mu
 =\int_M u\left[ v_i \Delta \chi_i -dv_i \cdot d\chi_i \right] \,d\mu.
\end{equation}
Since $\sum_i d(\chi_i u)=du$, combining \eqref{eq:Hodge-annihilation}--\eqref{IBP} now yields
\begin{align}
 \int_M  du \cdot \zeta \,d\mu
 &=\sum_i\int_M \omega \cdot d(\chi_i v_i) \,d\mu \notag\\
 &\quad+\sum_i\int_M
 u \left[2 d\chi_i \cdot dv_i -v_i \Delta\chi_i \right]\,d\mu .
 \label{eq:Hodge-pairing}
\end{align}
Only finitely many $8B_i$ meet $\operatorname{supp}\zeta$. For every other index, $\mathbf1_{8B_i}\zeta=0$ and hence $dv_i=0$.
Connectedness and the normalisation $(v_i)_{2B_i}=0$ give $v_i=0$.

By Proposition~\ref{lem:cover}, $|d\chi_i|\leq C r_i^{-1}$ and $|\Delta\chi_i|\leq C r_i^{-2}$. Lemma~\ref{lem:Hodge-local-potential} thus implies
\begin{equation*}
\|d(\chi_i v_i)\|_{L^q(2B_i)}
 +r_i\|2 d\chi_i \cdot dv_i -v_i \Delta\chi_i\|_{L^q(2B_i)}
 \leq C_q\|\zeta\|_{L^q(8B_i)}.
\end{equation*}
On $2B_i$ we have $r_i\simeq\varepsilon\sigma(x)$. Applying H\"older's
inequality first on $2B_i$ and then in the index $i$, and using bounded
overlap, we obtain
\begin{align*}
 \left|\int_M\langle du,\zeta\rangle\,d\mu\right|
 &\leq C_p\sum_i\bigl(\|\omega\|_{L^p(2B_i)}+
                \|u/\sigma\|_{L^p(2B_i)}\bigr)\|\zeta\|_{L^q(8B_i)}\\
 &\leq C_p(\|\omega\|_p+\|u/\sigma\|_p)\|\zeta\|_q .
\end{align*}
Density and duality show that $du=\mathcal P\omega$ belongs to $L^p$ and satisfies
\begin{equation*}
\|\mathcal P\omega\|_p
 \leq C_p\left(\|\omega\|_p+
       \left\|\frac{u_\omega-c}{\sigma}\right\|_p\right).
\end{equation*}
Taking the infimum over $c$ proves \eqref{eq:corrected-Hodge}.
\end{proof}
\begin{remark}
After summation, the scalar coefficient of $u$ in \eqref{eq:Hodge-pairing} has integral
zero. Indeed, integration by parts gives
$\int_M v_i\Delta\chi_i\,d\mu=\int_M d\chi_i\cdot dv_i\,d\mu$.
Testing the equation for $v_i$ with $\chi_i$ therefore yields
\[
 \sum_i\int_M(2d\chi_i\cdot dv_i-v_i\Delta\chi_i)\,d\mu
 =\int_M\Big(\sum_i d\chi_i\Big)\cdot\zeta\,d\mu=0.
\]
Thus constants disappear from the pairing before the estimate is taken.
This explains the infimum over representatives of $u_\omega$ in
\eqref{eq:corrected-Hodge}.
\end{remark}
\section{The Riesz transform and the square-root equivalence}\label{sec:Riesz}

\begin{theorem}\label{thm:section-forward}
For every $1<p<\infty$ there is $C_p<\infty$ such that
\[
 \|df\|_p\leq C_p\left(\|\Delta^{1/2}f\|_p+
          \inf_{c\in\mathbb C}\left\|\frac{f-c}{\rho}\right\|_p\right),
 \qquad f\in C_c^\infty(M).
\]
Consequently, for the same class of functions,
\[
 \|\Delta^{1/2}f\|_p+\|f/\rho\|_p
 \simeq_p \|df\|_p+\|f/\rho\|_p .
\]
\end{theorem}

To prove Theorem~\ref{main:A}\,\textup{(iii)}, we combine the duality argument of
Auscher and Coulhon \cite[Lemma~0.1 and Section~2.3]{AC2005} with the
harmonic annihilation identity \eqref{eq:Hodge-pairing}.

\begin{proof}[Proof of Theorem~\ref{thm:section-forward}]
Fix $1<p<\infty$ and put $q=p'$. We first take real
$f\in C_c^\infty(M)$ and $\zeta\in C_c^\infty(T^*M)$.
Let $v_i$ be the potential from Lemma~\ref{lem:Hodge-local-potential}, so that $dv_i=\mathcal P(\mathbf 1_{8B_i}\zeta)$ and $(v_i)_{2B_i}=0$. Set
\begin{equation*}
v=\sum_i\chi_i v_i,\qquad
 g=\sum_i\bigl(2\,d\chi_i\cdot dv_i-v_i\Delta\chi_i\bigr).
\end{equation*}
Both sums are finite by local finiteness and the normalisation of $v_i$.
On $8B_i$ the weak equation for $v_i$ reads $\Delta v_i=d^*\zeta$,
whose right-hand side is smooth. Interior elliptic regularity in local
coordinates \cite[Section~6.3.1, Theorem~3]{Evans2010} gives
$v_i\in C^\infty(8B_i)$. Each $\chi_i v_i$ is therefore smooth and
compactly supported in $2B_i$, so $v\in C_c^\infty(M)$.

Fix $c\in\mathbb R$ such that $(f-c)/\rho\in L^p$.
As $\mathcal P(df)=df$, we may take $\omega=df$ and $u=f-c$
in \eqref{eq:Hodge-pairing}.
It follows that
\begin{equation}\label{eq:Riesz-corrected-pairing}
 \begin{aligned}
 \int_M df \cdot \zeta \, d\mu
 &= \int_M df \cdot dv \, d\mu + \int_M (f-c) g \,d\mu\\
 &=\left\langle\Delta^{1/2}f,\Delta^{1/2}v \right\rangle_{L^2}
    +\int_M\frac{f-c}{\sigma}\,\sigma g\,d\mu .
 \end{aligned}
\end{equation}
It remains to bound $\Delta^{1/2}v$ and $\sigma g$ in $L^q$.
Since $r_i\simeq\varepsilon\sigma(x)$ on $2B_i$, the cutoff bounds
in Proposition~\ref{lem:cover} imply, on that ball,
\begin{align*}
 |d(\chi_i v_i)|+|\chi_i v_i|/\sigma
 &\leq C\bigl(|dv_i|+r_i^{-1}|v_i|\bigr),\\
 \sigma\,|2\,d\chi_i\cdot dv_i-v_i\Delta\chi_i|
 &\leq C\bigl(|dv_i|+r_i^{-1}|v_i|\bigr).
\end{align*}
The terms on the left vanish outside $2B_i$. Taking $q$th powers and using bounded overlap, first on $2B_i$ and then on $8B_i$, we obtain from Lemma~\ref{lem:Hodge-local-potential}
\begin{equation}\label{eq:Riesz1}
\begin{aligned}
\|dv\|_q^q+\|v/\sigma\|_q^q+\|\sigma g\|_q^q
&\le C_q\sum_i
\bigl(\|dv_i\|_{L^q(2B_i)}^q+r_i^{-q}\|v_i\|_{L^q(2B_i)}^q\bigr)\\
 &\leq C_q\sum_i\|\zeta\|_{L^q(8B_i)}^q
 \leq C_q\|\zeta\|_q^q.
\end{aligned}
\end{equation}
By Theorem~\ref{thm:section-reverse} applied to $v$ and \eqref{eq:Riesz1},
\begin{equation}
 \|\Delta^{1/2}v\|_q+\|\sigma g\|_q\leq C_q\|\zeta\|_q .
\end{equation}
Inserting this bound in \eqref{eq:Riesz-corrected-pairing} gives
\begin{equation*}
\left|\left\langle df,\zeta \right\rangle_{L^2}\right|
 \leq C_p\bigl(\|\Delta^{1/2}f\|_p+\|(f-c)/\sigma\|_p\bigr)\|\zeta\|_q .
\end{equation*}
Taking the supremum over $\|\zeta\|_q\leq1$ and then the infimum
over $c\in\mathbb R$ proves \eqref{eq:corrected-Rp} for real $f$.
For $f=f_1+if_2$ and $c=c_1+ic_2$, apply the real estimate to
$f_j$ with $c_j$ before taking the infimum. The heat semigroup
commutes with complex conjugation, and the same is true of
$\Delta^{1/2}$ by the spectral theorem. Thus the two parts of $\Delta^{1/2}f$ are
$\Delta^{1/2}f_1$ and $\Delta^{1/2}f_2$, and $|f_j-c_j|\leq|f-c|$.

Choosing $c=0$ in the correction term of \eqref{eq:corrected-Rp} gives one direction of
\eqref{eq:square-root-equivalence}. For the other direction, add $\|f/\rho\|_p$ to the
reverse bound of Theorem~\ref{thm:section-reverse}.
\end{proof}

The following remark motivates the argument in the next section.

\begin{remark}\label{rem:scale-and-ends}
On $\mathbb R^n$, every constant scale $\sigma\equiv L>0$ is
Ricci-admissible with the same constants. Applying
\eqref{eq:square-root-equivalence} with $\sigma\equiv L$ and letting
$L\to\infty$, we obtain
\[
 \|df\|_p\simeq_p\|\Delta^{1/2}f\|_p,\qquad 1<p<\infty.
\]
For the particular scale $\rho(x)=1+|x|$, however, the fractional
Hardy inequality \eqref{eq:fractional-Hardy} fails at $p=n$. Indeed,
let $n\geq3$ and take $f_R(x)=\phi(x/R)$, where
$\phi\in C_c^\infty(\mathbb R^n)$ equals one on $B(0,1)$. For $R>2$,
Euclidean scaling and integration over $\{1<|x|<R\}$ give
\[
 \|\Delta^{1/2}f_R\|_n=\|\Delta^{1/2}\phi\|_n,\qquad
 \|f_R/\rho\|_n^n\gtrsim\int_1^R\frac{ds}{s}=\log R.
\]
Since $\rho^{-1}\notin L^n$ at infinity and $f_R$ has compact support,
only $c=0$ is admissible in \eqref{eq:fractional-Hardy}.

Now perturb the Euclidean metric on a compact set so that
$\operatorname{Ric}_{-}(x_*)>0$ at some point $x_*$. If $\sigma$ is
Ricci-admissible with curvature constant $C_R$ and Lipschitz constant
at most $L_0$, then
\[
 \sigma(x)\leq \sigma(x_*)+L_0d(x,x_*)
 \leq \sqrt{\frac{C_R}{\operatorname{Ric}_{-}(x_*)}}+L_0d(x,x_*).
\]
Thus $\sigma(x)\lesssim 1+|x|$ on the Euclidean end, uniformly for
fixed $C_R$ and $L_0$. The same cutoffs satisfy
$\|f_R/\sigma\|_n^n\gtrsim\log R$, and again integrability forces
$c=0$. For large $R$, the support of $df_R$ lies in the Euclidean
region, so $\|df_R\|_n\lesssim1$. By duality from
$(\mathrm R_{n/(n-1)})$, we also have
$\|\Delta^{1/2}f_R\|_n\lesssim1$. Hence the critical fractional Hardy
inequality fails for every such scale, although the ordinary Riesz
transform on this one-ended manifold is bounded for every
$1<p<\infty$ \cite[Theorem~1.2]{GuillarmouHassell2008}.

The distinction between one and two Euclidean ends appears in the
gradient estimate for harmonic functions on large balls. Fix $C>0$
and consider the estimate
\[
 \sup_B|dh|\leq C\left(\fint_{4B}|dh|^2\,d\mu\right)^{1/2},
 \qquad h\ \text{harmonic on }4B.
\]
Define
\[
 r_H(x)=\inf\{d(x,y)+s:
    \text{the estimate fails on }B(y,s)\},
 \qquad \inf\varnothing=\infty.
\]
Every ball centred at $x$ with radius less than $r_H(x)$ satisfies
the estimate. The triangle inequality also shows that
$\min\{L,r_H\}$ is $1$-Lipschitz for every $L>0$.

On the one-ended perturbation, Proposition~\ref{lem:dev-defect} gives
$\mathcal N=\{0\}$. The moment conditions in Lemma~\ref{lem:dev-anchor}
are therefore empty, and $r_H\equiv\infty$ for a suitable $C$.
On $\mathbb R^n\#\mathbb R^n$, let $h$ be a finite-energy harmonic
function with distinct end limits, and choose $x_0$ with
$dh(x_0)\ne0$. For $B_R=B(x_0,R)$,
\[
 \sup_{B_R}|dh|\geq |dh(x_0)|>0,\qquad
 \left(\fint_{4B_R}|dh|^2\,d\mu\right)^{1/2}
 \leq \mu(4B_R)^{-1/2}\|dh\|_2\longrightarrow0 .
\]
Thus $r_H(x_0)<\infty$ for every fixed $C$. Here $dh$ spans
$\mathcal N$. Lemma~\ref{lem:dev-anchor} recovers the gradient estimate
on balls of every radius by imposing the single moment condition
corresponding to this end gradient.
\end{remark}

\section{Devyver's one-ended conjecture}\label{sec:devyver}

We assume \eqref{eq:dev-hyp} until Subsection~\ref{subsec:product-ends}.
There we prove Corollary~\ref{main:product-ends} under the product-end
hypotheses and Theorem~\ref{main:hodge-ends} in both settings.

Remark~\ref{rem:scale-and-ends} identifies the obstruction to an
interior gradient estimate on large balls. We first show that it
consists precisely of the finite-energy harmonic gradients. By requiring
the harmonic remainder in each Dirichlet problem to annihilate the
compact dual forms in \eqref{eq:dev-dual}, we recover the interior
estimate on every ball and can apply Theorem~\ref{thm:RR-real-variable}.

\subsection{Estimates for harmonic functions with finite Dirichlet energy}

\begin{proposition}\label{prop:dev-geometry}
Suppose that the Sobolev inequality and the curvature bound in
\eqref{eq:dev-hyp} hold. Then $\nu=n>2$. The ball volumes and the heat kernel satisfy
\begin{align}
 c s^n &\leq V(x,s)\leq C s^n,
                 &&x\in M,\quad s>0,\label{eq:dev-volume}\\
 p_t(x,y)&\leq C t^{-n/2}
       \exp\!\left(-\frac{d(x,y)^2}{Ct}\right),
                 &&x,y\in M,\quad t>0.\label{eq:dev-gaussian}
\end{align}
\end{proposition}

\begin{proof}
By \cite[Theorem~3.1.5]{SaloffCoste2002}, the Sobolev inequality in \eqref{eq:dev-hyp} gives
\begin{equation*}
V(x,R)\geq cR^\nu,\qquad x\in M,\quad R>0.
\end{equation*}
At a fixed $x$, the small-ball asymptotic
$V(x,R)=\omega_nR^n(1+o(1))$ as $R\downarrow0$ therefore forces $n\leq\nu$. Moreover, $n=1$ is impossible. A complete connected noncompact one-dimensional manifold is isometric to the line, where $V(x,R)=2R$, whereas $\nu>2$.

Suppose that $\nu>n$ and choose $\max\{n/2,\nu/2-\varepsilon\}<a<\nu/2$. Since $\operatorname{Ric}_{-}$ is bounded and belongs to $L^{\nu/2-\varepsilon}$, it belongs to $L^a$. Fix $R>0$ and put $g_R=R^{-2}g$. Then $B_{g_R}(o,1)=B_g(o,R)$ and $d\mu_{g_R}=R^{-n}d\mu_g$. The Ricci tensor is unchanged by this constant rescaling, while its eigenvalues relative to $g_R$ are multiplied by $R^2$. Hence
\begin{equation*}
\int_M\operatorname{Ric}_{-,g_R}^{\,a}\,d\mu_{g_R}
 =R^{2a-n}\|\operatorname{Ric}_{-}\|_a^a.
\end{equation*}
Applying Petersen--Wei's volume comparison \cite[Theorem~1.1]{PetersenWei1997} to $(M,g_R)$ at radius one, with Euclidean comparison curvature $\lambda=0$, we obtain
\begin{align*}
\frac{V_g(o,R)}{\omega_n R^n} &\leq \left[1+C(n,a)\left(R^{2a-n}\|\operatorname{Ric}_{-}\|_a^a\right)^{1/(2a)}
 \right]^{2a}\\
 &\le C(n,a) \left( 1 + R^{2a-n}\|\operatorname{Ric}_{-}\|_a^a \right).
\end{align*}
Using the volume lower bound above, we conclude that
\begin{equation*}
0<c\leq\frac{V_g(o,R)}{R^\nu}
 \leq C_{n,a}\left(R^{n-\nu}
+R^{2a-\nu}\|\operatorname{Ric}_{-}\|_a^a\right).
\end{equation*}
Both terms tend to zero as $R\to\infty$, since $n<\nu$ and
$2a<\nu$. This contradiction proves $\nu=n>2$.

The Sobolev exponent is therefore $2n/(n-2)$.
By \cite[Theorem~2.8]{CarronKato2019}, $\Delta$ admits a minimal positive Green kernel $G$. Choose $0<\delta<\min\{\varepsilon,n/2-1\}$ and put $p_\pm=n/2\pm\delta$. Both exponents are greater than $n/2-\varepsilon$, so $\operatorname{Ric}_{-}\in L^{p_-}(M)\cap L^{p_+}(M)$.
For $v_R=\mathbf1_{M\setminus B(o,R)}\operatorname{Ric}_{-}$, both $\|v_R\|_{p_-}$ and $\|v_R\|_{p_+}$ tend to zero.
Devyver's estimate \cite[Example~2.2, (2.11)]{DevyverSchrodinger2019}
therefore yields, for some $0<\theta<1$,
\begin{equation}\label{eq:dev-kato-tail}
 \sup_{x\in M}\int_{M\setminus B(o,R)}
       G(x,y)\operatorname{Ric}_{-}(y)\,d\mu(y)
 \leq C\|v_R\|_{p_+}^{\theta}\|v_R\|_{p_-}^{1-\theta}
 \to 0 .
\end{equation}
Choose $R$ so large that the supremum in \eqref{eq:dev-kato-tail} is less than $1/(16n)$. Carron's Theorem~1.15 gives both \eqref{eq:dev-volume} and \eqref{eq:dev-gaussian} \cite{CarronKato2019}.

\end{proof}

\begin{remark}
In the arXiv preprint version of his perturbation paper, Devyver assumed a Sobolev inequality and nonnegative Ricci curvature outside a compact set. Then $\operatorname{Ric}_{-}$ is bounded and compactly supported, so Proposition~\ref{prop:dev-geometry} applies.
\end{remark}

\begin{lemma}\label{lem:dev-gauge}
There exist a smooth compact connected domain $K$ containing $o$ in its interior and a bounded potential $0\leq V_0\leq\operatorname{Ric}_{-}$ equal to $\operatorname{Ric}_{-}$ outside $K$, such that $\Delta-V_0$
admits a positive solution $h_0$ of $(\Delta-V_0)h_0=0$ and a minimal positive Green kernel $G_0$ satisfying
\begin{equation}\label{eq:dev-gauge}
 1\leq h_0\leq2,\qquad
 G_0(x,y)\leq C d(x,y)^{2-n}\quad(x\ne y).
\end{equation}
\end{lemma}

\begin{proof}
Let $G$ be the minimal positive Green kernel of $\Delta$.
By \eqref{eq:dev-kato-tail}, choose $R>0$ so that
\begin{equation*}
 \sup_{x\in M}\int_{M\setminus B(o,R)}
 G(x,y)\operatorname{Ric}_{-}(y)\,d\mu(y)<\frac12.
\end{equation*}
Choose a smooth compact connected domain $K$ with
$\overline{B(o,R)}\subset\operatorname{int}K$, and take
$\chi\in C_c^\infty(\operatorname{int}K)$ with
$0\leq\chi\leq1$ and $\chi=1$ on $B(o,R)$.
Set $V_0=(1-\chi)\operatorname{Ric}_{-}$. Then
$V_0=\operatorname{Ric}_{-}$ on $M\setminus K$, while
$0\leq V_0\leq\mathbf1_{M\setminus B(o,R)}\operatorname{Ric}_{-}$
on $M$. In particular,
\begin{equation*}
\alpha:=\sup_{x\in M}\int_M G(x,y)V_0(y)\,d\mu(y)<\frac12.
\end{equation*}

Following the proof of \cite[Lemma~3.5]{DevyverSchrodinger2019},
define
\begin{equation*}
\mathcal Bf(x)=\int_M G(x,y)V_0(y)f(y)\,d\mu(y).
\end{equation*}
The operator $\mathcal B$ preserves positivity and satisfies
$\|\mathcal Bf\|_\infty\leq\alpha\|f\|_\infty$. Hence
$0\leq \mathcal B^k1\leq\alpha^k$, so the series defining $h_0$ below
converges uniformly and satisfies
\[
 h_0:=\sum_{k=0}^{\infty}\mathcal B^k1,\qquad
 1\leq h_0\leq\frac1{1-\alpha}<2.
\]
It follows that $h_0-1=\mathcal Bh_0$.
For every $\varphi\in C_c^\infty(M)$, the defining identity for the Green kernel implies
\begin{equation*}
\int_M(h_0-1)\Delta\varphi\,d\mu
 =\int_M V_0h_0\,\varphi\,d\mu.
\end{equation*}
Thus $\Delta h_0=V_0h_0$ distributionally.

Since $V_0h_0$ is locally bounded, $h_0\in W^{1,2}_{\rm loc}(M)$
by interior regularity. If $V_0\not\equiv0$, this verifies
the gauge hypothesis in \cite[Definition~2.13 and Theorem~2.18(2)]{CarronKato2019},
which gives the stated bound for $G_0$. If $V_0\equiv0$, apply the
scalar estimate \cite[Theorem~2.8(2)]{CarronKato2019} with $G_0=G$.

\end{proof}

\begin{proposition}\label{lem:dev-exterior-gradient}
Let $K$ be the compact domain in Lemma~\ref{lem:dev-gauge},
or any smooth compact connected enlargement of that domain.
\begin{enumerate}\renewcommand{\labelenumi}{\textup{(\roman{enumi})}}
    \item If $u$ is harmonic on a ball
$B(x,s)\subset M\setminus K$, then
\begin{equation}\label{eq:dev-local-mean}
 |du(x)|^2\leq \frac{C}{s^n}\int_{B(x,s)}|du|^2\,d\mu ,
\end{equation}
with $C$ independent of $x,s$ and $u$. For each fixed $s_0>0$, the same estimate holds on every ball $B(x,s)\subset M$ with $0<s\leq s_0$, with a constant $C_{s_0}$.
\item Let $L>0$ be large enough that $K\subset B(o,L/2)$,
and let $U_L$ be a smooth domain satisfying
\begin{equation*}
\overline{B(o,2L)}\subset U_L\subsetneqq B(o,5L/2).
\end{equation*}
If $u$ is real and harmonic on $B(o,8L)$, then
\begin{equation}\label{eq:dev-barrier}
 |du(x)|
 \leq C_K(1+r(x))^{1-n}\sup_K|du|
       +C\sup_{\partial U_L}|du|,
 \qquad x\in B(o,2L)\setminus K.
\end{equation}
The constants are independent of $L$, $U_L$ and $u$.
\end{enumerate}

\end{proposition}

\begin{proof}
Write $L_0=\Delta-V_0$, where $V_0$, $h_0$ and $G_0$ are given by Lemma~\ref{lem:dev-gauge}. Suppose that $u$ is real and harmonic on an open subset of
$M\setminus K$. Put
\begin{equation*}
\alpha=\frac{n-2}{n-1},
 \qquad w_\delta=(|du|^2+\delta^2)^{1/2},\qquad \delta>0.
\end{equation*}
For $\beta>0$, Bochner's formula and the chain rule for $\Delta=d^*d$ give
\begin{equation}\label{eq:dev-bochner-power}
 \Delta w_\delta^\beta
 =\beta w_\delta^{\beta-2}
 \left((2-\beta)|dw_\delta|^2-|\nabla^2u|^2
       -\operatorname{Ric}(\nabla u,\nabla u)\right).
\end{equation}
Yau's refined Kato inequality
\cite[Lemma~2]{Yau1975} yields
\begin{equation*}
 |dw_\delta|^2
 =\frac{|du|^2}{|du|^2+\delta^2}\,|d|du||^2
 \leq\frac{n-1}{n}|\nabla^2u|^2.
\end{equation*}
In particular, for $\beta=1$ and $\beta=\alpha$,
\begin{equation*}
(2-\beta)|dw_\delta|^2\leq|\nabla^2u|^2,
\end{equation*}
since $2-\alpha=\frac{n}{n-1}$. On $M\setminus K$ we have $\operatorname{Ric}\geq -V_0g$. Thus \eqref{eq:dev-bochner-power} implies, for both exponents,
\begin{equation*}
\Delta w_\delta^\beta
 \leq \beta V_0 |du|^2w_\delta^{\beta-2}
 \leq V_0w_\delta^\beta.
\end{equation*}
It follows that
\begin{equation}\label{eq:dev-gradient-subsolutions}
 L_0w_\delta\leq0,\qquad L_0w_\delta^\alpha\leq0
\end{equation}
on the exterior region where $u$ is harmonic. See also \cite[(2.13)]{CarronKato2019} and \cite[Lemma~3.4]{BourCarron2017}.

Let $B(x,s)\subset M\setminus K$. Apply the mean-value estimate
of \cite[Theorem~2.18(3)]{CarronKato2019} to the first subsolution
in \eqref{eq:dev-gradient-subsolutions}, using Lemma~\ref{lem:dev-gauge}.
If $V_0\equiv0$, use \cite[Theorem~2.8(3)]{CarronKato2019}.
In either case,
\begin{equation*}
|du(x)|^2+\delta^2
 \leq \frac{C}{s^n} \int_{B(x,s)}\bigl(|du|^2+\delta^2\bigr)\,d\mu.
\end{equation*}
Letting $\delta\downarrow0$ proves \eqref{eq:dev-local-mean}.
For complex $u$, apply the estimate to its real and imaginary parts separately.

Now fix $s_0>0$ and let $B(x,s)$ be any ball with $s\leq s_0$. Since $\operatorname{Ric}_{-}$ is bounded on $M$, the constant scale $\sigma=1$ is admissible. Let $c_0>0$ be such that balls of radius at most $c_0$ satisfy \eqref{loc:RH} and put $E=B(x,\tau)$, where $\tau=\min\{s/4,c_0\}$. Then $4E\subset B(x,s)$, so the harmonic gradient bound in Proposition~\ref{lem:rho-admissible} implies
\begin{equation*}
|du(x)|^2\leq\sup_E|du|^2
 \leq C\fint_{2E}|du|^2\,d\mu .
\end{equation*}
Since $\tau\geq s\min\{1/4,c_0/s_0\}$, the lower volume bound in \eqref{eq:dev-volume} gives $\mu(2E)\geq c_{s_0}s^n$. The second assertion of $(\mathrm{i})$ follows on enlarging the integral to $B(x,s)$.

For part~\textup{(ii)}, set $D=U_L\setminus K$. To control
$w_\delta^\alpha$ at the inner boundary, put
\begin{equation*}
b(x)=\frac{G_0(o,x)}{\min_{z\in\partial K}G_0(o,z)}.
\end{equation*}
Then $b$ is $L_0$-harmonic on $D$ and $b\geq1$ on $\partial K$.
For the outer boundary use $h_0$, which is $L_0$-harmonic and
satisfies $1\leq h_0\leq2$. Set
\begin{equation*}
 A_\delta=\sup_K w_\delta^\alpha,\qquad
 B_\delta=\sup_{\partial U_L}w_\delta^\alpha,\qquad
 \phi_\delta=A_\delta b+B_\delta h_0.
\end{equation*}
Then $L_0\phi_\delta=0$ on $D$, and
\begin{equation*}
\begin{aligned}
 w_\delta^\alpha &\leq A_\delta b\leq\phi_\delta
      &&\text{on }\partial K,\\
 w_\delta^\alpha &\leq B_\delta h_0\leq\phi_\delta
      &&\text{on }\partial U_L.
\end{aligned}
\end{equation*}
Let
$v=(w_\delta^\alpha-\phi_\delta)/h_0$. Since $L_0h_0=0$,
the product rule takes the form
\begin{equation}\label{eq:doob}
-\operatorname{div}(h_0^2\nabla v)
 =h_0L_0(w_\delta^\alpha-\phi_\delta)\leq0
 \quad\text{in }D.
\end{equation}
As $v\leq0$ on $\partial D$, testing \eqref{eq:doob} with $v_+=\max\{v,0\} \in W_0^{1,2}(D)$ gives
\begin{equation*}
\int_D h_0^2|dv_+|^2\,d\mu\le 0.
\end{equation*}
Hence $v_+=0$, and $w_\delta^\alpha\leq\phi_\delta$ throughout $D$. Letting $\delta\downarrow 0$ proves
\begin{equation}\label{eq:dev-gradient-comparison}
 |du(x)|^\alpha
 \leq b(x)\left(\sup_K|du|\right)^\alpha
       +h_0(x)\left(\sup_{\partial U_L}|du|\right)^\alpha,
 \qquad x\in D.
\end{equation}
Finally, by \eqref{eq:dev-gauge}, $G_0(o,x)\leq C r(x)^{2-n}$. This implies $b(x)\leq C_K(1+r(x))^{2-n}$ on $D$. Insert this bound and $h_0\leq2$ into \eqref{eq:dev-gradient-comparison}. Since $(2-n)/\alpha=1-n$, we obtain \eqref{eq:dev-barrier} on $B(o,2L)\setminus K\subset D$.

\end{proof}

\begin{proposition}\label{lem:dev-defect}
Assume \eqref{eq:dev-hyp}.
Then $M$ has finitely many ends $E_j$, $1\le j\le e$. Every real harmonic function $h$ on $M$ with $dh\in L^2(T^*M)$ satisfies
\begin{equation}\label{eq:dev-decay}
 |dh(x)|\leq C(1+r(x))^{1-n}\|dh\|_2,\qquad x\in M,
\end{equation}
and has a finite limit $c_j(h)$ on each end $E_j$.
The map
\begin{equation}\label{map}
\mathcal N\longrightarrow \mathbb R^e/\mathbb R(1,\ldots,1),
 \qquad
 dh\longmapsto
 \bigl[(c_1(h),\ldots,c_e(h))\bigr]
\end{equation}
is a linear isomorphism. In particular, $\dim\mathcal N=e-1$.
\end{proposition}

\begin{proof}
The volume bounds \eqref{eq:dev-volume} imply global doubling, hence
finiteness of the number of ends by \cite[Section~2.4.1]{Carron2017}.
Fix $dh\in\mathcal N$. Applying \eqref{eq:dev-local-mean} at radius
one on $K$ gives $\sup_K|dh|\leq C\|dh\|_2$. For $z\in\partial U_L$,
we have $r(z)\geq2L$ and $K\subset B(o,L/2)$, so $B(z,L/2)$ lies
outside $K$. The same estimate at radius $L/2$ yields
\[
 |dh(z)|^2
 \leq CL^{-n}\int_{B(z,L/2)}|dh|^2\,d\mu
 \leq CL^{-n}\|dh\|_2^2.
\]
Inserting these bounds into \eqref{eq:dev-barrier}, we obtain, for
each fixed $x\notin K$ and all sufficiently large $L$,
\[
 |dh(x)|\leq C\bigl((1+r(x))^{1-n}+L^{-n/2}\bigr)\|dh\|_2.
\]
Letting $L\to\infty$ proves \eqref{eq:dev-decay} outside $K$.
On $K$ it follows from the fixed-radius bound since $r$ is bounded there.

To obtain the end limits, fix $s\geq1$ and choose a maximal
$s/16$-separated set in $\{s\leq r\leq2s\}$. Its $s/32$-balls are
disjoint and contained in $B(o,3s)$, so \eqref{eq:dev-volume} bounds
their number by a constant $N$ independent of $s$. The concentric
$s/8$-balls cover the annulus. For such a ball $Q$, write $\operatorname{osc}_Q h=\sup_Q h-\inf_Q h$. Integrating $dh$ along minimising geodesics from the centre of $Q$ gives
\[
 \operatorname{osc}_Q h\leq \frac{s}{4}\sup_Q|dh|
 \leq Cs^{2-n}\|dh\|_2,
\]
by \eqref{eq:dev-decay} and the bound $r\geq7s/8$ on $Q$.

Now let $x,y$ lie in the same component of $\{r>R\}$, with $R\geq1$.
A path joining them in that component is covered by the preceding
balls at scales $s=2^kR$, $k\geq0$. Choose a shortest chain of
overlapping balls from $x$ to $y$ in a finite subcover of the path.
Each ball occurs at most once, so the chain visits at most $N$ balls at each scale.
Summing their oscillations, we find
\begin{equation}
 |h(x)-h(y)|
 \leq C\|dh\|_2\sum_{k=0}^{\infty}(2^kR)^{2-n}
 \leq CR^{2-n}\|dh\|_2.
\end{equation}
Since $n>2$, the oscillation tends to zero on the nested components
representing each end $E_j$. Thus $h$ has a finite limit $c_j(h)$
on $E_j$.

Subtracting $c_1(h)$ from $h$ leaves $dh$ unchanged, so the map
in \eqref{map} is represented by
\[
 dh\longmapsto
 \bigl(c_2(h)-c_1(h),\ldots,c_e(h)-c_1(h)\bigr)
 \in\mathbb R^{e-1}.
\]
If $dh$ lies in its kernel, all end limits equal some $c$. Then
$h\to c$ at infinity. Indeed, a sequence escaping every compact
set with $|h-c|\geq\varepsilon>0$ would have a subsequence escaping
along one of the ends, contradicting its limit there. The
maximum principle applied to $h-c$ and $c-h$ on a compact exhaustion forces
$h\equiv c$. Hence the map is injective and $\dim\mathcal N\leq e-1$.

Conversely, every end contains balls of arbitrarily large radius and therefore has infinite volume by \eqref{eq:dev-volume}. The Sobolev inequality and \cite[Corollary~4]{LiWangFiniteIndex2002} imply that every end is nonparabolic. The Li--Tam theorem \cite{LiTam1992}, in the form stated in \cite[Theorem~1]{LiWangFiniteIndex2002}, supplies at least $e$ linearly independent bounded harmonic functions of finite Dirichlet energy. Their differentials belong to $\mathcal N$, and the kernel of differentiation consists of the constants. Thus $\dim\mathcal N\geq e-1$, and the map \eqref{map} is an isomorphism.
\end{proof}

\subsection{An interior gradient estimate after harmonic annihilation}

We seek an interior estimate for harmonic gradients with a constant uniform over all balls, including large balls meeting the compact set $K$. Recall that $e$ is the number of ends and that $\mathcal N$ has dimension $e-1$ by Proposition~\ref{lem:dev-defect}.

Fix a real basis $\eta_j=dh_j$ of $\mathcal N$, $1\leq j\leq e-1$.
For real test one-forms, the map
$\psi\mapsto(\langle\eta_j,\psi\rangle_{L^2})_{j=1}^{e-1}$
is onto $\mathbb R^{e-1}$. Indeed, any vector orthogonal to the image
would give a linear combination of the $\eta_j$ pairing to zero with
every test one-form. Independence forces all its coefficients to vanish.
Choose preimages $\psi_j$ of the coordinate vectors, as in
\eqref{eq:dev-dual}, and enlarge $K$ so that its interior contains
their supports. Proposition~\ref{lem:dev-exterior-gradient} permits
this enlargement. If $e=1$, there are no moment conditions.

\begin{lemma}\label{lem:dev-anchor}
Let $E=B(x,t)$ be any geodesic ball, and let
$F\in L^2_{\mathrm{loc}}(T^*M)$. Suppose that $F=du$ on $4E$
for some function $u$ harmonic on $4E$, and that
\begin{equation*}
\int_M\langle F,\psi_j\rangle\,d\mu=0,
 \qquad 1\leq j\leq e-1.
\end{equation*}
Then
\begin{equation}\label{eq:dev-allballs}
 \|F\|_{L^\infty(E)}
 \leq C\left(\fint_{4E}|F|^2\,d\mu\right)^{1/2},
\end{equation}
where $C$ is independent of $E$ and $F$.
\end{lemma}

\begin{proof}
Since the $\psi_j$ are real, it suffices to consider real one-forms. First let $u$ be harmonic on $B(o,8L)$, where $L$ is large enough that $K\subset B(o,L/2)$, and assume that $\int_K\langle du,\psi_j\rangle\,d\mu=0$ for every $j$. Write
\begin{equation*}
A_L(u)=\left(\fint_{B(o,8L)}|du|^2\,d\mu\right)^{1/2}.
\end{equation*}
We claim that
\begin{equation}\label{eq:dev-anchor}
 \sup_{B(o,L)}|du|\leq C A_L(u)
\end{equation}
uniformly for all sufficiently large $L$.

Take $U_L$ as in Proposition~\ref{lem:dev-exterior-gradient}.
For $z\in\partial U_L$, the ball $B(z,L/2)$ lies in
$B(o,3L)\setminus K$. By \eqref{eq:dev-local-mean} and
\eqref{eq:dev-volume},
\begin{equation*}
|du(z)|^2
 \leq CL^{-n}\int_{B(z,L/2)}|du|^2\,d\mu
 \leq C A_L(u)^2.
\end{equation*}
Inserting this bound into \eqref{eq:dev-barrier} gives
\begin{equation}\label{eq:dev-anchor-barrier}
 |du(y)|\leq C(1+r(y))^{1-n}\sup_K|du|+C A_L(u),
 \qquad y\in B(o,2L)\setminus K.
\end{equation}
Thus \eqref{eq:dev-anchor} follows once we prove
\begin{equation}\label{eq:K}
\sup_K|du|\leq C A_L(u).
\end{equation}
We show this by contradiction. If \eqref{eq:K} failed to hold uniformly for all sufficiently large $L$, then we could choose $L_m\to\infty$ and harmonic functions $u_m$ on $B(o,8L_m)$ with $\int_K \langle du_m, \psi_j \rangle\, d\mu = 0$ for every $j$ and
\begin{equation*}
\sup_K|du_m|>m A_{L_m}(u_m).
\end{equation*}
Subtracting $u_m(o)$ and dividing by $\sup_K|du_m|$, we may assume
\begin{equation*}
u_m(o)=0,\qquad \sup_K|du_m|=1,\qquad A_{L_m}(u_m)<1/m.
\end{equation*}
By \eqref{eq:dev-anchor-barrier}, the gradients $du_m$ are uniformly bounded on every fixed ball for all sufficiently large $m$. Integration from $o$ along minimising geodesics bounds $u_m$ on the same balls. By interior elliptic estimates, a diagonal subsequence converges in $C^1_{\mathrm{loc}}(M)$ to a global harmonic function $h$ \cite[Section~6.3.1]{Evans2010}. Passing to the limit on $K$ and then in \eqref{eq:dev-anchor-barrier}, we obtain
\begin{gather*}
\sup_K|dh|=1,\qquad
 \int_K\langle dh,\psi_j\rangle\,d\mu=0\quad(1\leq j\leq e-1),\\
 |dh(y)|\leq C(1+r(y))^{1-n}\quad(y\notin K).
\end{gather*}
In particular, $dh$ has finite energy. Indeed, for large $j$, we use the upper volume bound in \eqref{eq:dev-volume} to estimate
\begin{equation*}
\int_{\{2^j\leq r<2^{j+1}\}}|dh|^2\,d\mu
 \leq C\,2^{2j(1-n)}V(o,2^{j+1})
 \leq C\,2^{j(2-n)}.
\end{equation*}
Since $n>2$, the series converges and $dh\in\mathcal N$. Write
$dh=\sum_{i=1}^{e-1}a_i\eta_i$. By \eqref{eq:dev-dual},
\begin{equation*}
a_j=\int_M\langle dh,\psi_j\rangle\,d\mu=0
 \qquad(1\leq j\leq e-1).
\end{equation*}
Thus $dh=0$, contradicting $\sup_K|dh|=1$. This proves \eqref{eq:K} and hence \eqref{eq:dev-anchor}.

Now let $E=B(x,t)$ and fix $y\in E$. Choose $t_0$ so large that $K\subset B(o,t/32)$ and \eqref{eq:dev-anchor} holds with $L=t/8$ whenever $t\geq t_0$. For $t<t_0$, the bounded-radius estimate \eqref{eq:dev-local-mean} on $B(y,t)\subset4E$ yields
\begin{equation*}
|F(y)|^2\leq C_{t_0} \, t^{-n}\int_{4E}|F|^2\,d\mu.
\end{equation*}
For $t\geq t_0$ and $r(y)\geq t/8$, the same bound follows from \eqref{eq:dev-local-mean} on $B(y,t/16)\subset4E\setminus K$.

It remains to consider $t\geq t_0$ and $r(y)<t/8$. Since
$d(x,o)<t+t/8$, we have
\begin{equation*}
y\in B(o,t/8),\qquad K\subset B(o,t)\subset4E.
\end{equation*}
In particular, $F=du$ on the supports of all the $\psi_j$, so the assumption implies $\int_K\langle du,\psi_j\rangle\,d\mu=0$. By \eqref{eq:dev-anchor} with $L=t/8$,
\begin{equation*}
|F(y)|^2
 \leq C\fint_{B(o,t)}|du|^2\,d\mu
 \leq Ct^{-n}\int_{4E}|F|^2\,d\mu.
\end{equation*}
Taking the supremum over $y\in E$ and using \eqref{eq:dev-volume} once more proves \eqref{eq:dev-allballs}.

\end{proof}

\subsection{The Riesz transform and the number of ends}


\begin{theorem}\label{thm:section-ends}
Assume \eqref{eq:dev-hyp} and let $e$ be the number of ends. For
$2<p<\infty$, the corrected estimate \eqref{eq:dev-corrected-operator}
holds. For $1<p<\infty$, we have
\[
 \eqref{eq:Rp}\quad\Longleftrightarrow\quad p<n
                         \quad\text{or}\quad e=1 .
\]
\end{theorem}

\begin{proof}[Proof of Theorem~\ref{main:ends}]
Fix a real basis $\eta_j=dh_j$ and compact dual one-forms $\psi_j$ as
in \eqref{eq:dev-dual}. Define
\begin{equation}\label{eq:dev-subtraction}
 \mathcal S\omega=\omega-\sum_{j=1}^{e-1}
              \langle\omega,\psi_j\rangle_{L^2}\eta_j ,
 \qquad \omega\in L^2(T^*M).
\end{equation}
The pairing is linear in its first argument. Each summand is bounded
on $L^2$, and by biorthogonality
$\langle\mathcal S\omega,\psi_j\rangle_{L^2}=0$ for every $j$.

Let $\mathcal M$ be the uncentred Hardy--Littlewood maximal operator
over all geodesic balls of $M$. For $2<p<\infty$ and
$g\in L^2(M)\cap L^p(M)$, put
\[
 F=\mathcal S\mathcal Rg,\qquad f=\bigl(\mathcal M(|g|^2)\bigr)^{1/2}.
\]
Then $F\in L^2$, and the doubling estimate \eqref{eq:dev-volume}
gives $\|f\|_p\leq C_p\|g\|_p$ since $p/2>1$.
We verify the two decomposition estimates of
Theorem~\ref{thm:RR-real-variable} with these data.

Let $E=B(z,r)$. Since $\mathcal P\mathcal R=\mathcal R$,
by \eqref{eq:energy-potential} we may choose $u\in W^{1,2}_{\mathrm{loc}}(M)$ with $du=\mathcal Rg$. For $\varphi\in W^{1,2}_0(4E)$ we use its
zero extension in all global pairings. Combining H\"older's inequality with the
Sobolev inequality and \eqref{eq:dev-volume}, we obtain
\begin{equation}\label{eq:dev-dirichlet-poincare}
 \|\varphi\|_2\leq C\mu(4E)^{1/n}\|d\varphi\|_2
                    \leq Cr\|d\varphi\|_2 .
\end{equation}
Thus $W^{1,2}_0(4E)$ is complete in the energy norm.
The right-hand side of the Dirichlet problem is continuous since
\[
 |\langle du,d\varphi\rangle_{L^2(4E)}|
 \leq\|du\|_{L^2(4E)}\|d\varphi\|_2 .
\]
By Lax--Milgram there is a unique
$v\in W^{1,2}_0(4E)$ with
\begin{equation}\label{eq:dev-dirichlet-replacement}
 \langle dv,d\varphi\rangle_{L^2(4E)}
 =\langle du,d\varphi\rangle_{L^2(4E)}
 =\langle g,\Delta^{1/2}\varphi\rangle_{L^2(M)} .
\end{equation}
The last equality uses $\mathcal R^*d=\Delta^{1/2}$. The first shows
that $u-v$ is harmonic on $4E$.

We need the local energy estimate
\begin{equation}\label{eq:dev-local-energy}
 \|dv\|_{L^2(4E)}\leq C\mu(E)^{1/2}\inf_E f .
\end{equation}
Take $\varphi\in C_c^\infty(4E)$ and split the last pairing in
\eqref{eq:dev-dirichlet-replacement} over $8E$ and its complement.
Since $8E$ contains $E$, the energy identity gives
\[
 \|g\|_{L^2(8E)}\|\Delta^{1/2}\varphi\|_2
 \leq C\mu(E)^{1/2}(\inf_E f)\|d\varphi\|_2 .
\]
For $x\notin8E$, the heat semigroup formula for the square root reads
\[
 \Delta^{1/2}\varphi(x)
 =-\frac1{2\sqrt\pi}\int_0^\infty P_t\varphi(x)\,\frac{dt}{t^{3/2}}.
\]
By \eqref{eq:dev-gaussian}, integration in $t$ bounds the absolute
kernel by $C d(x,y)^{-n-1}$ for $y\in4E$. If
$x\in2^{j+1}E\setminus2^jE$, $j\geq3$, then
$d(x,y)\geq 2^{j-1}r$. By Cauchy--Schwarz and \eqref{eq:dev-volume},
\begin{equation}
 \int_{M\setminus8E}\frac{|g(x)|}{d(x,y)^{n+1}}\,d\mu(x)
 \leq C\sum_{j\geq3}\frac1{2^jr}
       \left(\fint_{2^{j+1}E}|g|^2\,d\mu\right)^{1/2}
 \leq \frac Cr\inf_E f .
\end{equation}
Integrating against $|\varphi(y)|\,d\mu(y)$ bounds the far pairing by
$Cr^{-1}(\inf_E f)\|\varphi\|_1$.
By \eqref{eq:dev-dirichlet-poincare},
$\|\varphi\|_1\leq Cr\mu(E)^{1/2}\|d\varphi\|_2$.
Combining these two bounds and using density extends the pairing estimate to $W^{1,2}_0(4E)$. Taking $\varphi=v$ in \eqref{eq:dev-dirichlet-replacement} proves \eqref{eq:dev-local-energy}.

Extend $v$ by zero and put
\[
 G_E=\mathcal S(dv),\qquad H_E=F-G_E=\mathcal S(du-dv).
\]
The $L^2$ bound for $\mathcal S$ and \eqref{eq:dev-local-energy} imply
\begin{equation}\label{eq:dev-good-piece}
 \|G_E\|_2\leq C\mu(E)^{1/2}\inf_E f .
\end{equation}
On $4E$ the one-form $H_E$ is the differential of the harmonic function
\[
 u-v-\sum_{j=1}^{e-1}\langle du-dv,\psi_j\rangle_{L^2}h_j .
\]
The moments of $H_E$ against all $\psi_j$ vanish by \eqref{eq:dev-subtraction}.
Lemma~\ref{lem:dev-anchor}, followed by \eqref{eq:dev-good-piece}, yields
\begin{equation}\label{eq:dev-harmonic-piece}
 \|H_E\|_{L^\infty(E)}
 \leq C\left(\fint_{4E}|H_E|^2\,d\mu\right)^{1/2}
 \leq C\left[\left(\fint_{4E}|F|^2\,d\mu\right)^{1/2}
                          +\inf_E f\right].
\end{equation}

Apply Theorem~\ref{thm:RR-real-variable} on $B_0=B(o,R)$ to the
restrictions of $F$ and $f$ to $4B_0$. For every test ball $E$ in that
theorem, $4E\subset4B_0$ and $E$ is an admissible averaging ball
in \eqref{eq:rr-regional-maximal}. Thus
\[
 (\inf_E f)^2\leq\fint_E f^2\,d\mu
      \leq\inf_E\mathcal M_R(\mathbf1_{4B_0}f^2).
\]
Together, \eqref{eq:dev-good-piece} and \eqref{eq:dev-harmonic-piece}
verify the two decomposition estimates, for example with $s=2p$.
The doubling constant is independent of $R$, so
\[
 \|F\|_{L^p(B_0)}
 \leq C_p\bigl(\|f\|_p+\mu(B_0)^{1/p-1/2}\|F\|_2\bigr).
\]
As $R\to\infty$, the last term tends to zero since $p>2$ and
$\mu(B_0)\to\infty$. This establishes \eqref{eq:dev-corrected-operator}.
For $\varphi\in C_c^\infty(M)$, the energy identity and
Theorem~\ref{thm:section-reverse} show that $\Delta^{1/2}\varphi\in L^2\cap L^p$.
Taking $g=\Delta^{1/2}\varphi$ in \eqref{eq:dev-corrected-operator}, with $\mathcal Rg=d\varphi$, proves \eqref{eq:dev-on-gradients}.
\end{proof}

\begin{proof}[Proof of Corollary~\ref{main:one-end} and Theorem~\ref{thm:section-ends}]
For $1<p\leq2$, the ordinary Riesz estimate follows from
\eqref{eq:dev-volume}, \eqref{eq:dev-gaussian} and
\cite[Theorem~1.1]{CD1999}. When $e=1$,
$\mathcal N=\{0\}$ by Proposition~\ref{lem:dev-defect}.
The correction in \eqref{eq:dev-corrected-operator} is then empty,
which proves Corollary~\ref{main:one-end}.

Suppose $e\geq2$ and $2<p<n$. We estimate the coefficients in
\eqref{eq:dev-subtraction}. Integration of \eqref{eq:dev-gaussian}
against $dt/\sqrt{\pi t}$ bounds the kernel of $\Delta^{-1/2}$ by
$Cd(x,y)^{1-n}$. Since $d^*\psi_j$ is smooth and compactly supported,
\[
 |\mathcal R^*\psi_j(x)|
   =|\Delta^{-1/2}d^*\psi_j(x)|
   \leq C_j(1+r(x))^{1-n}.
\]
Indeed, the kernel is locally integrable by \eqref{eq:dev-volume},
and $d(x,y)\simeq r(x)$ for $y\in\operatorname{supp}(d^*\psi_j)$
and $r(x)$ large. Since $(n-1)p'>n$, it follows that
$\mathcal R^*\psi_j\in L^{p'}$. Hence
$|\langle\mathcal Rg,\psi_j\rangle_{L^2}|\leq C_{j,p}\|g\|_p$.
Also $\eta_j\in L^2\cap L^\infty\subset L^p$ by \eqref{eq:dev-decay}.
Restoring the finite sum proves \eqref{eq:Rp} for $2<p<n$.

Finally, $\operatorname{Ric}_{-}\in L^\infty$ ensures a global Ricci
lower bound, and the dimension-$n$ Sobolev inequality and the volume
upper bound hold by Proposition~\ref{prop:dev-geometry} and
\eqref{eq:dev-hyp}. The obstruction of Carron--Coulhon--Hassell, in
the form of \cite[Theorem~1.2]{Carron2007}, rules out
\eqref{eq:Rp} for $e\geq2$ and $p\geq n$.
\end{proof}

\begin{remark}
\label{rem:dev-dual-exponent}
There is a shorter route to the ordinary gradient inequality for $1<p<n$ when $\rho(x)\gtrsim1+r(x)$ as mentioned in Remark~\ref{remark:R}. The upper bound
$V(o,R)\lesssim R^n$ for $R\geq1$ gives $(1+r)^{-1}\in L^{n,\infty}$. By Sobolev inequality and \cite{Varopoulos1985}, 
\begin{equation}\label{eq:dev-weighted}
 \|(1+r)^{-1}\Delta^{-1/2}g\|_p\leq C_p\|g\|_p .
\end{equation}
Taking $g=\Delta^{1/2}f$ absorbs the correction in Theorem~\ref{main:A}\,\textup{(iii)}. The integral
curvature hypothesis in \eqref{eq:dev-hyp} does not imply pointwise quadratic decay. Even for the radial scale, this argument reaches only $p<n$ and gives the same estimate for every number of ends.
\end{remark}

\subsection{Product ends and the modified Hodge estimate}\label{subsec:product-ends}

We now assume the product geometry of Corollary~\ref{main:product-ends}.
When the ends have different Euclidean dimensions, the doubling condition and Sobolev inequality used in Theorem~\ref{main:ends} fail. Nevertheless, the same harmonic subtraction \eqref{eq:dev-subtraction} still applies.

\begin{proof}[Proof of Corollary~\ref{main:product-ends}]
Write $E_i$ for the end modelled on $X_i=\mathbb R^{n_i}\times Y_i$. On $E_i$, $1+r(x)$ is comparable
to one plus the Euclidean radius in $X_i$. Take a smooth real
cutoff $\phi_i$ supported in $E_i$ and equal to one near infinity there.
The construction of Hassell--Sikora
\cite[Lemma~2.7 and Section~3]{HassellSikora2019} produces a harmonic
function $h_i$ with limit $\delta_{ij}$ on $E_j$. In fact, on $E_j$,
\begin{equation}\label{eq:product-end-decay}
 |h_i-\phi_i|\leq C(1+r)^{2-n_j},
 \qquad |dh_i|\leq C(1+r)^{1-n_j}.
\end{equation}
Thus $dh_i\in L^2\cap L^\infty$. Since $\sum_{i=1}^e h_i$ tends to
one on each end, the maximum principle yields $\sum_i h_i=1$.
The end limits show that $dh_1,\ldots,dh_{e-1}$ are independent.

These differentials span $\mathcal N$. Indeed, let $h$ be harmonic
with $dh\in L^2$. Extend $\phi_i h$ by zero to $X_i$ and let $u_i$
be the Green potential of $\Delta(\phi_i h)$.
By \cite[Section~2]{HassellSikora2019},
$u_i=O(r^{2-n_i})$ and $du_i=O(r^{1-n_i})$ at infinity.
The difference $\phi_i h-u_i$ is harmonic with finite energy on $X_i$. Each of its Euclidean coordinate derivatives is an $L^2$ harmonic function on $X_i$ and vanishes by the energy identity and infinite volume. It follows that $\phi_i h-u_i$ depends only on the $Y_i$ variable.
It is harmonic on the closed connected manifold $Y_i$, hence constant,
say $c_i$. Thus $h\to c_i$ on $E_i$.
The maximum principle applied to $h-\sum_i c_i h_i$ proves the
spanning assertion.

Take any basis of $\mathcal N$ and any compact dual family as in
\eqref{eq:dev-dual}. By \eqref{eq:product-end-decay} the corresponding
operator $\mathcal S$ in \eqref{eq:dev-subtraction} is bounded on
$L^p(T^*M)$ for $2\leq p<\infty$.
For $2<p<n_*=\min_i n_i$, \cite[Theorem~1.2]{HassellSikora2019} gives $\| \mathcal S\mathcal R \|_{p\to p}<\infty$.

It remains to consider $n_*\leq p<\infty$. Fix $g\in C_c^\infty(M)$. For $0<\lambda\leq1$, let
\[
 u_i(\cdot,\lambda)
 =(\Delta+\lambda^2)^{-1}(-\Delta\phi_i)
\]
on $M$. By the construction of $h_i$,
$h_i=\phi_i+u_i(\cdot,0)$. Let $\Delta_i$ be the Laplacian on the model product $X_i$. Fix $z_i$ in its core, away from $\operatorname{supp}\phi_i$, and extend $\phi_i g$ by zero to $X_i$. For each $i$, write
\[
 q_i(\cdot,\lambda)=(\Delta_i+\lambda^2)^{-1}(\phi_i g),
 \qquad b_i(\lambda,g)=q_i(z_i,\lambda).
\]
We use the four-term resolvent decomposition of \cite[Section~2]{HeEnds}. In that notation, $(\Delta+\lambda^2)^{-1} = \sum_{j=1}^4 G_j(\lambda)$ for $\lambda \le 1$. Consequently,
\begin{equation}\label{eq:product-resolvent-split}
 \mathcal Rg(x)=\mathcal Bg(x)
 +\frac{2}{\pi}\sum_{i=1}^e\int_0^1
 \bigl(d\phi_i(x)+du_i(x,\lambda)\bigr)b_i(\lambda,g)\,d\lambda,
\end{equation}
where $\mathcal B$ is given explicitly by
\begin{align*}
 \frac{\pi}{2}\mathcal Bg(x)
 &=\int_1^\infty d_x\bigl[(\Delta+\lambda^2)^{-1}g\bigr](x)
       \,d\lambda+\int_0^1 d_x\bigl[(G_2(\lambda)+G_4(\lambda))g\bigr](x)
       \,d\lambda\\
 &+\sum_{i=1}^e\phi_i(x)
       \int_0^1 d_xq_i(x,\lambda)\,d\lambda+\sum_{i=1}^e d\phi_i(x)
       \int_0^1\bigl(q_i(x,\lambda)-q_i(z_i,\lambda)\bigr)\,d\lambda .
\end{align*}
The first line is bounded in $L^p$ by \cite[Proposition~6.1]{HassellSikora2019} and \cite[(2.4)--(2.5)]{HeEnds}. The bounds for the two terms on the second line follow from \cite[Section~3, estimate for $G_{11}$]{HeEnds} and \cite[Lemma~3.1]{HeEnds}, respectively. Hence, for $1<p<\infty$,
\[
 \|\mathcal Bg\|_{L^p(T^*M)}\leq C_p\|g\|_{L^p(M)}.
\]

For the remaining integrals in \eqref{eq:product-resolvent-split}, use $h_i=\phi_i+u_i(\cdot,0)$ to write
\[
 d\phi_i+du_i(\cdot,\lambda)
 =dh_i+W_i(\lambda),\qquad
 W_i(\lambda)=d\bigl(u_i(\cdot,\lambda)-u_i(\cdot,0)\bigr).
\]
The $i$th contribution in \eqref{eq:product-resolvent-split} is therefore $a_i(g)dh_i+\mathcal W_i g$, where
\[
 a_i(g)=\frac{2}{\pi}\int_0^1 b_i(\lambda,g)\,d\lambda,
 \qquad
 \mathcal W_i g=\frac{2}{\pi}\int_0^1 W_i(\lambda)b_i(\lambda,g)\,d\lambda.
\]

By \cite[Lemma~2.7]{HassellSikora2019}, $\|W_i(\lambda)\|_\infty\leq C\lambda$, while on each end $E_j$, $|W_i(\lambda)(x)|\leq C(1+r(x))^{1-n_j}$. The latter bound is square-integrable on $E_j$. By interpolation, 
\begin{equation}\label{eq:product-remainder-gradient}
 \|W_i(\lambda)\|_p
 \leq \|W_i(\lambda)\|_\infty^{1-2/p}
       \|W_i(\lambda)\|_2^{2/p}
 \leq C_p\lambda^{1-2/p}.
\end{equation}
Write $s_i(y)=1+d_{X_i}(z_i,y)$. Since $z_i$ is separated from
$\operatorname{supp}\phi_i$, the model resolvent bound
\cite[Section~2]{HassellSikora2019} implies
\[
 |b_i(\lambda,g)|
 \leq C\int_{E_i} s_i(y)^{2-n_i}e^{-c\lambda s_i(y)}
                         |g(y)|\,d\mu(y).
\]
By Minkowski's inequality and \eqref{eq:product-remainder-gradient},
\begin{align*}
 \|\mathcal W_i g\|_p
 &\leq C_p\int_0^1\lambda^{1-2/p}|b_i(\lambda,g)|\,d\lambda\\
 &\leq C_p\int_{E_i}|g(y)|s_i(y)^{2-n_i}
       \left(\int_0^1\lambda^{1-2/p}e^{-c\lambda s_i(y)}\,d\lambda\right)
       d\mu(y)\\
 &\leq C_p\int_{E_i}|g(y)|s_i(y)^{-n_i+2/p}\,d\mu(y) \le C_p \|g\|_p.
\end{align*}

For the last inequality, apply H\"older's inequality. The radial exponent
in the integral of $s_i^{(-n_i+2/p)p'}$ at infinity is
$n_i-1+(-n_i+2/p)p'=-1-(n_i-2)/(p-1)<-1$.

Returning to \eqref{eq:product-resolvent-split}, we obtain
\begin{equation}
 \left\|\mathcal Rg-\sum_{i=1}^e a_i(g)dh_i\right\|_p
 =\left\|\mathcal Bg+\sum_{i=1}^e \mathcal W_i g\right\|_p
 \leq C_p\|g\|_p .
\end{equation}
Since $\mathcal S$ annihilates $\mathcal N$ and is bounded on $L^p$, it follows that
\begin{equation}\label{eq:product-corrected-operator}
 \|\mathcal S\mathcal Rg\|_p
 =\left\|\mathcal S\left(\mathcal Rg-\sum_{i=1}^e a_i(g)dh_i\right)\right\|_p
 \leq C_p\|g\|_p .
\end{equation}
Together with the bound for $2<p<n_*$, this proves
\eqref{eq:product-corrected-operator} on $C_c^\infty(M)$ for every $2<p<\infty$.
For $g\in L^2\cap L^p$, approximate $g$ in both norms by the same sequence
of test functions. Their images under $\mathcal S\mathcal R$ converge in
$L^2$ to $\mathcal S\mathcal Rg$ and are Cauchy in $L^p$, so the limits agree.
For $f\in C_c^\infty(M)$, the energy identity and
Theorem~\ref{thm:section-reverse} imply $\Delta^{1/2}f\in L^2\cap L^p$.
Taking $g=\Delta^{1/2}f$ now proves \eqref{eq:product-corrected-gradient},
since $\mathcal R\Delta^{1/2}f=df$.
\end{proof}

\begin{proof}[Proof of Theorem~\ref{main:hodge-ends}]
Write $\zeta=(I-\mathcal H)\omega$. Since $L^2$ harmonic forms are
coclosed, $\mathcal P\omega=\mathcal P\zeta$. Moreover,
$\langle\zeta,\eta\rangle_{L^2}=0$ for $\eta\in\mathcal N$, since
each such $\eta$ is an $L^2$ harmonic one-form.
In both settings $\mathcal S\mathcal R$ is bounded at every exponent
above two by \eqref{eq:dev-corrected-operator} or
\eqref{eq:product-corrected-operator}. The ordinary Riesz bound on
$(1,2]$ follows from Theorem~\ref{thm:section-ends} under
\eqref{eq:dev-hyp} and from \cite[Theorem~1.2]{HassellSikora2019}
on product ends. If $1<p<2$, then $\mathcal S^*\zeta=\zeta$ by \eqref{eq:dev-subtraction}.
Duality at $p'>2$ gives
\[
 \|\mathcal P\zeta\|_p
 =\|\mathcal R(\mathcal S\mathcal R)^*\zeta\|_p
 \leq C_p\|\zeta\|_p .
\]
At $p=2$ the orthogonal projection is contractive.

For $p>2$, choose smooth real functions $\phi_i$, $1\leq i<e$,
equal to one near infinity on the $i$th end and zero near infinity
on every other end. Thus $d\phi_i$ is compactly supported. We claim
that there is a basis $\eta_i=dh_i$ of $\mathcal N$ such that
\begin{equation}\label{eq:product-compact-gradients}
 \mathcal P(d\phi_i)=d\phi_i-\eta_i,\qquad 1\leq i<e .
\end{equation}
When $e=1$, the basis and the sums below are empty.

Under the hypotheses of Theorem~\ref{main:ends}, choose $f_m\in C_c^\infty(M)$ real with $df_m\to\mathcal P(d\phi_i)$ in $L^2$. By the Sobolev inequality, $f_m$ is Cauchy in $L^{2n/(n-2)}$, with limit $v_i$ satisfying $dv_i=\mathcal P(d\phi_i)$. Then $h_i=\phi_i-v_i$ is harmonic, since $dh_i = (I-\mathcal P)d \phi_i \perp\mathcal E$. By Proposition~\ref{lem:dev-defect}, $h_i$ has a limit on each end. The difference $v_i=\phi_i-h_i$ has limit zero on every end, since $v_i\in L^{2n/(n-2)}$ and every end has infinite volume. Thus $h_i$ has the prescribed limits of $\phi_i$. The isomorphism \eqref{map} shows that the $dh_i$, $1\leq i<e$, form a basis of $\mathcal N$.

On product ends use the $\phi_i$ and $h_i$ from the proof of
Corollary~\ref{main:product-ends}. To see that $d(\phi_i-h_i)\in\mathcal E$, multiply $\phi_i-h_i$ by a radial cutoff $\chi_R$ equal to one on $B(o,R)$, supported in $B(o,2R)$, with derivative bounded by $C/R$. The $L^2$ tail of $d(\phi_i-h_i)$ tends to zero. By
\eqref{eq:product-end-decay}, the squared $L^2$ norm of the term
$(\phi_i-h_i)d\chi_R$ on $E_j$ is bounded by
\[
 C R^{-2}\int_{E_j\cap\{R<r<2R\}}|\phi_i-h_i|^2\,d\mu
 \leq C R^{2-n_j}\to 0.
\]
Thus $d(\chi_R(\phi_i-h_i))\to d(\phi_i-h_i)$ in $L^2$.
Smooth approximation of each compactly supported cutoff product yields
$d(\phi_i-h_i)\in\mathcal E$. Since $dh_i\perp\mathcal E$, this proves
\eqref{eq:product-compact-gradients} on product ends as well.

In particular, for $1\leq i,j<e$,
\begin{equation}\label{cancel}
\langle\eta_j,d\phi_i\rangle_{L^2} = \langle\eta_j, \eta_i\rangle_{L^2} + \langle\eta_j, \mathcal P(d\phi_i) \rangle_{L^2} = \langle\eta_j,\eta_i\rangle_{L^2}.
\end{equation}
Let $G=(G_{ji})_{1\leq i,j<e}$, where $G_{ji}=\langle\eta_j,\eta_i\rangle_{L^2}$.
This real Gram matrix is invertible since
$c^{T}Gc=\|\sum_i c_i\eta_i\|_2^2>0$ for every nonzero
$c\in\mathbb R^{e-1}$. Choose $\psi_j = \sum_{i=1}^{e-1} (G^{-1})_{ij} d\phi_i$. By \eqref{cancel}, 
\begin{equation*}
    \langle \eta_k, \psi_j \rangle_{L^2} = \sum_{i=1}^{e-1} G_{ki}(G^{-1})_{ij} = (GG^{-1})_{kj} = \delta_{kj}. 
\end{equation*}
The forms $\psi_j$ are compactly supported and satisfy
\eqref{eq:dev-dual}. Moreover, since
\[
 (I-\mathcal P)\psi_j
 =\sum_{i=1}^{e-1}(G^{-1})_{ij}(I-\mathcal P)d\phi_i
 =\sum_{i=1}^{e-1}(G^{-1})_{ij}\eta_i\in\mathcal N,
\]
we have $\zeta \perp (I-\mathcal P)\psi_j$. Therefore
\begin{equation}\label{eq:product-recover-moments}
    \langle \mathcal P \zeta, \psi_j \rangle_{L^2} = \langle \zeta, \mathcal P\psi_j \rangle_{L^2} = \langle \zeta, \psi_j \rangle_{L^2}.
\end{equation}

For $p>2$, duality from the ordinary Riesz bound at $p'<2$ yields
$\|\mathcal R^*\zeta\|_p\leq C_p\|\zeta\|_p$. Apply
\eqref{eq:dev-corrected-operator} or \eqref{eq:product-corrected-operator}
to $\mathcal R^*\zeta\in L^2\cap L^p$ to obtain
\begin{equation*}
\|\mathcal S\mathcal P\zeta\|_p = \| \mathcal S \mathcal R (\mathcal R^* \zeta) \|_p \leq C_p\|\zeta\|_p.
\end{equation*}
By the definition \eqref{eq:dev-subtraction} and \eqref{eq:product-recover-moments},
\begin{align*}
\| \mathcal P \zeta \|_p &\le \| \mathcal S\mathcal P\zeta \|_p + \left\| \sum_{j=1}^{e-1} \langle \mathcal P \zeta, \psi_j \rangle_{L^2} \eta_j \right\|_p\\
&\le C_p \|\zeta\|_p + \left\| \sum_{j=1}^{e-1} \langle \zeta, \psi_j \rangle_{L^2} \eta_j \right\|_p\\
&\le \left(C_p + \sum_{j=1}^{e-1} \| \psi_j\|_{p'} \|\eta_j\|_p \right) \|\zeta\|_p.
\end{align*}
The last sum is finite since each $\psi_j$ is smooth and compactly supported,
and each $\eta_j$ belongs to $L^2\cap L^\infty$ by \eqref{eq:dev-decay}
or \eqref{eq:product-end-decay}. This proves \eqref{eq:product-hodge-all-p}.
\end{proof}

\section{Additional remarks}\label{sec:further}

\subsection{Removing the scale terms}

For $1<p<2$, the correction in Theorem~\ref{main:A}\,\textup{(i)}
can be absorbed whenever
\begin{equation}\label{eq:scale-hardy-reverse}
 \lambda\int_M \rho^{-p}|f|^p\,d\mu
 \leq \int_M |df|^p\,d\mu,
 \qquad f\in C_c^\infty(M),
\end{equation}
for some $\lambda>0$. On a noncompact manifold of dimension $n\ge2$,
the quasilinear Allegretto--Piepenbrink theorem gives a useful way
to check this condition. Since $\rho^{-p}$ is locally bounded,
\eqref{eq:scale-hardy-reverse} holds if and only if there is a positive
$w\in W^{1,p}_{\mathrm{loc}}(M)$ satisfying
\[
 -\operatorname{div}(|dw|^{p-2}\nabla w)
 \geq \lambda\rho^{-p}w^{p-1}
\]
weakly on $M$, with the same $\lambda$
\cite[Theorem~2.1]{DevyverPinchover2016}.
For example, if $1<p<n$ and $G_p(o,\cdot)$ is a positive minimal
$p$-Green function, then
\[
 \frac{p-1}{p}\,\|f\,|d\log G_p(o,\cdot)|\|_p\leq\|df\|_p
\]
by \cite[Theorem~6.4]{DAmbrosioDipierro2014}. Thus a lower bound
$\rho\,|d\log G_p(o,\cdot)|\geq c>0$ almost everywhere suffices
to remove the reverse correction.

For the forward estimate, the question is whether the heat potential
of $g=\Delta^{1/2}f$ controls $f/\rho$ in $L^p$. Up to time
$\rho(x)^2$, positivity gives
\begin{equation}\label{eq:scale-short-heat}
 \frac{1}{\rho(x)}
 \int_0^{\rho(x)^2}P_t|g|(x)\,\frac{dt}{\sqrt{\pi t}}
 \leq \frac{2}{\sqrt\pi}\,P_*|g|(x).
\end{equation}
By \eqref{eq:RR-semigroup-maximal}, only the integral over
$t\geq\rho(x)^2$ remains. At a fixed time $t$, its output is supported
on $\{x:\rho(x)\leq\sqrt t\}$. By symmetry of the heat kernel, this
same set appears on the input side of the adjoint. This explains the
restriction in the following hypothesis.

\begin{proposition}
Suppose $\mu(M)=\infty$, and put
$A_t=\{y\in M:\rho(y)\leq\sqrt t\}$. Assume that, for some $D>1$,
\begin{equation}\label{eq:scale-heat-test}
 P_t(\mathbf1_{A_t}\rho^{-D})(x)
 \leq C\bigl(\rho(x)+\sqrt t\bigr)^{-D},
 \qquad x\in M,\quad t>0.
\end{equation}
Then for every $1<p<D$,
\begin{equation}\label{eq:global-weighted-root}
\|\rho^{-1} \Delta^{-1/2}g\|_p 
 \leq C_p\|g\|_p,\qquad g\in L^p(M).
\end{equation}
In particular, \eqref{eq:fractional-Hardy} holds with $c=0$, and the
Riesz transform satisfies \eqref{eq:Rp} for $1<p<D$.
\end{proposition}

\begin{proof}
Fix $1<p<D$. In view of \eqref{eq:scale-short-heat}, it suffices
first to estimate the positive kernel
\[
 K(x,y)=\frac{1}{\rho(x)}\int_{\rho(x)^2}^{\infty}
                  p_t(x,y)\,\frac{dt}{\sqrt{\pi t}}.
\]
We use Schur's test with the powers $a=D/p$ and $b=D/p'$; see \cite[Lemma~5.1]{KillipVisanZhang2016} with weight $\omega(x,y) = \left(\rho(x)/\rho(y)\right)^D$.
Here $b=(p-1)a$, and the restriction $p<D$ ensures both $a>1$
and $1+b<D$. Since $P_t1\leq1$, H\"older's inequality and
\eqref{eq:scale-heat-test} give, for $0<\beta\leq D$,
\begin{equation}\label{eq:scale-heat-lower-powers}
 P_t(\mathbf1_{A_t}\rho^{-\beta})(x)
 \leq \bigl[P_t(\mathbf1_{A_t}\rho^{-D})(x)\bigr]^{\beta/D}
 \lesssim \bigl(\rho(x)+\sqrt t\bigr)^{-\beta}.
\end{equation}

For the integral in $y$, use \eqref{eq:scale-heat-lower-powers}
with $\beta=a$ on $A_t$ and $\rho^{-a}\leq t^{-a/2}$ on its
complement. Thus $P_t(\rho^{-a})(x)\lesssim t^{-a/2}$, and
\[
 \int_M K(x,y)\rho(y)^{-a}\,d\mu(y)
 \lesssim \frac{1}{\rho(x)}
           \int_{\rho(x)^2}^{\infty}t^{-(a+1)/2}\,dt
 \lesssim \rho(x)^{-a}.
\]
For the integral in $x$, interchange the space and time integrals.
By symmetry and \eqref{eq:scale-heat-lower-powers} with $\beta=1+b$,
\begin{align*}
 \int_M K(x,y)\rho(x)^{-b}\,d\mu(x)
 &=\int_0^\infty P_t(\mathbf1_{A_t}\rho^{-1-b})(y)
                                      \,\frac{dt}{\sqrt{\pi t}}\\
 &\lesssim \int_0^\infty(\rho(y)+s)^{-1-b}\,ds
 \lesssim \rho(y)^{-b}.
\end{align*}
These are the two bounds in Schur's test, since $b=(p-1)a$.
Together with \eqref{eq:scale-short-heat}, they prove
\eqref{eq:global-weighted-root}.
\end{proof}

\subsection{Further problems}

\begin{problem}\label{prob:conic-ends}
Let $M$ have finitely many smooth asymptotically conic ends of dimension
$n\ge3$; see \cite{GuillarmouHassell2008} for details. Can one construct a correction from the end-separating harmonic
functions and global harmonic functions with the prescribed angular
asymptotics, and use harmonic annihilation to prove an $L^p$ bound for
the remainder for every $2<p<\infty$? In particular, can a subtraction
depending on the radius treat the critical exponent
$p_\alpha=n/(1-\alpha)$ for a sublinear mode of degree $0<\alpha<1$? On the model cone, with radial coordinate $s>1$, the
model gradient has size $s^{\alpha-1}$ times a nonzero angular factor.
Its $p_\alpha$-energy has radial integral $\int_1^\infty ds/s$, so
at this exponent the mode belongs only to weak $L^{p_\alpha}$.
\end{problem}

\begin{problem}
Fix $n\ge3$. Form $M_m$ by joining $m$ copies of $\mathbb R^n$ in a
chain, using the same smooth neck at each gluing and the same two
disjoint attachment balls in each interior copy. Each $M_m$ has $m$
Euclidean ends. Write $\mathcal R_m$ for its Riesz transform and
$\mathcal N_m^{\mathbb C}$ for the complex span of its finite-energy
harmonic gradients. For each finite $m$, Corollary~\ref{main:product-ends}
controls the transform after subtraction of $m-1$ gradients. Is the
estimate
\begin{equation}
 \inf_{\eta\in\mathcal N_m^{\mathbb C}}
    \|\mathcal R_m g-\eta\|_{L^p(M_m)}
 \le C_p\|g\|_{L^p(M_m)},\qquad g\in C_c^\infty(M_m),
\end{equation}
uniform in $m\ge2$ for each $n\le p<\infty$?
The ordinary transform is unbounded in precisely this range on every
$M_m$ \cite{CCH2006}. Taking the infimum removes the choice of a
basis. Even with the necks fixed, the large-ball volume coefficient
grows with $m$, since each Euclidean end contributes one copy of the
Euclidean volume asymptotic. The question is whether the quotient
estimate can be uniform despite this growth.
\end{problem}

\appendix
\section{A local telescoping argument}

\begin{lemma}\label{lem:local-telescoping}
Let $B=B(x,r)$. Suppose that every ball $D=B(y,s)$ with
$y\in8B$ and $0<s\leq8r$ satisfies
\[
 \mu(2D)\leq C_D\mu(D),
 \qquad
 \fint_D|v-v_D|\,d\mu\leq C_1s\fint_D|dv|\,d\mu,
 \qquad v\in W^{1,1}(D).
\]
Then for every $1\leq p<\infty$ and $v\in W^{1,p}(2B)$,
\[
 \left(\fint_B|v-v_B|^p\,d\mu\right)^{1/p}
 \leq C_p r\left(\fint_{2B}|dv|^p\,d\mu\right)^{1/p}.
\]
The constant depends only on $p,C_D,C_1$.
\end{lemma}

\begin{proof}
We telescope averages as in \cite[proof of Theorem~3.2]{HK2000}.
For $t>0$ and $g\geq0$, write
$\mathcal A_t g(y)=\fint_{B(y,t)}g\,d\mu$.
For $y\in B$ and $z\in B(y,t)$ we have
$B(z,t)\subset B(y,2t)$ and hence $V(z,t)\leq C_DV(y,t)$
whenever doubling holds at $(y,t)$. By Fubini,
\begin{equation}\label{eq:app-average-integral}
 \int_B \mathcal A_t g\,d\mu
 \leq C_D\int_{B(x,r+t)}g(z)
       \frac{\mu(B\cap B(z,t))}{V(z,t)}\,d\mu(z)
 \leq C_D\int_{B(x,r+t)}g\,d\mu.
\end{equation}

Fix a Lebesgue point $y\in B$ of $v$ and put
$t_j=2^{-j}r$, $D_j=B(y,t_j)$. Doubling and Poincar\'e on
$D_j$ give
$|v_{D_{j+1}}-v_{D_j}|\leq Ct_j\mathcal A_{t_j}(|dv|)(y)$.
Since $B,D_0\subset2B\subset4D_0$, their volumes are comparable.
Subtracting $v_{2B}$ from both averages and applying Poincar\'e
on $2B$ yields $|v_{D_0}-v_B|\leq Cr\fint_{2B}|dv|\,d\mu$.
As $v_{D_j}\to v(y)$, we obtain
\begin{equation}\label{eq:local-telescoping-pointwise}
 |v(y)-v_B|\leq Cr\fint_{2B}|dv|\,d\mu
             +C\sum_{j\geq0}t_j\mathcal A_{t_j}(|dv|)(y).
\end{equation}
By Jensen's inequality and \eqref{eq:app-average-integral},
$\|\mathcal A_{t_j}(|dv|)\|_{L^p(B)}
 \leq C_D^{1/p}\|dv\|_{L^p(2B)}$.
Taking the $L^p(B)$ norm in \eqref{eq:local-telescoping-pointwise},
summing $\sum_jt_j=2r$, and using $\mu(2B)\leq C_D\mu(B)$
prove the claim.
\end{proof}

\section{Localised mean-value estimates}

For the local derivation of the parabolic mean-value inequality from a Sobolev inequality on a fixed ball, see \cite[Section~5.2.2, Theorem~5.2.9]{SaloffCoste2002}. For completeness, we include the argument below to make explicit why the constants are uniform on balls of admissible radius.

\begin{lemma}\label{lem:scale-parabolic-mean-value}
Let $\sigma$ be a positive, finite Lipschitz function on a complete
Riemannian manifold $M$. Suppose that, whenever $D=B(y,s)$ and
$0<s\leq c_0\sigma(y)$, one has $\mu(2D)\leq C_D\mu(D)$ and
\[
 \fint_D|v-v_D|^2\,d\mu\leq C_Ps^2\fint_{2D}|dv|^2\,d\mu,
 \qquad v\in W^{1,2}(2D).
\]
Set $c_*=\min\{c_0/64,\,1/[128(1+\operatorname{Lip}\sigma)]\}$.
For $x\in M$, $b\in\mathbb R$, and $0<R\leq c_*\sigma(x)$, write
$B=B(x,R)$ and
$Q_\theta=(b-\theta^2R^2,b)\times B(x,\theta R)$, $0<\theta\leq1$.
Let $u\geq0$ belong to $L^2((b-R^2,b);W^{1,2}(B))$ and satisfy
$(\partial_t+\Delta)u\leq0$ weakly on $Q_1$, that is,
\[
 \int_{Q_1}\bigl(-u\,\partial_t\phi+\langle du,d\phi\rangle\bigr)
       \,d\mu\,dt\leq0
 \qquad(0\leq\phi\in C_c^\infty(Q_1)).
\]
Then
\begin{equation}\label{eq:scale-parabolic-mean-value}
 \operatorname*{ess\,sup}_{Q_{1/2}}u^2
 \leq \frac{C}{R^2\mu(B)}\int_{Q_1}u^2\,d\mu\,dt,
\end{equation}
where $C$ depends only on $C_D,C_P$.
\end{lemma}

\begin{proof}
We localise the Sobolev inequality and the iteration in
\cite[Theorem~3.2]{SC1992}. If $y\in32B$, the choice of $c_*$
gives $\sigma(y)\geq\sigma(x)-32R\operatorname{Lip}\sigma
\geq3\sigma(x)/4$ and $16R\leq c_0\sigma(x)/4$.
Thus doubling and Poincar\'e hold at all such centres and all
radii up to $16R$, with constants independent of $x,R$.

Write $d\mu_B=d\mu/\mu(B)$ on $B$ and choose
$\nu=3+\log_2 C_D$, $\kappa=\nu/(\nu-1)>1$. We claim that
\begin{equation}\label{eq:scale-local-Sobolev}
 \|\varphi\|_{L^{2\kappa}(B,d\mu_B)}^2
 \leq C\fint_B\bigl(R^2|d\varphi|^2+|\varphi|^2\bigr)\,d\mu,
 \qquad \varphi\in W^{1,2}_0(B).
\end{equation}
Take $\varphi\in C_c^\infty(B)$, extend it by zero, and put
$g=|d\varphi|^2$. For $y\in B$ set
$t_j=2^{-j}R$, $D_j=B(y,t_j)$. Doubling and Poincar\'e give
\[
 |\varphi_{D_{j+1}}-\varphi_{D_j}|
 \leq Ct_j\bigl(\mathcal A_{2t_j}g(y)\bigr)^{1/2}.
\]
Also $B\subset 2D_0$, hence
$|\varphi_{D_0}|\leq C\|\varphi\|_{L^2(B,d\mu_B)}$.
To sum the differences in $L^{2\kappa}$, we need two bounds. By \eqref{eq:app-average-integral} and the support of $g$,
$\int_B\mathcal A_{2t_j}g\,d\mu_B\leq C\fint_Bg\,d\mu$.
Since $B\subset B(y,2R)$, iterating doubling shows that
\[
 V(y,2t_j)\geq C_D^{-j}\mu(B)\geq 2^{-j\nu}\mu(B),
 \qquad \mathcal A_{2t_j}g(y)\leq 2^{j\nu}\fint_Bg\,d\mu .
\]
Combining these two bounds and using $\nu(1-1/\kappa)=1$, we obtain
\[
 \bigl\|(\mathcal A_{2t_j}g)^{1/2}\bigr\|_{L^{2\kappa}(B,d\mu_B)}
 \leq C\,2^{j/2}\left(\fint_Bg\,d\mu\right)^{1/2}.
\]
Telescoping to $\varphi(y)$ and summing
$\sum_{j\geq0}t_j2^{j/2}=R\sum_{j\geq0}2^{-j/2}$ prove
\eqref{eq:scale-local-Sobolev} for test functions. The general case
follows by density.

Set $d\varpi=R^{-2}dt\,d\mu_B$ on $Q_1$ and
$\alpha=2-1/\kappa>1$. H\"older's inequality at each time gives
\[
 \int_B|w|^{2\alpha}\,d\mu_B
 \leq \left(\int_B|w|^2\,d\mu_B\right)^{\alpha-1}
      \|w\|_{L^{2\kappa}(B,d\mu_B)}^2.
\]
For $w(t,\cdot)\in W^{1,2}_0(B)$, insert \eqref{eq:scale-local-Sobolev} into this inequality and integrate in time to deduce
\begin{equation}\label{eq:scale-parabolic-Sobolev}
 \int_{Q_1}|w|^{2\alpha}\,d\varpi
 \leq C\left(\operatorname*{sup}_{b-R^2<t<b}
               \int_B |w(t)|^2\,d\mu_B\right)^{\alpha-1}
          \int_{Q_1}(R^2|dw|^2+|w|^2)\,d\varpi .
\end{equation}

Fix $1/2\leq\theta'<\theta\leq1$ and $m\geq2$ with
$u\in L^m(Q_\theta)$. Choose a space-time cutoff $0\leq\zeta\leq1$
compactly supported spatially in $B(x,\theta R)$, zero near the initial time
$b-\theta^2R^2$, and equal to one on $Q_{\theta'}$, with
$|d\zeta|^2+|\partial_t\zeta|
 \leq C[(\theta-\theta')R]^{-2}$.
For $a\geq0$ and $K>0$ put
\[
 \Phi_K(a)=a\min\{a,K\}^{m-2},\quad
 v_K(a)=a\min\{a,K\}^{m/2-1},
\]
and let $\Psi_K(a)=\int_0^a\Phi_K(s)\,ds$. For $a<K$ or $a>K$, we differentiate to find
\[
 \frac{v_K^2}{m}\leq\Psi_K\leq\frac{v_K^2}{2},\qquad
 \Phi_K^2\leq v_K^2\Phi_K',\qquad
 |v_K'|^2\leq (m/2)\Phi_K'.
\]
Test the weak inequality with $\zeta^2\Phi_K(u)$ up to time $\tau<b$.
One may first average the inequality in time over $[t,t+h]$ and
test with the same Lipschitz function of the time average of $u$.
Passing to the limit as $h\downarrow0$, we obtain for almost every $\tau$
\begin{multline*}
 \int_B\zeta(\tau)^2\Psi_K(u(\tau))\,d\mu
 +\frac12\int_{Q_\theta\cap\{t<\tau\}}
      \zeta^2\Phi_K'(u)|du|^2\,d\mu\,dt\\
 \leq C\int_{Q_\theta}u^m(|\partial_t\zeta|+|d\zeta|^2)\,d\mu\,dt .
\end{multline*}
Here Young's inequality bounds the cross term using
$\Phi_K^2\leq v_K^2\Phi_K'$ and $v_K(u)^2\leq u^m$.
The product rule and the bound on $v_K'$ control
$|d(\zeta v_K(u))|^2$ by
$Cm\zeta^2\Phi_K'(u)|du|^2+2u^m|d\zeta|^2$.
Let $K\to\infty$. By Fatou's lemma and weak lower
semicontinuity, the limit $w=\zeta u^{m/2}$ satisfies
\begin{equation}\label{eq:scale-power-energy}
 \begin{aligned}
 &\operatorname*{sup}_{b-R^2<t<b}\int_B|w(t)|^2\,d\mu_B
 +\int_{Q_1}(R^2|dw|^2+|w|^2)\,d\varpi\,\\
 &\hspace{35mm}\leq \frac{Cm^2}{(\theta-\theta')^2}
                          \int_{Q_\theta}u^m\,d\varpi .
 \end{aligned}
\end{equation}

On $Q_{\theta'}$ we have $w=u^{m/2}$. Combining
\eqref{eq:scale-parabolic-Sobolev} and \eqref{eq:scale-power-energy}
therefore yields
\[
 \|u\|_{L^{m\alpha}(Q_{\theta'},d\varpi)}
 \leq \left(\frac{Cm^2}{(\theta-\theta')^2}\right)^{1/m}
       \|u\|_{L^m(Q_\theta,d\varpi)} .
\]
Take $m_j=2\alpha^j$ and $\theta_j=1/2+2^{-j-1}$.
The iteration starts with the assumed $L^2(Q_1)$ bound, and
each step provides the integrability needed for the next.
Since $\sum_{j\geq0}(1+j+\log m_j)/m_j<\infty$, the product
of the iteration constants is finite. Taking $j\to\infty$ on
$Q_{1/2}$ proves \eqref{eq:scale-parabolic-mean-value}.
\end{proof}

\section*{Statements and Declarations}
\smallskip\noindent\emph{Acknowledgements.}
The author was supported by the China Postdoctoral Science Foundation No.~2026T190831 and the NNSF of China No.~42381947.

\noindent\textit{Competing interests.} The author has no competing interests to declare.

\smallskip\noindent\emph{Disclosure of AI assistance.}
During the preparation of this article, the author used ChatGPT6.2 Astra (OpenAI) for mathematical discussion, assistance with proof arguments, editing portions of the exposition, and literature searches. The author takes full responsibility for the mathematical content, proofs, references, and final presentation of the article.

\bibliographystyle{abbrv}
\begingroup
\raggedright
\bibliography{references}
\endgroup
\end{document}